\documentclass[12pt, oneside,reqno]{amsart}
\usepackage{amsmath, amsfonts, amssymb}
\usepackage{eucal}
\usepackage{mathrsfs}
\usepackage{latexsym}
\usepackage{bbm}
\usepackage{mathtools}
\usepackage{exscale}
\usepackage{cases}
\usepackage{xcolor}
\usepackage{comment}
\usepackage[pdfstartview=FitH,
            CJKbookmarks=true,
            bookmarksnumbered=true,
            bookmarksopen=true,
            colorlinks=true,
            linkcolor=blue,
            anchorcolor=blue,
            citecolor=red,
            urlcolor=blue
            ]{hyperref}

\numberwithin{equation}{section}
\newtheorem{theorem}{Theorem}[section]
\newtheorem{definition}[theorem]{Definition}
\newtheorem{lemma}[theorem]{Lemma}
\newtheorem{claim}[theorem]{Claim}
\newtheorem{corollary}[theorem]{Corollary}
\newtheorem{proposition}[theorem]{Proposition}
\newtheorem{remark}[theorem]{Remark}

\def\bl{\begin{lemma}}
\def\el{\end{lemma}}
\def\bc{\begin{corollary}}
\def\ec{\end{corollary}}
\def\bt{\begin{theorem}}
\def\et{\end{theorem}}
\def\bp{\begin{proposition}}
\def\ep{\end{proposition}}
\def\be{\begin{equation}}
\def\ee{\end{equation}}
\def\baa{\begin{align*}}
\def\eaa{\end{align*}}

\allowdisplaybreaks[4]
\theoremstyle{plain}

\theoremstyle{remark}

\theoremstyle{definition}
\newtheorem*{Thm1}{Theorem 1}
\newtheorem*{Thm2}{Theorem 2}

\newcommand{\lsub}[1]{\hskip -1.0pt\lower.3ex\hbox{$_{#1}$}}

\newcommand{\sn}{S^{n-1}}

\newcommand{\clr}{\color{red}}
\newcommand{\cb}{\color{blue}}
\newcommand{\cp}{\color{purple}}
\newcommand{\tr}{\mathbb R}
\newcommand{\rn}{\mathbb R^n}
\newcommand{\tk}{\mathcal{K}}

\newcommand{\tH}{\mathcal{H}}

\newcommand{\supp}{{\rm supp}}
\newcommand{\LC}{{\rm LC}}

\newcommand{\Fqe}{\mathcal F_q^e}
\newcommand{\Fqs}{\mathcal{F}_q^s}

\newcommand{\R}{\mathbb{R}}
\newcommand{\N}{\mathbb{N}}
\newcommand{\dom}{{\rm dom}\,}
\newcommand{\B}{\mathcal{B}}

\renewcommand{\chi}{\operatorname{1}}

\title{Functional Chord Measures and Their Minkowski Problems}
\author{K\'aroly J. B\"or\"oczky, Xiaxing Cai}

\begin{document}

\begin{abstract}
We establish a two-sided variational formula for functional chord
integrals of all orders $q>0$ using a new integral-geometric approach.
Two chord measures for log-concave functions arise naturally in
this formula, one on Euclidean space and the other on the sphere. For
characteristic functions of convex bodies, our formula recovers
the geometric variational formula of Lutwak, Xi, Yang, and Zhang.
When $q=1$, it strengthens the existing variational results for
functional surface area measures. We also solve the joint
Minkowski problem by establishing necessary and sufficient
conditions for the existence of a log-concave function with
prescribed Euclidean and spherical chord measures.

%We introduce chord measures for log-concave functions and establish a two-sided variational formula for functional chord integrals. For characteristic functions of convex bodies, our formula recovers the geometric variational formula of Lutwak, Xi, Yang, and Zhang. Our proof uses a new approach based on integral geometry and, in the special case of functional surface area measures, strengthens the existing variational results. We also solve the associated Minkowski problem by giving necessary and sufficient conditions for the existence of a log-concave function with a prescribed chord measure.
\end{abstract}

\maketitle

\section{Introduction}

Geometric measures associated with convex bodies in Euclidean space
occupy a central place in convex geometric analysis, the analytic
branch of convex geometry. In the classical Brunn--Minkowski theory,
the fundamental geometric invariants are the
\emph{quermassintegrals}, which are based on projections onto lower dimensional linear subspaces, and include volume, surface area,
and mean width up to normalization. Two major families of measures
associated with these invariants are the \emph{area measures},
introduced by Aleksandrov and by Fenchel and Jessen, and the
\emph{curvature measures} introduced by Federer. This connection
between invariants and measures is reflected in variational
formulas: geometric measures often arise as differentials of
geometric invariants viewed as functionals on the space of convex
bodies. Quermassintegrals and area measures belong
to the broader frameworks of mixed volumes and mixed area measures,
respectively. For a comprehensive account of the classical theory,
see Schneider's monograph \cite{Schneider}. A recent fundamental result within the Brunn-Minkowski theory is the isoperimetric inequality for Lutwak's affine quermassintegrals proved by Milman, Yehudayoff \cite{MiY23}.

The \emph{dual Brunn--Minkowski theory}, introduced by Lutwak
\cite{Lutwak 75} in 1975, offers a complementary perspective on the
geometry of convex bodies based on intersections instead of projections (see also Grinberg \cite{Gri91}). Its basic invariants, the \emph{dual
quermassintegrals}, are closely connected to central sections, just
as classical quermassintegrals are connected to orthogonal
projections. A major advance in this theory was the work of
Huang--Lutwak--Yang--Zhang \cite{HLYZ}, who obtained the
\emph{dual curvature measures} through variational formulas for
dual quermassintegrals. These measures provide the dual counterparts
of Federer's curvature measures in the classical theory.
%%%%% maybe I should say sth about the BP problem

In recent years, geometric invariants arising from integral geometry
have attracted increasing attention. Among them, the
\emph{chord (power) integrals} form a particularly interesting
family of translation invariant functionals. For a convex body
$K\subset\rn$ (a compact convex set with non-empty interior) and
$q\geq0$, the $q$-th chord integral is defined by
\begin{equation*}
    I_q(K)=\int_{ \mathcal{L}^n }|K\cap\ell|^q\,d\ell,
\end{equation*}
where $\mathcal{L}^n$ is the space of affine lines in $\rn$,
equipped with a normalized Haar measure
$d\ell$, and $|K\cap\ell|$ denotes the length of $K\cap\ell$.
These integrals include volume $V(K)$ and surface area $S(K)$ as special cases,
up to normalization. In particular (cf. \cite{LXYZ2020}),
\begin{equation}
\label{IqK-q1-qn+1}
I_0(K)=\frac{\omega_{n-1}}{n\omega_n}S(K),
\qquad
I_1(K)=V(K),
 \qquad
I_{n+1}(K)=\frac{n+1}{\omega_n}V(K)^2,
\end{equation}
where $\omega_n$ denotes the volume of the Euclidean unit ball
in $\rn$. Chord integrals are closely
related to $X$-rays in geometric tomography, to
dual quermassintegrals and, through their integral
representations, to fractional Sobolev seminorms and Riesz
potentials; see, for example, \cite{BaetaCai, LXYZ2020,Ren1, San}.

\begin{comment}
    In recent years, geometric invariants arising from integral geometry have attracted increasing attention. Among them, {\it chord (power) integrals}, which are translation invariant, form a particularly interesting family. {\cp For a convex body (convex compact set with non-empty interior) $K\subset \rn$ and $q\ge0$, the $q$-th chord integral is
\begin{equation*}
    I_q(K)=\int_{\mathcal{L}^n}|K\cap \ell|^qd\ell,
\end{equation*}
where $\mathcal{L}^n$ is the space of lines in $\rn$, equipped with its invariant measure.} They capture the lengths of intersections of convex bodies with lines and include volume and surface area as special cases, that is,
\[I_0(K)=\frac{\omega_{n-1}}{n\omega_n}S(K),~~I_1(K)=V(K),~~I_{n+1}(K)=\frac{n+1}{\omega_n}V(K)^2,\]
where $\omega_n$ denotes the volume of the Euclidean unit ball in $\rn$ and $S(K), V(K)$ denote the surface area and volume of $K$ respectively. They are also closely related to dual quermassintegrals  and, through their integral representations, to fractional Sobolev seminorms and Riesz potentials.

%{\cb In geometric tomography, chord integrals are closely related to X-rays; and in analysis, integrals of Riesz potentials of characteristic functions of convex bodies can be written as chord integrals \cite{Ren1, San}.}
\end{comment}

A major step was taken by Lutwak, Xi, Yang, Zhang \cite{LXYZ2020}, where they introduced {\it chord measures} $F_q(K,\cdot)$ (see \eqref{Fq-boundary-density}) as the first variations of chord integrals. Their seminal work opened a rich direction of study at the intersection of integral geometry and convex geometric analysis. In particular, it was shown that if $K,L\subset \rn$ are convex bodies, then
\begin{equation}\label{geo-var}
    \lim_{t\rightarrow 0}\frac{I_q(K\oplus t  L)-I_q(K)}{t}=\int_{\sn}h_L(v)dF_q(K,v),
\end{equation}
%%%%%%%%%%%%%%%%%%%%maybe use the parallel body to describe this set
where $h_L(v)=\max_{x\in L} \langle x,v\rangle$ denotes the support function of $L$ while $\langle \cdot, \cdot\rangle$ is the inner product in $\rn$. The set $K\oplus t L$ denotes the largest convex body $Q$ such that $h_Q\leq h_K+th_L$. For $t\ge 0$, this is the usual Minkowski sum $K+tL$; for $t<0$, it is the largest convex body $Q$ satisfying $Q+|t|L\subset K$. The notation thus treats perturbations from both sides of $t=0$ in a unified way; an analogues notation for log-concave functions will be used below.

%Convex bodies are naturally embedded in the class of upper semicontinuous log-concave functions through their characteristic functions. This viewpoint has inspired functional extensions of geometric invariants and inequalities. Two classical examples illustrate the connection: the isoperimetric and Sobolev inequalities arose separately before Federer–Fleming \cite{FF} and Maz’ya \cite{Mazya} revealed their close relationship; the Prékopa–Leindler inequality is equivalent to the classical Brunn–Minkowski inequality and is formulated using sup-convolution, a natural operation on functions that we will describe below (see also the survey by Gardner \cite{Gardner}).

Convex bodies are naturally embedded in the class of upper semicontinuous log-concave functions through their characteristic functions. This viewpoint has inspired functional extensions of geometric invariants and inequalities. Two classical examples illustrate different aspects of extensions. The isoperimetric and Sobolev inequalities arose separately before Federer–Fleming \cite{FF} and Maz’ya \cite{Mazya} revealed their close relationship. The Prékopa–Leindler inequality offers another example: it is equivalent to the classical Brunn–Minkowski inequality and also brings sup-convolution into the picture, a natural way of combining functions that we will describe below (see also the survey by Gardner \cite{Gardner}). The study of corresponding variational formulas and Minkowski-type problems have been initiated by the fundamental papers by Colesanti, Fragal\`a \cite{ColesantiFragala} and  Cordero-Erausquin, Klartag \cite{CK}, and a whole related theory was developed in a series of papers by Rotem \cite{Rotem2020,Rotem2022,RotemFalah}.

Chord integrals for log-concave functions and $q>0$ have been recently introduced by Ba\^eta and Cai \cite{BaetaCai} as
\begin{equation}
\label{def Iq}
 I_q(f)=\int_0^{\infty}I_q(\{f\ge s\})ds
\end{equation}
while studying the related isoperimetric-type and Sobolev-type inequalities.  In particular, it was shown in \cite{BaetaCai} that the functional chord integral is closely related to Gagliardo's fractional Sobolev seminorm and to the Riesz potential. More precisely,

 \begin{equation}\label{chord f-integral formula}
{   \begin{aligned}
       &I_{q}(f)=\frac{q(1-q)}{2n\omega_n}\int_{\rn}\int_{\rn}\frac{|f(x)-f(y)|}{|x-y|^{n-q+1}}dxdy, &  & ~~q\in(0,1), \\
       &I_{q}(f)=\frac{q(q-1)}{n\omega_n}\int_{\rn}\int_{\rn}\frac{ \min\{f(x), f(y)\} }{|x-y|^{n-q+1}}dxdy,&  & ~~q>1,
    \end{aligned}}
\end{equation}
%where for $q>1$ and $f=\chi_K$, it is related to the Riesz potential of $\chi_K$.
When $q=1$, the chord integral $I_q(f)$ is the $L^1$ norm of $f$, which can be viewed as the ``volume'' of $f$. We also refer the reader to \cite{AKSW, CaglarWerner, CaglarYe, Lin} for some development in affine isoperimetric inequalities.

%Alongside these extensions of geometric invariants, a theory of duality and operations on log-concave functions has also developed. In their landmark work \cite{ArtsteinMilman}, Artstein-Avidan and Milman placed the Legendre–Fenchel transform in a broader framework of duality for convex functions. A related result for the polarity of convex bodies was obtained by B\"or\"o czky and Schneider \cite{BS}.

A beautiful theory of duality and operations on log-concave and convex functions has been developed by Artstein-Avidan, Milman, Colesanti, Fragala, Ludwig, and Mussnig \cite{ArtsteinMilman,AKM,ColesantiFragala,CLM1,CLM2, CLM3, CLM4}.
For log-concave functions $f,g$ on $\rn$ and $t>0$, their sup-convolution, that is the analogue of Minkowski sum of convex bodies, is given by
\begin{equation*}
    (f\oplus t\cdot g)(z)=\sup_{z=x+ty}f(x)g(y)^t.
\end{equation*}
In Section 2, we extend this operation to negative $t$. For $t<0$, if $f$ is integrable and $g$ is compactly supported, $f\oplus t\cdot g$ is the largest log-concave function whose sup-convolution with $|t|\cdot g$ is bounded above by $f$. This interpretation parallels the geometric construction above, which indicates the natural correspondence $\chi_{K}\oplus t\cdot \chi_L=\chi_{K\oplus t\cdot L}$. Motivated by the fundamental papers  Cordero-Erausquin, Klartag \cite{CK}, Colesanti, Fragal\`a \cite{ColesantiFragala} and   Rotem \cite{Rotem2020,Rotem2022} in the case $q=1$,
%\cite{LXYZ2020} and \cite{BaetaCai},
it is natural to ask whether
\begin{equation}\label{var-lim}
    \lim_{t\rightarrow 0}\frac{I_q(f\oplus t\cdot g)-I_q(f)}{t}
\end{equation}
exists for any $q>0$, and if it does, what the limit is.
We note that the $q=1$ case connects with complex analysis Berman, Berndtsson \cite{BermanBerndtsson} and optimal transport Santambrogio \cite{San16}; moreover, Falah and Rotem \cite{RotemFalah} established the two sided limit \eqref{var-lim} provided that $g=\chi_L$ for a compact convex set $L\subset\rn$, and completely solved the functional Minkowski problem.

Let $\LC(\rn)$ denote the class of log-concave and upper semicontinuous functions on $\rn$. The first main result of this paper establishes the existence of the
limit in \eqref{var-lim} %for every $q>0$ and $f\in \LC(\rn)$ with $0<\int_{\rn} f<\infty$
via introducing the fundamental pair $\Fqe(f,\cdot)$ on $\rn$ and $\Fqs(f,\cdot)$ on $\sn$ of functional chord measures (see Section~\ref{secChordMeasuresFunctions} for detailed definition).
We note that if $f=\chi_K$ for a convex body $K\subset\rn$,
then $\Fqs(f,\cdot)$ coincides with the geometric chord measure
$F_q(K,\cdot)$ appearing in \eqref{geo-var}. According to Lemma~\ref{Rotem-recovery}, when $q=1$, then
the functional chord measures recover the functional surface area measures
introduced by Colesanti--Fragal\'a \cite{ColesantiFragala} and
Rotem \cite{Rotem2020, Rotem2022, RotemFalah}, and hence also the moment measures discussed by Cordero-Erausquin, Klartag
\cite{CK}, Klartag \cite{Klartag14}, Fathi \cite{Fathi19}. We note that moment measures have pivotal role also in determining the sharp constant in the thin-shell conjecture by Chen, Klartag \cite{ChenKlartag}.

\begin{comment}
    {\color{red} THIS PARAGRAPH ABOUT $q\to0^+$ I WOULD CUT OUT BECAUSE THIS PROBLEM IS NOT DISCUSSED IN DETAIL IN OUR PAPER, AND ALSO, YOU MAY WANT TO CONSIDER IT LATER, AND IF WE STATE THE QUESTION, SOMEONE SETTLES IT USING AI. We note that the singular limit $q\to0^+$ is of particular significance in the geometric setting, where the results of Lutwak--Xi--Yang--Zhang
\cite{LXYZ2020} offer a new perspective on the Christoffel--Minkowski
problem, which remains open in general. The corresponding limiting
behavior of functional chord measures will not be discussed in this paper.}
\end{comment}

\begin{Thm1}
\label{variation}
Let $q>0$ and $f=e^{-\varphi}\in\LC(\rn)$ with finite, nonzero $L^1$ norm. If non-trivial $g=e^{-\psi}\in \LC(\rn)$ has compact support,  then
\begin{equation}\label{main-formula-intro}
\frac{d}{dt}\Big |_{t=0}\,I_q(f\oplus t\cdot g)=\int_{\rn}\psi^*(y)\,d\Fqe(f,y)
    +\int_{\sn}h_{K_g}(v)\,d\Fqs(f,v).
\end{equation}
\end{Thm1}

We note that the support of $g$ might be lower dimensional in Theorem~\ref{variation}, and
 $f\oplus t\cdot g$ is the extended notation which is also well-defined for negative $t$. Moreover, since $\chi_{K}\oplus t\cdot \chi_L=\chi_{K\oplus t\cdot L}$, \eqref{main-formula-intro} recovers the geometric variational formula shown in \eqref{geo-var}. For the special case $q=1$, this variational formula \eqref{main-formula-intro} generalized the two-sided variational formula  proved by Rotem and Falah \cite{RotemFalah}, where they focused on the case $g=\chi_L$ for a compact convex set $L\subset\rn$.

\begin{comment}
    The connection between convex bodies and log-concave functions can also be seen in the operations on these objects and the inequalities they satisfy. For non-negative integrable functions $f,g$ on $\rn$ and $\lambda\in(0,1)$, their {\it sup-convolution}, or {\it Asplund sum}, is given by
\begin{equation*}
   (1-\lambda)\cdot f\oplus \lambda\cdot g(z)=\sup_{z=(1-\lambda)x+y}f(x)^{1-\lambda}g(y)^{\lambda},
\end{equation*}
where $\lambda\cdot g(x)=\lambda g(\frac{x}{\lambda})$. The well-known Pr\'ekopa-Leindler inequality states that
\begin{equation*}
    \int_{\rn}(1-\lambda)\cdot f\oplus \lambda\cdot g(z) dz\ge \Big(\int_{\rn}f(x)dx\Big)^{1-\lambda}\Big(\int_{\rn}g(y)dy\Big)^{\lambda}.
\end{equation*}
For characteristic functions, this recovers the Brunn-Minkowski inequality in the form
\begin{equation*}
    V((1-\lambda)X+\lambda Y)\ge V(X)^{1-\lambda}V(Y)^{\lambda}.
\end{equation*}
In particular, $(1-\lambda)\cdot \chi_X\oplus \lambda \cdot \chi_Y=\chi_{(1-\lambda)X+\lambda Y}$, which indicates that the sup-convolution is the Minkowski sum for log-concave functions.
\end{comment}

Characterizing the variational measures associated to geometric or functional quantitites goes back to the classical Minkowski problem for the surface area measure, solved by Minkowski \cite{M897,M903} in the discrete and absolute continuous case around 1900, and later by  Aleksandrov  \cite{A39,A42} in general. Regularity of the solution has been intensively investigated by Caffarelli, Cheng-Yau, Fenchel-Jessen, Nirenberg, Pogorelov in the second half of the 20th century; see, for example, \cite{Caf90a,Caf90b,CY76,FJ38,N53,P52}. Since then various fundamental versions of the Minkowski problem fitting Lutwak's extended theory have been considered, for example, the logarithmic Minkowski problem proposed by Firey \cite{Fir74} in 1974 is solved in the even case by B\"or\"oczky,  Lutwak, Yang, Zhang \cite{BLYZ13}, and the chord Minkowski problem for the chord measures in \eqref{geo-var} is solved by Lutwak, Xi, Yang, Zhang \cite{LXYZ2020}.

For functional versions, extending the result by
Cordero-Erausquin, Klartag \cite{CK} in the essentially continuous case,
Falah, Rotem \cite{RotemFalah} completely solved the Minkowski problem for log-concave functions (the case $q=1$ of functional chord measures), initiating a series of papers
 \cite{FXY22,FYZZ25,FYZ,HuangLiuXiZhao,Uli25,XiZhao} concerning functional Minkowski-type problems. However, these later papers need extra assumptions on the log-concave functions, like essential continuity, evennes or a specific behavior ("regularity") near the maximum. Here we completely solve the functional chord Minkowski problem without any evenness or regularity assumption based on some novel integral geometric formulas  and estimates that are useful in a wider context as well.\\

\noindent{\bf Functional chord Minkowski problem.} Characterize the pair
$(\Fqe(f,\cdot),\Fqs(f,\cdot))$ of functional chord measures $\Fqe(f,\cdot)$ on $\rn$ and $\Fqs(f,\cdot)$ on $\sn$ for $q>0$ and $f\in \LC(\rn)$ with finite, nozero $L^1$ norm.\\

\begin{Thm2}\label{Iq-Minkowski-pair-measures}
Let $q>0$, and let $\mu$ and $\nu$ be finite Borel measures on $\rn$ and on $\sn$ respectively.
There exists  $f\in\LC(\rn)$ with finite, nonzero $L^1$ norm such that
\[\mu=\Fqe(f,\cdot),~~\nu=\Fqs(f,\cdot)\]
if and only if the pair $(\mu,\nu)$ satisfies
\begin{enumerate}
\addtolength{\itemsep}{3pt}
    \item $\mu$ is not identically $0$.
    \item $\mu$ has finite first moment, and the measure $\mu+\nu$ is centered in the sense that for every $v\in\sn$, we have
    \begin{equation*}
        \int_{\rn}\langle x,v\rangle d\mu(x)+\int_{\sn}\langle x,v\rangle d\nu(x)=0.
    \end{equation*}
    \item $\mu$ and $\nu$ are not supported on a common hyperplane $H\subset \rn$.
\end{enumerate}
\end{Thm2}

\begin{comment}
    \begin{Thm2}
Let $q>0$, let $\mu$ and $\nu$ be finite Borel measures on $\rn$ and on $\sn$ respectively.  Then $\mu=\Fqe(f,\cdot)$ and $\nu=\Fqs(f,\cdot)$ for a $f\in\LC(\rn)$ with  $0<\int_{\rn} f<\infty$ if and only if
\begin{enumerate}
\addtolength{\itemsep}{3pt}
    \item $\mu$ is not identically $0$.
    \item $\mu$ has finite first moment, and the measure $\mu+\nu$ is centered in the sense that for every $v\in\sn$, we have
    \begin{equation*}
        \int_{\rn}\langle x,v\rangle d\mu(x)+\int_{\sn}\langle x,v\rangle d\nu(x)=0.
    \end{equation*}
    \item $\mu$ and $\nu$ are not supported on a common hyperplane $H\subset \rn$.
\end{enumerate}
\end{Thm2}
\end{comment}

\section{Preliminaries}
\label{secPreliminaries}

We denote by $\tH^k$ the $k$-dimensional Hausdorff measure, normalized to agree with Lebesgue measure on $\R^k$.

%The $k$-dimensional Hausdorff measure of a Borel subset $X$ of $\R^n$ is denoted by $\tH^k(X)$, normalized in a way such that $\tH^k(X)$ is the $k$-dimensional Lebesgue measure if $X\subset\R^k$. We set any measure of the empty set  and any integral over the empty set to be zero. If $f\in L_1(\R^n)$, then we also write  $\int_{\R^n} f$ or $\int_{\R^n} f(x)\,dx$ to denote the Lebesgue integral of $f$. In addition, if $g:\partial K\to\R$ is integrable with respect to $\tH^{n-1}$ for a closed convex set $K\subset\R^n$ with $K\neq\R^n$ and ${\rm int}\,K\neq \emptyset$, then we frequently write $\int_{\partial K}g\,d\tH^{n-1}=\int_{\partial K}g(x)\,dx$.

\subsection{Closed convex sets}\label{Closed convex sets}

The scalar product of $x,y\in\R^n$
is denoted by $\langle x,y\rangle$,  and $|x|=\sqrt{\langle x, x\rangle}$ stands for the corresponding Euclidean norm. For a convex set $K\subset \rn$, its diameter is defined by
\begin{equation}\label{diameter}
    D(K)=\sup\{|x-y|:x,y\in K\}.
\end{equation}
We use $r(K)$ to denote its inner radius given by
\begin{equation}\label{radius}
    r(K)=\sup\{r>0: \exists x\in\rn~\text{such that}~x+rB^n\subset K\}.
\end{equation}

For a non-empty convex set $K\subset\rn$, the support function $h_K:\sn\rightarrow (-\infty,\infty]$ is defined by
\[
    h_K(v)=\sup_{x\in K}\langle v,x\rangle,
\]
and is extended to $\rn$ by positive $1$-homogeneity. In particular, this extended function on $\rn$ is convex. The Hausdorff distance between two non-empty compact convex sets $K$ and $L$
is given by $d_H(K,L)=\max_{v\in\sn}|h_K(v)-h_L(v)|$.

For $x\in\partial K$, a vector $v\in\sn$ is a unit outer normal to $K$ at $x$
if $\langle v,x\rangle=h_K(v)$. We denote the set of all such normals by
$\boldsymbol{\nu}_K(x)$. Let $\partial'K$ denote the set of boundary points
at which $K$ has a unique unit outer normal. For $x\in\partial'K$, we write
$\boldsymbol{\nu}_K(x)=\{\nu_K(x)\}$. If $K$ has non-empty interior, then
$\tH^{n-1}(\partial K\setminus\partial'K)=0$.

%Accordingly, we write $B^n=\{x\in\R^n:|x|\leq 1\}$ to denote the Euclidean unit ball, and set $S^{n-1}=\partial B^n$ and $\omega_n=\tH^n(B^n)$. For a bounded set $Z\subset \rn$, its diameter is
%$$D(Z)=\sup\{|x-y|:x,y\in Z\}.$$

%Let $K\subset\R^n$ be a  convex set with ${\rm int}\,K\neq\emptyset$ and $K\neq\R^n$ (and hence $\tH^{n-1}(\partial K)>0$). Then the set $\partial'K$ of $x\in\partial K$ where there exists a unique exterior unit normal $\nu_{K}(x)$ to $K$ at $x$ is a Borel set $\partial'K\subset\partial K$ such that $\tH^{n-1}(\partial K\backslash \partial'K)=0$; moreover, $\nu_K$  is continuous on $\partial' K$, and hence a Borel function on $\partial K$. {\color{red} The support function $h_K:\rn\to(-\infty,\infty]$ of $K$ is
%$$h_K(x)=\sup_{y\in K}\langle x,y\rangle,$$
%which is convex and one-homogeneous, and possibly infinite for some $x$ if $K$ is unbounded, and satisfies
%$${\rm cl}\,K=\{x\in\R^n:x\cdot u\leq h_{K}(u)\mbox{ \ for }u\in S^{n-1}\}.$$

For a closed convex set $K\in\rn$ with non-empty interior and a compact convex set $L\subset\rn$, the parallel body $K\oplus t L$ is determined by $h_K+th_L$. More precisely,
\begin{equation}\label{KoplustL-h}
    K\oplus t L=\{x\in\rn:\langle x,v\rangle\leq h_K(v)+th_L(v),~~\text{for all}~v\in\rn\},
\end{equation}
which is non-empty when $|t|$ is sufficiently small.

\begin{comment}
    {\clr For a  convex set $K\subset\R^n$ with ${\rm int}\,K\neq\emptyset$, $t\in\R$ and compact convex set $L\subset\R^n$, we consider the convex set
\begin{equation}
\label{KoplustL}
K\oplus t\cdot L=
\left\{\begin{array}{ll}
K+tL&\mbox{ if }t>0,\\
\{x\in \R^n: x+|t|L\subset K\}&\mbox{ if }t<0
\end{array}\right.
\end{equation}
which might be the empty set if $t<0$, but there exists $t_0>0$ such that $K\oplus t\cdot L$ is a non-empty if $t\in(-t_0,t_0)$. In particular,
\begin{equation}
\label{KoplustL-h}
{\rm cl}(K\oplus t\cdot L)=\{x\in\R^n:x\cdot u\leq h_{K}(u)+th_L(u)\mbox{ \ for }u\in S^{n-1}\},
\end{equation}
where $K\oplus t\cdot L$ is closed if $K$ is a closed convex set. }
\end{comment}

Let $K\subset \rn$ be a convex body and $u\in\sn$. Let $K|u^{\perp}$ denote the orthogonal projection of $K$ onto $u^{\perp}=\{y\in\rn:\langle y,u\rangle=0\}$. For $y\in K|{u^{\perp}}$, the upper and lower graph functions of $K$ is defined, respectively, by
\begin{equation}\label{graph functions}
\begin{aligned}
        b_{K,u}(y)&=\max\{t\in\tr: y+tu\in K\},\\
        a_{K,u}(y)&=\min\{t\in\tr:y+tu\in K\}.
\end{aligned}
\end{equation}
We usually consider graph functions for a fixed direction $u\in\sn$ and hence omit $u$ from the notation for $a_{K,u}$ and $b_{K,u}$. For $y\in K|u^{\perp}$, we sometimes use
\begin{equation*}
x^+_{y,u}:=y+b_{K,u}(y)u,~~x_{y,u}^-:=y+a_{K,u}(y)u
\end{equation*}
to denote the upper and lower endpoints of the interval $K\cap (x+\tr u)$, which satisfy
\begin{equation}\label{surface-integral-projection-+-}
    \langle u,\nu_K(x_{y,u}^+)\rangle \ge 0,~~\langle u,\nu_K(x_{y,u}^-)\rangle\leq 0.
\end{equation}
For any Borel function $g:\partial K\rightarrow [0,\infty)$, the area formula shows that
\begin{equation}\label{surface-integral-projection}
    \int_{\partial K}g(x)|\langle u, \nu_{K}(x)\rangle|\,d\tH^{n-1}(x)=
\int_{K|u^\bot}(g(x^+_{y,u})+g(x^-_{y,u}))\,d\tH^{n-1}(y).
\end{equation}

\begin{comment}
    Let $u\in S^{n-1}$ and $K\subset\R^n$ convex body. For {\cb $y\in({\rm int}\,K)+\R u$}, we consider
$x^+=x^+(y,u)$ and $x^-=x^-(y,u)$ {\cp (We can mention graph functions here and use them to denote $x^+$ and $x^-$.)
} satisfying that
$x^+,x^-\in(y+\R u)\cap \partial K$ and $\langle x^+,u\rangle>\langle x^-,u\rangle$, and hence for any Borel function $g:\partial K\to[0,\infty)$, we have
\begin{align}
\langle u, \nu_{K_s}(x^+)\rangle>&0\mbox{ \ and }\langle u, \nu_{K_s}(x^-)\rangle<0\mbox{ if }x^+,x^-\in\partial'K\\
\int_{\partial K}g(x)|\langle u, \nu_{K_s}(x)\rangle|\,dx=&
\int_{K|u^\bot}g(x^+(y,u))+g(x^-(y,u))\,dy.
\end{align}
\end{comment}

\subsection{Dual mixed volumes}\label{dmv}

For a convex body $K\subset \rn$ and $p>-1$, the $p$-th dual quermassintegral of $K$ with respect to $z\in\partial K$ is defined by
\begin{equation}\label{widetildeVpKz-def}
    \tilde{V}_p(K,z)=\frac{1}{n}\int_{\{u\in\sn: \rho_{K,z}(u)>0\}}\rho_{K,z}(u)^{p}du,
\end{equation}
where $\rho_{K,z}(u)=\max\{t\ge 0: z+tu\in K\}$ is the radial function of $K$ with respect to $z$.

We refer the reader to \cite{LXYZ2020} for substantial properties of $\widetilde{V}_p(K,z)$. Here we only mention some properties we need. When $p=0$ and $p=n$, we have

\begin{alignat}{2}
   \label{Vtilde0-one}
\widetilde V_0(K,z)=&\frac{\omega_n}{2}
&\qquad&\text{for }\tH^{n-1}\text{-a.e. }z\in\partial K,\\
\label{Vtilde0-n}
\widetilde V_n(K,z)=&V(K)  &\qquad&\text{for all}~z\in \partial K.
\end{alignat}

It was shown in \cite[Lemma 4.9]{LXYZ2020} that $\widetilde{V}_{p}(K,\cdot)$ is integrable over $\partial K$, that is,
\begin{equation}\label{inttildeVp-finite}
    \int_{\partial K}\widetilde{V}_{p}(K,z)d\tH^{n-1}(z)<\infty
\end{equation}
for $p>-1$. Therefore $\widetilde{V}_{p}(K,z)$ is finite for $\tH^{n-1}$-a.e. $z\in\partial K$.

\subsection{Convex functions}
For a convex function $\varphi:\rn\rightarrow(-\infty,\infty]$, its effective domain is denoted by $\dom\varphi=\{x\in\rn:\varphi(x)<\infty\}$ and is a convex set. We say $\varphi$ is proper if $\dom \varphi\neq \emptyset$. The epigraph of $\varphi$ is defined by
$$
{\rm epi}\,\varphi=\{(x,t)\in\R^{n+1}:x\in\R^n\;\&\;\varphi(x)<\infty\;\&\;t\geq \varphi(x)\},
$$
which is closed if and only if $\varphi$ is lower semicontinuous.

For a proper, lower semicontinuous, convex function $\varphi:\rn\rightarrow (-\infty,\infty]$, we say $\varphi$ is coercive if $\lim_{|x|\rightarrow \infty}\varphi(x)=\infty$. The following lemma gives an equivalent definition.

\begin{lemma}\cite[Lemma 2.2  ]{LM22}\label{coercive-equi}
    Let $\varphi:\rn\rightarrow (-\infty,\infty]$ be a proper, lower semicontinuous, convex function. Then $\varphi$ is coercive if and only if there exsits $\alpha>0$ and $\beta\in\tr$ such that
    \begin{equation*}
        \varphi(x)\ge \alpha|x|+\beta,~~\forall x\in\rn.
    \end{equation*}
\end{lemma}

The family of proper, lower semicontinuous, coercive functions on $\rn$ is denoted by ${\rm Conv}_c(\rn)$. Let ${\rm int}\,\dom\varphi$ denote the interior of the domain. The family of $\varphi\in{\rm Conv}_c(\rn)$ with ${\rm int}(\dom\varphi)\neq \emptyset$ is denoted by ${\rm Conv}_c^n(\rn)$. In particular, $\varphi\in {\rm Conv}_c^n(\rn)$ if and only if $e^{-\varphi}\in \LC(\rn)$ with finite, nonzero $L^1$ norm.

For $\varphi\in{\rm Conv}_c^n(\rn)$ and $x\in{\rm int}\,{\rm dom}\,\varphi$, we say {$y\in\R^n$} is a subgradient of $\varphi$ at  $x$ if
\begin{equation}
\label{subgradient}
\varphi(z)-\varphi(x)\geq {\langle y, z-x\rangle } %a\cdot (z-x)
\end{equation}
holds for all $z\in\R^n$.
The set  of all subgradients at $x$ is the subdifferential $\partial \varphi(x)$, which  is a non-empty compact convex set. In addition, the derivatve $\nabla \varphi(x)$ exists for an $x\in{\rm int}\,{\rm dom}\,\varphi$ if and only if $\partial \varphi(x)=\{\nabla \varphi(x)\}$. The set $\Omega'$ of such $x\in{\rm int}\,{\rm dom}\,\varphi$ is a Borel set, and $\tH^n\big(({\rm dom}\,\varphi)\backslash\Omega'\big)=0$. We note that
$\nabla\varphi$ is continuous on $\Omega'$, and hence it is a Borel function.

\subsection{Legendre transform}
For a convex, proper function $\varphi:\rn\rightarrow (-\infty,\infty]$, its Legendre transform $\varphi^*$ is defined by
\begin{equation*}
    \varphi^*(x)=\sup_{y\in\rn}\{\langle x,y\rangle -\varphi(y)\},
\end{equation*}
which is a convex, proper and lower semicontinuous function. A classical example is the Legendre transform of the support function $h_K$ of a compact convex set. In particular,
\begin{equation*}
\begin{aligned}
        h_L^*(x)={\bf 1}_K^\infty(x)=\left\{
\begin{array}{lcl}
0&\mbox{ if }&x\in K,\\
+\infty&\mbox{ if }&x\notin K.
\end{array}\right.
\end{aligned}
\end{equation*}

If $\tilde{\varphi}$ and $\varphi$ are proper convex functions and $\tilde{\varphi}\ge \varphi$, then
\begin{equation}
\label{Legendre-monotone}
\varphi^*\geq \tilde{\varphi}^*.
\end{equation}
For $\varphi^{**}=(\varphi^*)^*$, we observe
\begin{equation}\label{psi**-sup-linear}
\varphi^{**}\leq \varphi
\end{equation}
In addition, $\varphi^{**}=\varphi$ if and only if $\varphi$ is a lower semicontinuous convex function. For $w\in\R^n$, the function $\varphi_w(x):=\varphi(x+w)$ satisfies
\begin{align}
\label{Legendre-shift-byw}
\varphi_w^*(x)=&\varphi^*(x)-\langle x,w\rangle.
\end{align}

The definition of the Legendre transform yields the Fenchel inequality
\begin{equation}
\label{Fenchel-inequality}
\varphi(x)+\varphi^*(y)\geq \langle x, y\rangle,~~\forall x,y\in\rn.
\end{equation}
In particular, when $x\in {\rm int}(\dom\varphi)$ and $\varphi$ is differentiable at $x$,  equality holds in \eqref{Fenchel-inequality} if and only if $y=\nabla \varphi(x)$.

Let $\varphi$ and $\psi$ be proper convex functions. If the relative interiors of ${\rm dom}\,\varphi$ and ${\rm dom}\, \psi$ intersect for another proper convex function $\psi$ on $\rn$, then for any $p\in\rn$, the formula for the epi-sum says
\begin{equation}
\label{infimal}
(\varphi+\psi)^*(p)=\inf_{p=x+y}\{\varphi^*(x)+\psi^*(y)\}.
\end{equation}

%\begin{equation}
%\label{Legendre-stars}
%\psi^{**}=\psi\mbox{ if $\psi$ itself is a lower semicontinuous convex function.}
%\end{equation}

\subsection{Epi-convergence}

The right notion of convergence of convex functions is epiconvergence in our setting.
%The corresponding notions, notations and statements in the rest of this section are based on  Li, Mussnig \cite{LM22}.
We note that level sets of a convex function are coming from the ``horizontal sections" of its epigraph, hence the name  \emph{epiconvergence}.

\begin{definition}\label{epiconvergence-def}
Let $(\varphi_k)$ be a sequence in ${\rm Conv}_c(\R^n)$ and let
$\varphi\in{\rm Conv}_c(\R^n)$. We say that $\varphi_k$ epiconverges
to $\varphi$, written $\varphi_k\xrightarrow{\rm epi}\varphi$, if and
only if both of the following hold.
\begin{enumerate}
    \item For every $s>\min\varphi$, the sublevel sets
    $\{\varphi_k\leq s\}$ converge to $\{\varphi\leq s\}$ in the
    Hausdorff metric.
    \item For every $s<\min\varphi$, we have $\{\varphi_k\leq s\}=\emptyset$
    for all sufficiently large $k$.
\end{enumerate}
\end{definition}

\begin{comment}
    \begin{definition}
For $\varphi_k,\varphi\in {\rm Conv}_c(\R^n)$, $k\in\N$,
 $\varphi_k$ epiconverges to $\varphi$, in notation,
 $$
 \varphi_k\xrightarrow{\rm epi} \varphi,
 $$
 if and only if for any $s>\min \varphi$, the level sets $\{\varphi_k\leq s\}$ tend to $\{\varphi\leq s\}$, and for all $s<\min \varphi$, the level set $\{\varphi_k\leq s\}$ is the empty set for large $k$.
\end{definition}
\end{comment}

\noindent{\bf Remark.} Somewhat abusing the notation, for a family $\varphi_t\in {\rm Conv}_c(\R^n)$ for $t\in (-1,1)$, we write $\varphi_t\xrightarrow{\rm epi} \varphi_0$ if whenever $\lim_{k\to\infty} t_k=0$ where $0<|t_k|<1$, $k\in\N$, then we have $\varphi_{t_k}\xrightarrow{\rm epi} \varphi_0$.\\

\begin{comment}
    If ${\rm int}\,{\rm dom}\,\varphi\neq\emptyset$, then additional natural characterizations of epiconvergence are available.

\begin{lemma}
\label{epiconvergence-interior}
If $\varphi_k,\varphi\in {\rm Conv}_c^n(\R^n)$, then the following three statements are equivalent.
\begin{enumerate}
    \addtolength{\itemsep}{3pt}
\item $\varphi_k\xrightarrow{\rm epi} \varphi$.
\item $\lim_{k\to\infty} \varphi_k(x)=\varphi(x)$ holds for any $x\not\in \partial ({\rm dom}\,\varphi)$.
\item For any compact $X\subset \R^n$ with $X\cap\partial ({\rm dom}\,\varphi)=\emptyset$, $\varphi_k|_X$ tends uniformly to $\varphi|_X$.
\end{enumerate}
\end{lemma}

\begin{corollary}
\label{epiconvergence-subgradient}
Let $\varphi_k\xrightarrow{\rm epi} \varphi$ hold for $\varphi_k,\varphi\in {\rm Conv}_c^n(\R^n)$, and let $x\in{\rm int}\,\dom\varphi$ such that $\nabla\varphi(x)$ exists. If $\lim_{k\to \infty}x_k=x$ for $x_k\in{\rm int}\,\dom\varphi_k$, and $a_k\in \partial\varphi_k(x_k)$, then
$$
\lim_{k\to \infty}a_k=\nabla\varphi(x).
$$
\end{corollary}
\end{comment}

In the case of epiconvergence, we have the following simultanous lower bound.

\begin{lemma}
\label{epiconvergence-property}
Let $(\varphi_k)$ be a sequence in ${\rm Conv}_c(\R^n)$ and let
$\varphi\in{\rm Conv}_c(\R^n)$. If $\varphi_k\xrightarrow{\rm epi} \varphi$, then there exist $\alpha>0$ and $\beta\in\R$ such that
\[
\varphi(x)\ge \alpha|x|+\beta\quad\text{and}\quad\varphi_k(x)\ge \alpha|x|+\beta
\]
for any $x\in\R^n$ and $k\in\N$.
\end{lemma}

In turn, epiconvergence has the following compactness property.

\begin{lemma}
\label{epiconvergence-selection}
Let $(\varphi_k)$ be a sequence in ${\rm Conv}_c(\R^n)$.
Suppose that there exist $\alpha>0$ and $\beta,M\in\R$ such that
\begin{equation*}
    \min\varphi_k\leq M
    \quad\text{and}\quad
    \varphi_k(x)\geq\alpha|x|+\beta
\end{equation*}
for all $k\in\N$ and $x\in\R^n$.
Then there exist a subsequence $(\varphi_{k'})$ and
$\varphi\in{\rm Conv}_c(\R^n)$ such that
$\varphi_{k'}\xrightarrow{\rm epi}\varphi$.
\end{lemma}

\section{Log-concave and convex functions}

In this section, we introduce some basic but auxiliary results and properties on log-concave and convex functions and the Legendre transform. We refer the readers to \cite[Appendix A.2]{AGM15}, and Rockafellar \cite{Rockafellar} for more detailed investigation on convex functions. In particular, we study the extended sup-convolution for negative parameter, which is the main theorem of this section.

Up to Lemma~\ref{Len*-hL}, we always consider  $f=e^{-\varphi}\in\LC(\rn)$ with finite, nonzero $L^1$ norm, that is, $\varphi\in{\rm Conv}_c^n(\rn)$. Moreover, we always consider non-trivial $g=e^{-\psi}\in \LC(\rn)$ with compact support, and hence there exists $R>0$ such that
\begin{equation*}
    L:={\rm cl (dom\,\psi)}={\rm supp}\,g\subset RB^n.
\end{equation*}

We first recall the following properties.

\begin{claim}
\label{ConvexFunctionsBasic}
For such $\varphi\in{\rm Conv}_c^n(\rn)$, let $C_\tau=\{\varphi\leq \tau\}$.
\vskip 3pt
\begin{enumerate}
    \addtolength{\itemsep}{3pt}
    \item If $x\in{\rm int}\,{\rm dom}\,\varphi$ and $\varphi(x)=\tau>\inf \varphi$, then $x\in\partial C_\tau$; moreover, if $\nabla\varphi(x)$ exists, then $\nabla\varphi(x)\neq o$ and
    \begin{equation*}
        \nu_{C_\tau}(x)=\frac{\nabla \varphi(x)}{|\nabla\varphi(x)|}.
    \end{equation*}
    %the exterior unit normal of $C_\tau$ to $x$ is $\nabla \varphi(x)/|\nabla \varphi(x)|$;
\item $o\in{\rm int}\,{\rm dom}\,\varphi$ if and only if $\varphi^*$ is coercive.
\end{enumerate}
\end{claim}

The next lemma shows that $\psi^*$ is a Lipschitz continuous function.
\begin{lemma}
 \label{Len-Lip}
For any $x_1,x_2\in\rn$,
\begin{equation}
\label{Len-Lip-eq}
|\psi^*(x_1)-\psi^*(x_2)|\leq R|x_1-x_2|.
\end{equation}
\end{lemma}

\begin{proof}
For any $\varepsilon>0$, there exists $y\in {\rm dom}\,\psi$ such that $\psi^*(x_1)\leq \langle x_1,y\rangle-\psi(y)+\varepsilon$. Since $\psi^*(x_2)\geq \langle x_2,y\rangle-\psi(y)$, we deduce that
$$
\psi^*(x_1)-\psi^*(x_2)\leq \langle x_1-x_2,y\rangle+\varepsilon\leq R|x_1-x_2|+\varepsilon,
$$
and hence $\psi^*(x_1)-\psi^*(x_2)\leq R|x_1-x_2|$ by the arbitraryness of $\varepsilon>0$. Changing the role of $x_1$ and $x_2$ yields
$|\psi^*(x_1)-\psi^*(x_2)|\leq R|x_1-x_2|$.
\end{proof}

Recall that, for a lower semicontinuous convex function $\psi$ with bounded domain, $\inf \psi$ is finite. We also observe that
\begin{equation}
\label{psi*o-sup-psi}
\psi^*(o)=\sup_{y\in\R^n}\left(\langle o,y\rangle-\psi(y)\right)=-\inf \psi.
\end{equation}
Therefore, combining Lemma \ref{Len-Lip} and \eqref{psi*o-sup-psi}, we obtain the following corollary.

\begin{corollary}
\label{normalizing-g}
    If $\inf \psi=0$, then $\psi^*(o)=0$ and $|\psi^*(x)|\leq R|x|$.
\end{corollary}

We also need the following two basic equalities.

\begin{lemma}\label{basic-phi+c||}
    For a lower semicontinuous convex function $\varphi$ on $\rn$ and $c>0$,
    \begin{equation*}
        \begin{aligned}
            (\varphi^*+c|\cdot|)^*(x)&=\min_{|z|\leq c}\varphi(x-z)\\
            (\varphi^*-c|\cdot|)^*(x)&=\sup_{|z|\leq c}\varphi(x+z).
        \end{aligned}
    \end{equation*}
\end{lemma}

\begin{proof}
Since $\varphi$ is lower semicontinuous, $\varphi^{**}=\varphi$. We also recall that the Legendre transform of $|\cdot|$ is the indicator function ${\bf 1}_{B^n}^\infty$. Then the first equality follows from \eqref{infimal}.

%The first equality follows from the lower semicontinuity of $\varphi$ and from the epi-sum formula \eqref{infimal} as $\varphi^{**}=\varphi$, and if $\psi(x)=c|x|$, then $\psi^*(x)=0$ if $|x|\leq c$ and $\psi^*(x)=\infty$ if $|x|>c$.

 For the second equality, the definition of the Legendre transform yields
    \begin{equation*}
    \begin{aligned}
        (\varphi^*-c|\cdot|)^*(x)&=\sup_{y}\{\langle x,y\rangle -\varphi^*(y)+c|y|\}\\
        &=\sup_y\sup_{|z|\leq c}\{\langle x+z,y\rangle -\varphi^*(y)\}\\
        &=\sup_{|z|\leq c}\sup_y\{\langle x+z,y\rangle -\varphi^*(y)\}=\sup_{|z|\leq c}\varphi^{**}(x+z).
    \end{aligned}
    \end{equation*}
    Since $\varphi$ is lower semicontinuous, we have $\varphi^{**}=\varphi$, which concludes the proof.
\end{proof}

Now we work on some basic estimate on log-concave functions. Here we recall that $r(K)$ denotes the inner radius of of a convex body $K\subset \rn$.

\begin{lemma}\label{log-concave-levelsets-estimates}
Let $f$ be  assumed and have finite, non-zero integral. Let $M=\sup f$ and $K_s=\{f\ge s\}$ for any $s\in (0,M]$. Then there exist $\alpha,\gamma>0$ and $\beta\leq -\log M$ such that
\begin{equation*}
    K_s\subset \frac{|\log s+\beta|}{\alpha}B^n
\end{equation*}
and
\begin{equation*}
    r(K_s)\ge \gamma(M-s)
\end{equation*}
\begin{comment}
\begin{equation*}
    \begin{aligned}
K_s\subset &\frac{|\log s+\beta|}{\alpha}B^n\\
r(K_s)\ge &\gamma(M-s)
\end{aligned}
\end{equation*}
\end{comment}
for all $s\in (0,M]$.
\end{lemma}

\begin{comment}
    \begin{claim}
\label{log-concave-levelsets-estimates}
If $f=e^{-\varphi}$ is an upper semicontinuous log-concave function  on $\R^n$ with $0<\int_{\R^n} f<\infty$ and $M=\sup f$, then there exist $\beta\leq-\log M $ and $\gamma>0$ such that for any $s\in(0,M]$, we have
\begin{enumerate}
\item[(i)] $\{f\geq s\}\subset \frac{|\log s+\beta|}{\alpha}\,B^n$,
\item[(ii)] $r(\{f\geq s\})\geq \gamma(M-s)$.
\end{enumerate}
\end{claim}
\end{comment}

\begin{proof}
    Since $f$ is integrable and $\|f\|_1$ is finite and non-zero, $\varphi$ is coercive. By Lemma \ref{coercive-equi}, there exist $\alpha>0$ and $\beta\leq -\log M$ such that
    \begin{equation*}
        \varphi(x)\ge \alpha|x|+\beta,\qquad\text{for all}~~x\in\rn.
    \end{equation*}
    Then
    \begin{equation*}
        K_s=\{\varphi\leq -\log s\}\subset \{x\in\rn:\alpha|x|+\beta\leq -\log s\}=\frac{|\log s+\beta|}{\alpha} B^n,
    \end{equation*}
    which implies the first inclusion.

    For the estimate of $r(K_s)$, we choose $x_0$ such that $f(x_0)=M$. Since $f$ has finite integral, $\{f>0\}$ has non-empty interior. Then we choose $y_0$ and $r_0>0$ such that
    \begin{equation*}
        y_0+r_0B^n\subset \{f\ge M/2\}\subset \{ \varphi\leq -\log (M/2) \}.
    \end{equation*}
    For $s\in[\frac{M}{2}, M)$, we choose $y\in y_0+r_0B^n$ and
    \begin{equation*}
        \lambda=\frac{-\log s+\log M}{-\log(M/2)+\log M}\in (0,1],
    \end{equation*}
    which gives
    \begin{equation*}
        \varphi((1-\lambda)x_0+\lambda y)\le (1-\lambda)\varphi(x_0)+\lambda\varphi(y)\leq -\log s.
    \end{equation*}
    Therefore $(1-\lambda)x_0+\lambda y\in K_s$ and hence $r(K_s)\ge \lambda r_0$. Combining this with the basic inequality $\log (1+c)\ge c/2$, we have
    \begin{equation*}
        r(K_s)\ge \lambda r_0=\frac{r_0\log (1+\frac{M-s}{s})}{\log 2}\ge \gamma_0(M-s),
    \end{equation*}
    where $\gamma_0=r_0/(2M\log 2)$. For $s\in (0,M/2)$, we choose $\gamma=\gamma_0/2$ since $K_{M/2}\subset K_s$.
    \end{proof}

\begin{comment}
    \begin{proof} Here (i) follows from
Claim~\ref{ConvexFunctionsBasic} and $\{f\geq s\}=\{\varphi\leq -\log s\}$.

For (ii), we choose $x_0,y_0\in K_f$ and $r_0>0$ such that $\varphi(x_0)=-\log M=\inf \varphi$ and $y_0+r_0B^n\subset \{\varphi\leq -\log \frac{M}2\}$. It follows from the convexity of $\varphi$ that if  $s\in[\frac{M}2,M)$, then we have for $\varphi((1-\lambda)x_0+\lambda y)\leq -\log s$ for $\lambda=\frac{-\log s+\log M}{-\log \frac{M}2+\log M}$ and $y\in y_0+r_0B^n$, and hence
$$
r(\{f\geq s\})\geq  \lambda r_0=\frac{\log\left(1+\frac{M-s}s\right)}{\log 2}\cdot r_0\geq \gamma_0(M-s)
$$
for $\gamma_0=\frac{r_0}{2M\log 2}$ by $s\leq M$. Finally, if $s\in(0,M)$, then we can choose $\gamma=\gamma_0/2$ as $\{f\geq \frac{M}2\}\subset \{f\geq s\}$ if $s\in(0,\frac{M}2)$.
\end{proof}
\end{comment}

Then we move to the following main result of this section. We note that for positive $t$, Colesanti and Fragala \cite{ColesantiFragala} showed that
\begin{equation}\label{supcon-tneg-eq}
    f\oplus t\cdot g=e^{-(\varphi^*+t\psi^*)^*}.
\end{equation}
Rotem \cite{Rotem2020, Rotem2022} afterwards pointed out that the right hand side is also meaningful for negative $t$ with sufficiently small absolute value $|t|$; see also \cite{Uli25} for some generalization.

In the next theorem, we show how is the extended function $e^{-(\varphi^*+t\psi^*)^*}$ related to the sup-convolution, when $t$ is negative. As a consequence, we extend the notation $f\oplus t\cdot g$ for negative $t$, which can be viewed as the functional extension of parallel bodies of convex bodies.

\begin{theorem}\label{supcon-tneg}
Let $f=e^{-\varphi}$ and $g=e^{-\psi}$ be as assumed.
%Let $f=e^{-\varphi}\in\LC(\rn)$ with finite , nonzero $L^1$ norm, and let $g=e^{-\psi}\in \LC(\rn)$ be non-trivial  with compact support.
Then there exists $t_0>0$ such that $(\varphi^*+t\psi^*)^*$ is well-defined for $t\in (-t_0,0)$; moreover, $f_t=e^{-(\varphi^*+t\psi^*)^*}$ is the largest log-concave function $h$ such that $h\oplus |t|\cdot g\leq f$.
\end{theorem}

%%%%%%%%%revised proof (not yet finished)
\begin{comment}
    \begin{proof}
    Let $\varphi_t=(\varphi^*+t\psi^*)^*$. For completeness, we also prove \eqref{supcon-tneg-eq} if $t\geq 0$. We observe that
    \begin{equation*}
        \sup_{z=x+ty}f(x)g(y)^t=e^{-\theta(z)}
    \end{equation*}
    holds for the lower semicontinuous convex function $\theta(z)=\inf_{z=x+ty}(\varphi(x)+t\psi(y))$. Thus for all $p\in\rn$, \eqref{Legendre-stars} implies
    \begin{equation*}
        \begin{aligned}
            \varphi_t^*(p)=\varphi^*(p)+t\psi^*(p)&=\sup_{x\in \rn}\{\langle p, x\rangle-\varphi(x)\}+t\sup_{y\in\rn}\{\langle p,y\rangle-\psi(y)\}\\
            &=\sup_{x,y\in\rn}\{\langle p, x+ty\rangle-(\varphi(x)+t\psi(y))\}=\sup_{z\in\rn}\{\langle p,z\rangle -\theta(z)\}=\theta^*(p).
        \end{aligned }
    \end{equation*}
    Combining this with \eqref{Legendre-stars}, we have $\varphi_t=\theta$ and hence \eqref{supcon-tneg-eq}.

    For negative $t$, we first determine the parameter $t_0$.
\end{proof}
\end{comment}

\begin{comment}
\begin{theorem}
For log-concave functions $f,g$ on $\R^n$ such that $0<\int_{\R^n} f<\infty$, $f$ is upper semicontinuous and $g$ has compact support, there exists $t_0>0$ such that if $t\in(-t_0,0)$, then $(\varphi^*+t\psi^*)^*$ is a well-defined, and $e^{-(\varphi^*+t\psi^*)^*}$ is the largest log-concave function $h$ satisfying that $h\oplus |t|\cdot g\leq f$.
\end{theorem}
\end{comment}

%%%%%%%%%I need to read this proof again and revise it later.
\begin{proof} Let $f_t=e^{-\varphi_t}$ for $t>-t_0$ and $\varphi_t=(\varphi^*+t\psi^*)^*$ where $t_0>0$ is determined as follows.
\begin{comment}
For the sake of completeness, we also prove \eqref{supcon-tneg-eq} if $t\geq 0$. We observe that
$\sup_{x+t y=z} f(x)g(y)^t=e^{-\theta(z)}$ holds for the lower continuous convex function
$\theta(z)=\inf_{x+t y=z} (\varphi(x)+t\psi(y))$.
Thus, for
any $p\in \R^n$, we have (cf. \eqref{Legendre-stars})
\begin{align*}
\varphi_t^*(p)=&\varphi^*(p)+t\psi^*(p)=\sup_{x\in\R^n}\langle p,x\rangle-\varphi(x)+t\left(\sup_{y\in\R^n}\langle p,y\rangle-\psi(y)\right)\\
=&\sup_{x,y\in\R^n}\Big(\langle p,x+ty\rangle-\big(\varphi(x)+t\psi(y)\big)\Big)=\sup_{z\in\R^n}\langle p,z\rangle-\theta(z)
=\theta^*(p),
\end{align*}
proving \eqref{supcon-tneg-eq} by \eqref{Legendre-stars} and the lower semicontinuity of $\theta$ and $\varphi_t$.

For the case $t<0$, first we determine the parameter $t_0>0$.
\end{comment}
We choose a $w\in {\rm int}\,\{f>0\}$, and consider the convex function $\tilde{\varphi}(x)=\varphi(x-w)$ that is finite in a neighborhood of $o$. Therefore, Claim~\ref{ConvexFunctionsBasic} yields that $\tilde{\varphi}^*$ is coercive, which in turn yields the existence of  $\alpha>0$ and $\beta\in\R$ such that
\begin{equation}
\label{supcon-tneg-phi*low}
\tilde{\varphi}^*(x)\geq \alpha |x|+\beta
\end{equation}
for all $x\in\rn$. According to \eqref{Legendre-shift-byw}, we have
\begin{equation}
\label{supcon-tneg-tildephi*phi*}
\varphi^*(x)=\tilde{\varphi}^*(x)-\langle x,w\rangle.%\mbox{ \ for }x\in\R^n.
\end{equation}
Next, as $\dom\psi\subset RB^n$, there exists $\gamma>0$ such that $\psi\geq -\gamma$ (cf. Lemma~\ref{Len*-hL}). It follows that
$    \psi\geq {\bf 1}_{RB^n}^{\infty}-\gamma,
$
thus \eqref{Legendre-monotone} yields that
\begin{equation}
\label{supcon-tneg-psi*upp}
\psi^*(x)\leq  ({\bf 1}_{RB^n}^\infty-\gamma)^*(x)= R |x|+\gamma
\end{equation}
for all $x\in\rn$.

Therefore, we define
$$
t_0=\min\left\{\frac{\alpha}R,1\right\}.
$$
If $-t_0\leq t<0$, then \eqref{supcon-tneg-phi*low} and \eqref{supcon-tneg-psi*upp} yield that
$$
\tilde{\varphi}^*(x)+t\psi^*(x)\geq \beta-\gamma,
$$
and in turn, \eqref{supcon-tneg-tildephi*phi*} implies that
\begin{equation}
\label{supcon-tneg-varphit*-well-defined}
\varphi^*(x)+t\psi^*(x)\geq \beta-\gamma-\langle x,w\rangle
\end{equation}
for all $x\in\rn$. We conclude from \eqref{supcon-tneg-varphit*-well-defined} that the proper lower semicontinuous convex function $\varphi_t=(\varphi^*+t\psi^*)^*$ is well-defined if $t\geq -t_0$, and according to \eqref{psi**-sup-linear}, it satisfies
\begin{equation}
\label{supcon-tneg-varphit*-def}
\varphi_t^*=(\varphi^*+t\psi^*)^{**}\leq \varphi^*+t\psi^*.
\end{equation}
Now, \eqref{supcon-tneg-varphit*-def} yields that $\varphi_t^*+|t|\psi^*\leq \varphi^*$, and hence $f_t\oplus |t|\cdot g\leq f$ (cf. \eqref{supcon-tneg-eq}).

On the other hand, let $h=e^{-\theta}$ be arbitrary log-concave function on $\R^n$ such that $h\oplus |t|\cdot g\leq f$, and hence we deduce from \eqref{supcon-tneg-eq}
that
\begin{equation}\label{theta}
    (\theta^*+|t|\psi^*)^*\geq \varphi.
\end{equation}
Since $\theta^*+|t|\psi^*$ is a lower semicontinuous convex function, $(\theta^*+|t|\psi^*)^{**}=\theta^*+|t|\psi^*$. Therefore, \eqref{theta} and \eqref{Legendre-monotone} yield $\theta^*+|t|\psi^*\leq \varphi^*$, and in turn $\theta^*\leq \varphi^*+t\psi^*$. Then we have
 \begin{equation*}
    \theta\ge \theta^{**}\ge (\varphi^*+t\psi^*)^*=\varphi_t,
 \end{equation*}
 which proves that $h\leq f_t$.
\end{proof}

\begin{remark}
    The condition that $g$ has compact support is necessary in Lemma~\ref{supcon-tneg}, as otherwise it is possible that for any $t<0$, no log-concave $h$ exists such that $h\oplus |t|\cdot g\leq f$, and $(\varphi^*+t\psi^*)^*$ is not well-defined. For example, this happens if $p>2$, $f(x)=e^{-|x|^p/p}$ and $g(x)=e^{-|x|^2/2}$, as $\psi^*(x)=|x|^2/2$ and $\varphi^*(x)=|x|^{p'}/p'$ where $\frac1p+\frac1{p'}=1$ and  $p'\in(1,2)$.
\end{remark}

\begin{comment}
    \noindent{\bf Remarks.}
\begin{itemize}
%\item Using the $f$, $g$ and $t_0$ in Theorem~\ref{supcon-tneg}, we define $f\oplus t\cdot g$ as in \eqref{sup-conv-tpos} if $t\geq 0$, and the largest log-concave function $h$ satisfying that $h\oplus |t|\cdot g\leq f$
%if $-t_0\leq t<0$, and hence for any $t\geq -t_0$, we have
%\begin{equation}
%\label{supcon-tneg-eq}
%f\oplus t\cdot g=e^{-(\varphi^*+t\psi^*)^*}
%\end{equation}
%where \eqref{supcon-tneg-eq} is due to
%Colesanti and Fragala \cite{ColesantiFragala} if $t\geq 0$.
\item The condition that $g$ has compact support is necessary in Lemma~\ref{supcon-tneg}, as otherwise it is possible that for any $t<0$, no log-concave $h$ exists such that $h\oplus |t|\cdot g\leq f$, and $(\varphi^*+t\psi^*)^*$ is not well-defined. For example, this happens if $p>2$, $f(x)=e^{-|x|^p/p}$ and $g(x)=e^{-|x|^2/2}$, as $\psi^*(x)=|x|^2/2$ and $\varphi^*(x)=|x|^{p'}/p'$ where $\frac1p+\frac1{p'}=1$ and  $p'\in(1,2)$.
\end{itemize}
\end{comment}

Finally, let $\theta$ be any proper convex function on $\rn$. For $p\in \dom\theta$ and $x\in\rn$, the recession or horizon function of $\theta$ at $x$ is defined by
\begin{equation}
\label{horizon-function}
\bar{\theta}(x)=\lim_{\lambda\to\infty}\frac{\theta(p+\lambda x)-\theta(p)}{\lambda}=\lim_{\lambda\to\infty}\frac{\theta(p+\lambda x)}{\lambda},
\end{equation}
where the limit exists and does not depend on the choice of $p$. Then $\bar{\theta}$ is a well-defined convex  one-homogeneous function, and its epigraph is the recession cone of the epigraph of $\theta$ if $\theta$ is also lower semicontinuous.

The next lemma shows that the recession function of $\theta^*$ is the support function of $\dom \theta$.

\begin{lemma}\label{Len*-hL}
If $\theta$ is a proper convex function  on $\rn$, then  $\overline{\theta^*}(x)=h_{\dom\theta}(x)$ for all $x\in\rn$.
\end{lemma}

\begin{proof}
By the definition of the Legendre transform, we have
    \begin{equation*}
        \theta^*(x)=\sup_{y\in\dom\theta}\{\langle x,y\rangle -\theta(y)\}\leq \sup_{y\in \dom\theta}\{\langle x,y\rangle\}-\inf\theta\leq h_{\dom\theta}-\inf\theta.
    \end{equation*}
It follows from the positive one-homogeneity of $h_{\dom\theta}$ that
\begin{equation*}
\overline{\theta^*}(x)=\lim_{\lambda\rightarrow +\infty}\frac{\theta^*(\lambda x)+\inf \theta}{\lambda}\leq h_{\dom\theta}(x).
\end{equation*}

On the other hand, for all $y\in\dom\theta$ and $\lambda>0$,
    \begin{equation*}
        \frac{\theta^*(\lambda x)}{\lambda}\ge \langle x,y\rangle-\frac{\theta(y)}{\lambda}.
    \end{equation*}
    Letting $\lambda\rightarrow+\infty$ and taking supreme on $y$, we obtain $\overline{\theta^*}\ge h_{\dom \theta}$, which concludes the proof of Lemma~\ref{Len*-hL}.
\end{proof}

\section{Chord integrals and measures for convex bodies}
\label{secChordMeasureBodies}

In this section, we recall some results in \cite{LXYZ2020} about the chord integral $I_q(K)$ for convex bodies. The main result of this section is Theorem~\ref{thin-body-estimate0}, which proves the crucial estimate in terms of the diameter and the inradius and will be used in Theorem \ref{variation}.

Let $K$ be a convex body in $\rn$. For $u\in S^{n-1}$ and $y\in \R^n$, we define the X-ray function
\begin{equation}
\label{XKyu-def}
X_K(y,u):=\tH^1\big(K\cap(y+\R u)\big),
\end{equation}
and hence $X_K(y,u)>0$ if $y\in ({\rm int}\,K)|u^\bot$, and $X_K(y,u)=0$ if $y\not\in K|u^\bot$. %In particular, for fixed $u\in\sn$ and $y\in u^{\perp}$, the X-ray function is the difference between graph functions (c.f. \eqref{graph functions}), which is
%\begin{equation*}
%    X_K(y,u)=b_K(y)-a_K(y).
%\end{equation*}

For $q>0$, Lutwak, Xi, Yang, Zhang \cite{LXYZ2020} shows that
\begin{equation}
\label{IqK-X-ray-rep}
I_q(K)=\frac{1}{n\omega_n}\int_{\sn}\int_{u^{\perp}}X_K(y,u)^q\,d\tH^{n-1}(y)\,du.
\end{equation}
We note that $I_q(K)$ is also well-defined for convex sets, while \eqref{IqK-X-ray-rep} indicates that $I_q(K)>0$ if and only if $K$ has non-empty interior.

It follows from \eqref{IqK-X-ray-rep} that, for $\lambda>0$, $w\in\rn$ and $K\subset K^\prime$, we have
\begin{align}
    \label{IqK-homogeneous}
&I_q(\lambda K)=\lambda^{q+n-1}I_q(K),\\
\label{IqK-trans-inv}
&I_q(K+w)=I_q(K),\\
\label{IqK-monotone}
&I_q(K)\leq I_q(K^\prime).
\end{align}
Moreover, for a convex compact set $K\subset\rn$ and a sequence $(K_m)$ of convex compact sets with $K_m\rightarrow K$, we have
\begin{equation}\label{IqK-continuous}
\lim_{m\to \infty}I_q(K_m)=I_q(K).
\end{equation}

\begin{comment}

It follows that if $K\subset K'$ for a convex body $K'\subset\R^n$, $w\in\rn$ and $\lambda>0$, then
\begin{align}
I_q(\lambda K)=&\lambda^{q+n-1}I_q(K)\mbox{ \ and }I_q(K)\leq I_q(K'),\\
%\label{IqK-translate}
%I_q(K+w)=&I_q(K)\\
\lim_{m\to \infty}I_q(K_m)=&I_q(K)\mbox{ \ if $\lim_{m\to \infty}K_m=K$ for convex bodies $K_m\subset\R^n$}
\end{align}
where \eqref{IqK-continuous} follows from \eqref{IqK-homogeneous}.
In some formulas, it is convenient to set $I_q(\emptyset)=0$.

     For a convex body $K\subset\rn$, $z\in K$ and $u\in S^{n-1}$,  \cite{LXYZ2020} defines $\rho_{K,z}(u)=\max\{\lambda\geq 0:z+\lambda u\in K\}$, and if $p>-1$, then the dual mixed volume with respect to $z$ is
\begin{equation}
\widetilde{V}_p(K,z):= \frac1n\int_{S^{n-1}}\rho_{K,z}(u)^p\,du.
\end{equation}
In the case $p=0$, we set $0^0=0$, and for $z\in\partial K'$ and $u\in \sn$, we have $\rho_K(z,u)>0$ if $\langle u,\nu_K(z)\rangle<0$, and $\rho_K(z,u)=0$ if $\langle u,\nu_K(z)\rangle>0$. Therefore, as examples, we have

Possibly, $\widetilde{V}_p(K,z)=\infty$ if $z\in\partial K$ and $p\in(-1,0)$, but Lemma~4.9 in \cite{LXYZ2020} says that
\begin{equation}
\int_{\partial K}\widetilde{V}_p(K,z)\,d\tH^{n-1}(z)<\infty \mbox{ \ \ \ if }p>-1.
\end{equation}
\end{comment}

The following lemma concerns the behavior of $X_K^q$ under dilations of $K$.
We will use it when applying the generalized dominated convergence theorem
to level sets of log-concave functions.

\begin{lemma}\label{Xi-LYZ5.4}\cite[Lemma 5.4]{LXYZ2020}
 Let $q>0$ and $K\subset \rn$ be a convex body with $o\in {\rm int}\,K$. Suppose $c>0$ is a constant and $|t|$ is sufficiently small such that $1-c|t|>0$. For $u\in\sn$ and $z\in u^{\perp}$,  let
\begin{equation*}
\theta_t(z,u)=\frac{1}{|t|}\Big(X_{(1+c|t|)K}(z,u)^q-X_{(1-c|t|)K}(z,u)^q\Big).
\end{equation*}
Then the limit $\lim_{t\rightarrow0}\phi_t(y,u)$ is integrable and
\begin{equation*}
\lim_{t\rightarrow 0}\int_{\sn}\int_{u^{\perp}}\theta_t(z,u)d\tH^{n-1}(z)du=\int_{\sn}\int_{u^{\perp}}\lim_{t\rightarrow 0}\theta_t(z,u)d\tH^{n-1}(z)du.
\end{equation*}
\end{lemma}

For $q>0$, Lutwak, Xi, Yang and Zhang~\cite{LXYZ2020} defined the
$q$-th chord measure of $K$ in terms of dual quermassintegrals
(cf. Section~\ref{dmv}) by
\begin{equation}\label{Fq-boundary-density}
    F_q(K,\eta)=\frac{2q}{\omega_n}
    \int_{\nu_K^{-1}(\eta)}
    \widetilde V_{q-1}(K,z)\,d\tH^{n-1}(z)
\end{equation}
for every Borel set $\eta\subset\sn$.
Recall from \eqref{IqK-q1-qn+1} that $I_1(K)=V(K)$ and
$I_{n+1}(K)$ is proportional to $V(K)^2$. Correspondingly,
$F_1(K,\cdot)=S(K,\cdot)$, while $F_{n+1}(K,\cdot)$ is proportional
to $S(K,\cdot)$.

The weight $\widetilde V_{q-1}(K,z)$ also appears in the following
boundary integral representation of $I_q(K)$
\cite[Theorem~4.3]{LXYZ2020}:
\begin{equation}\label{Lemma4.8}
    I_q(K)=\frac{2q}{(n+q-1)\omega_n}
    \int_{\partial K}h_K(\nu_K(z))\widetilde V_{q-1}(K,z)\,d\tH^{n-1}(z).
\end{equation}

The following formula for the first variation of $I_q$ was obtained by
Lutwak, Xi, Yang and Zhang.

\begin{theorem}\cite[Theorem 5.5]{LXYZ2020}
\label{IqK-variation}
If $q>0$, $K\subset\R^n$ is a convex body, and $L\subset \rn$ is a compact convex set with $o\in L$, then
 $K_t=K\oplus t\cdot L$ (cf. \eqref{KoplustL-h}) satisfies
 \begin{equation}
 \label{IqK-variation-eq}
\lim_{t\to 0}\frac{I_q(K_t)-I_q(K)}t=\frac{2q}{\omega_n}\int_{\partial K}h_L(\nu_K(x))\widetilde{V}_{q-1}(K,x)\,dx.
 \end{equation}
\end{theorem}
The variational formula and the translation invariance of $I_q$ imply that
the centroid of $F_q(K,\cdot)$ is at the origin
(cf.~\cite[Corollary~4.11]{LXYZ2020}), that is,
\begin{equation}\label{centroid-chord-measure-K}
\int_{\partial K}\nu_K(x)\widetilde{V}_{q-1}(K,x)\,dx=o.
\end{equation}

The following identity was stated in \cite[Lemma~5.3]{LXYZ2020} for continuous
functions, and the case of bounded Borel functions follows via $\tH^{n-1}$ a.e. pointwise approximation by continuous functions.

\begin{lemma}\cite[Lemma 5.3]{LXYZ2020}\label{Lemma5.3}
    Let $q>0$ and $K\subset\rn$ be a convex body. Suppose {$\ell:\sn\rightarrow \tr$} is a Borel function. Then
    \begin{equation*}
        2n\int_{\partial K} { \ell(\nu_K(z))}\widetilde{V}_{q-1}(K,z)d\tH^{n-1}(z)=\int_{\sn}\int_{\partial K} { \ell(\nu_K(z))}X_K(z,u)^{q-1}d\tH^{n-1}(z)du.
    \end{equation*}
\end{lemma}

\begin{comment}
    For $q>0$ and bounded and Borel measurable function $g:S^{n-1}\to\R$,
Lemma 4.8, Lemma~5.3 and Corollary~4.11  in \cite{LXYZ2020} yield that
\begin{align}
\label{Lemma5.3}
2n\int_{\partial K}
g(\nu_K(x))\widetilde{V}_{q-1}(K,x)\,dx=&
\int_{S^{n-1}}\int_{\partial K}
g(\nu_K(x))X_{K}(x,u)^{q-1}dx\,du,\\
\end{align}
We note that \eqref{Lemma5.3} was only proved for a continuous function $g$ in \cite{LXYZ2020}, but as
$\widetilde{V}_{q-1}(K,\cdot)\in L^1(\partial K,\tH^{n-1})$ for $q>0$ (cf. \eqref{inttildeVp-finite}), the statement holds for any Borel measurable $g$ by Urysohn's lemma.
The first variation of $I_q(K)$ was described by Theorem~5.5 in  \cite{LXYZ2020}:

We observe that \eqref{IqK-variation-eq} with $L=K$ is consistent with \eqref{Lemma4.8}, and that \eqref{Lemma4.8}, \eqref{centroid-chord-measure-K} and \eqref{IqK-variation-eq} are provided in terms of the associated chord measure $F_q(K,\cdot)$ on $S^{n-1}$ in \cite{LXYZ2020} where
\begin{equation}
F_q(K,\eta)=\frac{2q}{\omega_n}
\int_{\partial K\cap\nu_K^{-1}(\eta)}
\widetilde V_{q-1}(K,z)\,d\tH^{n-1}(z),
\qquad \eta\subset\sn\text{ Borel}.
\end{equation}
We note that $I_1(K)=V(K)$ (cf. \eqref{IqK-q1-qn+1}), and \eqref{Vtilde0-one} yields that
$F_1(K,\cdot)=S_K(\cdot)$
where $S_K$ is the classical surface area measure.

The next statement from \cite{LXYZ2020} is frequently used when applying the Generalized Lebesgue Dominated Convergence theorem to level sets of log-concave functions.
\end{comment}

Our final statement about the chord integral $I_q(K)$ is a novel crucial estimate showing that that the chord integral is small for thin bodies.
We recall that the inradius $r(K)$ is the maximal radius of Euclidean balls in $K$, and $D(K)$ is the diameter of $K$ (cf. Section \ref{Closed convex sets}).

\begin{theorem}
\label{thin-body-estimate0}
Let $q>0$ and $q'=\min\{q,1\}$. There exists a constant $c_{n,q}>0$,
depending only on $n$ and $q$, such that for every convex body $K\subset\rn$,
%For any $q>0$, there exists $c_{n,q}>0$ depending on $n$ and $q$ such that if $q'=\min\{q,1\}$ and $K\subset\rn$ is a convex body, then
\begin{equation}
\label{thin-body-estimate-eq0}
I_q(K)\leq c_{n,q}D(K)^{n+q-1-q'}r(K)^{q'}.
\end{equation}
\end{theorem}
\begin{proof}

By translation invariance, we may assume that the John ellipsoid $E$ of $K$
is centered at the origin. Then $E\subset K\subset nE$.
Let $w\in S^{n-1}$ be a unit vector along a shortest semi-axis of $E$.
Since $K\subset nE$, then for all $x\in K$, we have
\begin{equation}\label{thin-body-estimate-strip}
    |\langle x,w\rangle|\leq nr(K).
\end{equation}
Moreover, for all $u\in\sn$,
\begin{equation}\label{proj-estimate}
    \tH^{n-1}(K|u^{\perp})\leq \omega_{n-1}D(K)^{n-1}.
\end{equation}

We first consider $q\ge 1$ and hence $q^\prime=q$. Since $X_K(y,u)\leq D(K)$ for all $u\in\sn$ and $y\in u^{\perp}$, we have $X_K(y,u)^{q-1}\leq D(K)^{q-1}$. Together with \eqref{IqK-X-ray-rep} and $I_1(K)=V(K)$, we have
\begin{equation}\label{Iq-V-estimate}
    I_q(K)\leq \frac{D(K)^{q-1}}{n\omega_n}\int_{\sn}\int_{u^{\perp}}X_K(y,u)d\tH^{n-1}(y)du=D(K)^{q-1}V(K).
\end{equation}
Then \eqref{thin-body-estimate-strip} and \eqref{proj-estimate} yield
\begin{equation*}
    I_q(K)\leq 2nr(K)\tH^{n-1}(K|w^{\perp})D(K)^{q-1}\leq 2n\omega_{n-1}D(K)^{n+q-2}r(K).
\end{equation*}

Next we consider $q\in(0,1)$ and hence $q^\prime=q$. By \eqref{thin-body-estimate-strip},
\begin{equation}\label{X-r}
    X_K(y,u)|\langle u, w\rangle|\leq 2nr(K).
\end{equation}
Applying \eqref{X-r} in \eqref{IqK-X-ray-rep}, together with \eqref{proj-estimate} , we obtain
\begin{equation}\label{Iq-estimate-stripe}
\begin{aligned}
    I_q(K)
    \leq \frac{(2nr(K))^q\omega_{n-1}D(K)^{n-1}}{n\omega_n}
    \int_{\sn} |\langle u,w\rangle|^{-q}\,du. %\\
    %&= \frac{2(n-1)(2nr(K))^q\omega_{n-1}^2D(K)^{n-1}}{n\omega_n}
    %\int_0^1 s^{-q}(1-s^2)^{(n-3)/2}\,ds.
\end{aligned}
\end{equation}
By the spherical coordinates with polar axis $w$,
\begin{equation*}
\begin{aligned}
        \int_{\sn}|\langle u,w\rangle|^{-q}du&=2(n-1)\omega_{n-1}\int_0^1t^{n-2}(1-t^2)^{-(q+1)/2}dt\\
        &=(n-1)\omega_{n-1}\beta\big(\frac{n-1}{2}, \frac{1-q}{2}\big),
\end{aligned}
\end{equation*}
where $\beta(\cdot, \cdot)$ is the beta function. Combining this with \eqref{Iq-estimate-stripe},
there exists $c_{n,q}$ such that
\begin{equation*}
    I_q(K)\leq c_{n,q}D(K)^{n-1}r(K)^{q}. \qedhere
\end{equation*}
\end{proof}

\section{Chord integrals and measures for log-concave functions}
\label{secChordMeasuresFunctions}

We recall that $\LC(\rn)$ denotes the family of log-concave and upper semicontinuous functions on $\rn$. Throughout this section, we always use a  $f=e^{-\varphi}\in\LC(\rn)$ with $\varphi\in{\rm Conv}_c(\rn)$  and $M:=\max f$. Moreover, we write $K_s=\{f\ge s\}$ for $s>0$ and $K_f= {\rm supp} f$.

For $q>0$, and such $f$, Ba$\hat{\rm e}$ta and Cai \cite{BaetaCai} defined
\begin{equation}
\label{Iqf-def}
I_q(f):=\int_0^MI_q(\{f\geq s\})\,ds.
\end{equation}
We first show some basic properties of $I_q(f)$, which were  also mentioned in \cite{BaetaCai}.

\begin{claim}\label{Iqf-basiscs}
Let $q>0$.
%and $f=e^{-\varphi}\in\LC(\rn)$ with   finite, nonzero $L^1$ norm.
Then the following hold.
\begin{enumerate}\addtolength{\itemsep}{3pt}
\item $I_q(f)<\infty$.
\item $I_q(\lambda f)=\lambda I_q(f)$ for $\lambda>0$.
\item $I_q(f_w)=I_q(f)$ for $f_w(x)=f(x+w)$ and $w\in\rn$.

%For every $\lambda>0$, we have $I_q(\lambda f)=\lambda I_q(f)$. Writing $f_w(x)=f(x+w)$ for $w\in\rn$, we also have $I_q(f_w)=I_q(f)$.

\item $I_q(e^{-\varphi_k})\to I_q(f)$ whenever a sequence
    $(\varphi_k)$ in ${\rm Conv}_c(\rn)$ epiconverges to $\varphi$.

%$I_q(\lambda f)=\lambda I_q(f)$ for $\lambda>0$ and, $I_q(f_w)= I_q(f)$ where $w\in\rn$ and $f_w(x)=f(x+w)$;
%\item $I_q(f)=\lim_{k\to\infty}I_q(e^{-\varphi_k})$ whenever $\varphi_k\xrightarrow{\rm epi} \varphi$ for  $\varphi_k\in {\rm Conv}_c(\R^n)$, $k\in\N$.
\end{enumerate}
\end{claim}

\begin{proof}

Assertion (2) follows directly from \eqref{chord f-integral formula}.
Assertion (3) follows from the definition of $I_q(f)$ and the translation
invariance of $I_q(K)$ (cf. \eqref{Iqf-def} and \eqref{IqK-trans-inv}).

Assertion (1) was proved in \cite{BaetaCai}. It also follows from the
estimate used below to prove (4). Lemma~\ref{epiconvergence-property} implies the existence of $\alpha>0$ and $\beta\in\R$ such that
\begin{equation*}
    \varphi(x)\ge \alpha |x|+\beta,~~\text{and}~~\varphi_k(x)\ge \alpha |x|+\beta
\end{equation*}
for all $x\in\rn$ and $k\in \mathbb{N}$. Thus $f$ and all $e^{-\varphi_k}$
are bounded above by $M^\prime=e^{-\beta}$. For $0<s\leq M^\prime$, we have
\begin{equation*}
    \{e^{-\varphi_k}\ge s\}\subset \frac{|\log s+\beta|}{\alpha} B^n,
\end{equation*}
which yields
\begin{equation}\label{dmc-estimate}
    I_q(\{e^{-\varphi_k}\ge s\})\leq \Big(\frac{|\log s+\beta|}{\alpha}\Big)^{n+q-1}I_q(B^n).
\end{equation}

Moreover, \eqref{IqK-continuous} shows that for almost all $s\in (0,M^\prime]$,
\begin{equation}\label{pointwise}
    \lim_{k\rightarrow \infty} I_q(\{e^{-\varphi_k}\ge s\})=I_q(\{f\ge s\}).
\end{equation}

Since $|\log s+\beta|^{n+q-1}$ is integrable with respect to $s$ over $(0, M^\prime]$, together with \eqref{dmc-estimate} and \eqref{pointwise}, Lebesgue's Dominated Convergence theorem yields
\begin{equation*}
    \lim_{k\to\infty}\int_0^{M^\prime} I_q(\{e^{-\varphi_k}\geq s\})\,ds=\int_0^{M^\prime} I_q(\{e^{-\varphi}\geq s\})\,ds. \qedhere
\end{equation*}
%which concludes the proof.
\begin{comment}
    Here (ii) readily holds (cf. \eqref{IqK-homogeneous}). For (i) and (iii),
Lemma~\ref{epiconvergence-property} implies the existence of $\alpha>0$ and $\beta\in\R$ such that $\varphi(x),\varphi_k(x)\geq \alpha\|x\|+\beta$ for any $x\in\R^n$ and $k\in\N$, and hence $\max f,\max f_k\leq M:=e^{-\beta}$ and $\{f\geq s\},\{f_k\geq s\} \subset \frac{|\log s+\beta|}{\alpha}\,B^n$ for $f_k=e^{-\varphi_k}$ and $s\in(0,M]$. As $\int_0^M|\log s+\beta|^{q+n-1}\,ds<\infty$ (cf. \eqref{IqK-homogeneous}), we deduce (i), and the pointwise upper bound in Lebesgue's Dominated Convergence theorem in order to prove
$$
\lim_{k\to\infty}\int_0^\infty I_q(\{e^{-\varphi_k}\geq s\})\,ds=\int_0^\infty I_q(\{e^{-\varphi}\geq s\})\,ds.
$$
 On the other hand, for any $s>0$ with $s\neq \max f$, $\{e^{-\varphi_k}\geq s\}$ tends to $\{e^{-\varphi}\geq s\}$ by Definition~\ref{epiconvergence-def}, and hence
\eqref{IqK-continuous} yields the required pointwise limit.
\end{comment}
\end{proof}

In the rest of the section, we assume, in addition, that $\int_{\rn}f>0$, and hence $\varphi\in{\rm Conv}_c^n(\rn)$.

We recall Federer's coarea formula here. For any Borel function
$\zeta$ on $\R^n$ that is either nonnegative or bounded, applying
Federer's coarea formula to $f$ on $\operatorname{int} K_f$ gives
\begin{equation}\label{coarea-eq}
    \int_0^M \int_{\operatorname{int} K_f\,\cap\,\partial K_s}
    \zeta(z)\,d\tH^{n-1}(z)\,ds
    = \int_{K_f} \zeta(x) f(x) |\nabla\varphi(x)|\,dx,
\end{equation}
where we recall that $K_s=\{f\ge s\}$ and $K_f=\supp f$.

%We recall that Federer's coarea formula for locally Lipschitz functions yields that if $f$ is  a log-concave function  on $\R^n$ with $0<\int_{\R^n} f<\infty$ and $M=\sup f$, and $\zeta$ is a Borel measurable function on $\R^n$ that is either non-negative or bounded, then

\begin{claim}
\label{exterior-normal}
For $\tH^1$-almost all $s\in (0,M)$, the following hold.
\begin{enumerate}
\item  For $\tH^{n-1}$-almost every
$x\in\partial K_s\cap\operatorname{int} K_f$, $\varphi$ is
differentiable at $x$ with $\nabla\varphi(x)\neq 0$, and the unique
outer unit normal to $K_s$ at $x$ is given by
\[
    \nu_{K_s}(x)=\frac{\nabla\varphi(x)}{|\nabla\varphi(x)|}.
\]
\item $f(x)>s$ for $\tH^{n-1}$-almost every
$x\in\partial K_s\cap\partial K_f$.
\end{enumerate}
\end{claim}

\begin{comment}
    \begin{claim}
\label{exterior-normal}
Let $f=e^{-\varphi}$ be an upper semicontinuous log-concave function  on $\R^n$ with $0<\int_{\R^n} f<\infty$ and $M=\max f$. For $\tH^1$ a.e. $s\in (0,M)$, we have that
\begin{enumerate}
\item[(i)]  for $\tH^{n-1}$ a.e. $x\in (\partial \{f\geq s\})\cap({\rm int}\,K_f)$, the gradient $\nabla\varphi(x)$ exists and $\frac{\nabla\varphi(x)}{|\nabla\varphi(x)|}$ is the unique exterior unit normal at $x$ to $\{f\geq s\}$ (cf. Claim~\ref{ConvexFunctionsBasic});
\item[(ii)] for $\tH^{n-1}$ a.e. $x\in (\partial \{f\geq s\})\cap (\partial K_f)$, we have $f(x)>s$.
\end{enumerate}
\end{claim}
\end{comment}

\begin{proof}
Here (1) follows from Claim~\ref{ConvexFunctionsBasic} and applying the coarea formula \eqref{coarea-eq} in the case when $\xi=\mathbf{1}_{\Omega'}$ where $\Omega'$ is the Borel set of points $x\in {\rm int}\,K_f$ where $\nabla\varphi(x)$ exists, and hence $\tH^{n-1}(K_f\backslash \Omega')=0$.

For (2), if $x\in(\partial'K_s)\cap\partial K_f$ for some $s\in(0,M)$, then $K_s\subset K_f$ yields that $x\in \partial'K_f$, as well, with the same exterior unit normal. We consider the Borel set $D=\{x\in\partial K_f:\exists \,s\in(0,M),\;x\in\partial' K_s\}$,
and the Borel function $\tilde{f}:D\to(0,M)$ defined by $\tilde{f}(x)=\sup \{s\in(0,M),\;x\in\partial' K_s\}\leq f(x)$. On the one hand, the set
$$
\Sigma=\big\{s\in(0,M):\tH^{n-1}(\{x\in D\cap\partial K_s:\tilde{f}(x)=s\})>0\big\}
$$
is countable as $\partial K_f$ is the countable union of sets of finite $\tH^{n-1}$ measure. On the other hand, if $s\in (0,M)\backslash \Sigma$, then for $\tH^{n-1}$ a.e. $x\in (\partial K_s )\cap (\partial K_f)$, we have $x\in \partial'K_s$ and $\tilde{f}(x)>s$,
and for any such $x$, we may choose
$\tilde{s}=\frac12(\tilde{f}(x)+s)$, proving (2).
\end{proof}

We now define the functional chord measures $\Fqe(f,\cdot)$ on $\rn$
and $\Fqs(f,\cdot)$ on $\sn$ in terms of the dual quermassintegrals
recalled in Section~\ref{dmv}.

\begin{comment}
    To consider the functional chord measures $\Fqe(f,\cdot)$ on $\rn$ and $\Fqs(f,\cdot)$ on $\sn$, let $q>0$ and  $f=e^{-\varphi}\in\LC(\rn)$ such that $0<\int_{\R^n}<\infty$, and set $M=\max f$ and $K_s=\{f\geq s\}$ for $s\in(0,M]$.
 The definitions of these measures involve $K_f=\{f>0\}$ and the dual
quermassintegral
\[
\widetilde{V}_{q-1}(K,z)
=\frac{1}{n}
\int_{\{u\in\sn:\rho_{K,z}(u)>0\}}
\rho_{K,z}(u)^{q-1}\,du,
\qquad q>0,
\]
where $K$ is a convex body, $z\in K$, and
$\rho_{K,z}(u)=\max\{t\geq0:z+tu\in K\}$. We note that $\widetilde{V}_{q-1}(K,z)$ might be infinite if $q\in(0,1)$ and $z\in\partial K$, but the integrals in Definitions~\ref{def-fqe-intro} and \ref{def-fqs-intro}, and, in turn, the measures $\Fqe(f,\cdot)$ and $\Fqs(f,\cdot)$, are always finite (cf. Remark~\ref{Fqe-Fqs-welldefined-remark}).
\end{comment}

\begin{definition}
\label{def-fqe-intro}
Let $q>0$ and let $f=e^{-\varphi}\in\LC(\rn)$ have finite, nonzero
$L^1$ norm. Set $M=\max f$ and $K_s=\{f\ge s\}$ for $0<s\le M$.
The Euclidean $q$-th chord measure of $f$ is the Borel measure
$\Fqe(f,\cdot)$ on $\rn$ given by
\begin{equation*}
\Fqe(f,\B)=MI_q(K_M)\delta_o(\B)+\frac{2q}{\omega_n}\int_{ \{x:0<f(x)<M, \nabla\varphi(x)\in \B\} }f(x)\tilde{V}_{q-1}(K_{f(x)},x)dx,
\end{equation*}
for every Borel set $\B\subset\rn$.
 %, $M=\max f$ and $K_s=\{f\ge s\}$.
%for a Borel set $B\subset\rn$ where $M=\|f\|_{\infty}$ and $K_s$ denotes the super level set $\{f\ge s\}$.
\end{definition}

\begin{definition}
\label{def-fqs-intro}
Let $q>0$ and let $f=e^{-\varphi}\in\LC(\rn)$ have finite, nonzero
$L^1$ norm. Set $K_s=\{f\ge s\}$.
The spherical $q$-th chord measure of $f$ is the Borel measure
$\Fqs(f,\cdot)$ on $\sn$ given by
\begin{equation*}
\Fqs(f,\eta)=\frac{2q}{\omega_n}\int_{\nu_{K_f}^{-1}(\eta)}\Big(\int_0^{f(x)}\widetilde{V}_{q-1}(K_s,x)ds\Big)d\tH^{n-1}(x),
\end{equation*}
for every  Borel set $\eta\subset\sn$.
\end{definition}

We call the pair $(\Fqe(f,\cdot),\Fqs(f,\cdot))$ the functional
$q$-th chord measure of $f$. For example, if $f=M\chi_K$ for a convex
body $K$, then $K_s=K$ for $0<s\le M$, and the definitions give
\[
    \Fqe(f,\cdot)=M I_q(K)\delta_o,
    \qquad
    \Fqs(f,\cdot)=M F_q(K,\cdot).
\]
If $f$ is essentially continuous (that is, $f$ vanishes
$\tH^{n-1}$-almost everywhere on $\partial K_f$), then
$\Fqs(f,\cdot)\equiv 0$.

 For a Borel function $\xi:\rn\to[0,\infty)$, applying the coarea
formula~\eqref{coarea-eq} to the integral in
Definition~\ref{def-fqe-intro}, we obtain
\begin{align}
    \label{xi-integral-Fe-Rn}
\int_{\rn}\xi\,d\Fqe(f,\cdot)=& MI_q(K_M)\xi(o)+\frac{2q}{\omega_n}\int_{\{0<f(x)<M\}}\xi\left(\nabla\varphi(x)\right) f(x) \widetilde{V}_{q-1}(K_{f(x)},x)\,dx\\
\label{xi-integral-Fe-levels}
=&MI_q(K_M)\xi(o)+\frac{2q}{\omega_n}\int_0^M \int_{(\partial K_s)\cap {\rm int}\,K_f}\frac{\xi\left(\nabla\varphi(x)\right)}{|\nabla\varphi(x)|} \widetilde{V}_{q-1}(K_s,x)\,dx\,ds.
\end{align}
For a Borel function $\zeta:\sn\to[0,\infty)$,
Definition~\ref{def-fqs-intro} gives
\begin{align}
\label{zeta-integral-Fqs-sphere}
\int_{\sn}\zeta\,d\Fqs(f,\cdot)=&\frac{2q}{\omega_n}\int_0^{M}\int_{(\partial K_s)\cap \partial K_f}\zeta\left(\nu_{K_s}(x)\right)
\widetilde V_{q-1}(K_s,x)\,
    d\tH^{n-1}(x)\,ds.
\end{align}

\begin{comment}

In particular, the pair $(\Fqe(f,\cdot), \Fqs(f,\cdot))$ is understood as the chord measures for the log-concave function $f$.
If  $\xi:\R^n\to[0,\infty)$ and $\zeta:\sn\to[0,\infty)$ are Borel measurable functions, then we deduce from
Definitions~\ref{def-fqe-intro} and \ref{def-fqs-intro}, from $\widetilde{V}_{q-1}(K,\cdot)\in L^1(\partial K,\tH^{n-1})$ (cf. \eqref{inttildeVp-finite}) and from applying  the coarea formula \eqref{coarea-eq} in the case of $\Fqe(f,\cdot)$ the following integral representations (see also Claim~\ref{exterior-normal} for well-definedness):
\end{comment}

\begin{remark}\label{Fqe-Fqs-welldefined-remark}
The total mass formula in Theorem~\ref{mass0} and the first moment
estimate in Proposition~\ref{first-moment-finite} imply that both
$\Fqe(f,\cdot)$ and $\Fqs(f,\cdot)$ are finite measures for every $q>0$.
These results also imply that the integrals in \eqref{xi-integral-Fe-Rn},
\eqref{xi-integral-Fe-levels}, and \eqref{zeta-integral-Fqs-sphere}
are finite whenever $\xi$ and $\zeta$ are real-valued Borel functions
with $\xi$ of at most linear growth and $\zeta$ bounded.
\end{remark}

\begin{comment}
\begin{remark}
It follows from Theorem~\ref{mass0}  and Proposition~\ref{first-moment-finite}  below that if $\zeta:\sn\to\R$ is bounded, and $\xi:\R^n\to\R$ satisfies that $|\xi(x)|\leq \alpha|x|+\beta$ for some constants $\alpha,\beta\geq 0$, then the integrals in \eqref{xi-integral-Fe-Rn}, \eqref{xi-integral-Fe-levels} and \eqref{zeta-integral-Fqs-sphere} are finite for any $q>0$, and actually $\Fqe(f,\cdot)$ and $\Fqs(f,\cdot)$ are well-defined even if possibly $\widetilde{V}_{q-1}(K_s,x)=\infty$ for $q\in(0,1)$ and some $x\in\partial K_s$.
\end{remark}

    \begin{remark}
The atom $M I_q(K_M)\xi(o)$ in \eqref{xi-integral-Fe-Rn} records the top plateau of $f\in\LC(\rn)$.  For example, if
$f=M\chi_K$, then $K_s=K$ for $0<s<M$, and Definitions~\ref{def-fqe-intro} and \ref{def-fqs-intro} give
\[
\Fqe(f,\cdot)=M I_q(K)\delta_o,
\qquad \mathcal F_q^s(f,\cdot)=M F_q(K,\cdot).
\]
If $f\in LC(\rn)$ is essentially continuous, then
$f(x)=0$ for $\tH^{n-1}$-a.e. $x\in\partial K_f$, and hence $\Fqs(f,\cdot)\equiv 0$.
\end{remark}
\end{comment}

\begin{theorem}\label{mass0}
%If $q>0$, and $f=e^{-\varphi}\in\LC(\rn)$ such that $0<\int_{\R^n}<\infty$, then writing $M=\max f$ and $K_s=\{f\geq s\}$ for $s\in(0,M]$, we have $\mathcal F_q^e(f,\rn)=I_q(f)$; more precisely,
For every $q>0$, the total mass of $\Fqe(f,\cdot)$ is
$I_q(f)$. More precisely, we have
\begin{equation}
\label{mass-Fe0}
    I_q(f)=MI_q(K_M)+\frac{2q}{\omega_n}\int_{ \{0<f<M\} } f(x)\tilde{V}_{q-1}(K_{f(x)},x)dx.
\end{equation}
\end{theorem}
\begin{proof}

By \eqref{Iqf-def} and the X-ray representation \eqref{IqK-X-ray-rep},
\begin{equation}\label{Iqf-epsilon}
    %\begin{aligned}
        I_q(f)=\int_0^M I_q(K_s)ds=\lim_{\varepsilon\rightarrow 0^+}\frac{1}{n\omega_n}\int_{\sn}\int_{u^{\perp}}\Big(\int_{\varepsilon}^MX_{K_s}(y,u)^qds \Big)d\tH^{n-1}(y)du,
    %\end{aligned}
\end{equation}
where the second equality follows from the Monotone Convergence Theorem.

Fix $\varepsilon\in(0,M)$. To evaluate the innermost integral in \eqref{Iqf-epsilon}, we consider the restriction $h(t)=f(y+tu)$ of $f$ to the line $y+\tr u$. For $s\in (0,M)$, let $\ell(s)$ be the length of the superlevel set $\{h\ge s\}$, so that
\begin{equation}\label{ls-XKs}
    \ell(s)=\tH^1(\{t\in\tr:h(t)\ge s\})=\tH^1(\{t\in\R: f(y+tu)\ge s\})=X_{K_s}(y,u).
\end{equation}

We show that the push-forward measure $\mu=h_{\#}(\mathcal{H}^1|_{ \{0<h<M\} })$ is the Lebesgue-Stieltjes measure generated by $\ell$. It follows from
\[\mu((a,b])=\tH^1(\{t: h_t\in (a,b]\})=\ell(a)-\ell(b).\]
for all $(a,b]\subset \{0<h<M\}$. Then $d\mu=d(-\ell)$.

We consider $s\in (0,M)$ such that $\{h=s\}$ has length zero. Then integration by parts gives
\begin{equation*}
    \int_{\varepsilon}^M X_{K_s}(y,u)^qds=\int_{\varepsilon}^M \ell(s)^qds=M\ell(M)^q-\varepsilon\ell (\varepsilon)+\int_{\varepsilon}^Mqs\ell(s)^{q-1}d(-\ell(s)).
\end{equation*}
Since $d\mu=d(-\ell)$ and $\mu=h_{\#}(\tH^1|_{\{0<h<M\}})$, together with \eqref{ls-XKs}, we have
\begin{equation}\label{integration by part}
\begin{aligned}
    \int_{\varepsilon}^M X_{K_s}(y,u)^qds=MX_{K_M}(y,u)^q-\varepsilon X_{K_\varepsilon}(y,u)^q+q\int_{\{\varepsilon<h<M\}}h(t)\ell(h(t))^{q-1}dt.
    \end{aligned}
\end{equation}

For almost all $x\in\{0<f<M\}$, the gradient $\nabla f(x)$ exists
and is nonzero by the convexity of $\varphi$. For each such $x$,
we have $\langle\nabla f(x),u\rangle\ne0$ for almost all $u\in\sn$.
Writing $x=y+tu$, we deduce from Fubini's theorem that for almost
every $u\in\sn$ and almost every $y\in u^\perp$,
\[
    h'(t)=\langle\nabla f(y+tu),u\rangle\ne0
\]
for almost all $t\in \{0<h<M\}$. It follows that $\{h=s\}$
has length zero for every $s\in(0,M)$. Combining this fact with \eqref{integration by part} and \eqref{Iqf-epsilon} and the Monotone Convergence Theorem, we have
\begin{equation*}
    \begin{aligned}
        I_q(f)&=MI_q(K_M)-\lim_{\varepsilon\rightarrow 0^+}\varepsilon I_q(K_\varepsilon)+\frac{q}{n\omega_n}\int_{\sn}\int_{u^\perp}\Big(\int_{\{0<h<M\}} h(t)\ell(h(t))^{q-1}dt\Big)d\tH^{n-1}(y)du\\
        &=MI_q(K_M)-\lim_{\varepsilon\rightarrow 0^+}\varepsilon I_q(K_\varepsilon)+\frac{q}{n\omega_n}\int_{\{0<f<M\} }f(x)\int_{\sn} X_{f(x)}(x,u)du dx.
    \end{aligned}
\end{equation*}
Since $I_q(K_s)$ is decreasing in $s\in (0,M]$ and $I_q(f)$ is finite by Claim \ref{Iqf-basiscs}, we have
\begin{equation*}
    \lim_{\varepsilon\rightarrow 0^+}\varepsilon I_q(K_\varepsilon)\leq 2\lim_{\varepsilon\rightarrow 0^+}\int_{\frac{\varepsilon}{2}}^\varepsilon I_q(K_s)ds=0.
\end{equation*}
In turn, we conclude that
\begin{equation}\label{Iqf-Fqe-with-Xfx}
    I_q(f)=M I_q(K_M)+\frac{q}{n\omega_n}\int_{\{0<h<M\}}f(x)\int_{\sn}X_{K_{f(x)}}(x,u)dudx.
\end{equation}
Finally, for a fixed $x\in\rn$ with $0<f(x)<M$, let $v\in S^{n-1}$ be a unit exterior normal to $K_{f(x)}$ at $x\in\partial K_{f(x)}$. Since for any $u\in \sn\backslash v^\bot$, we have
$$
\rho_{K_{f(x)}}(u)=\left\{
\begin{array}{lcl}
X_{K_{f(x)}}(x,u)&\mbox{ if }&\langle u,v\rangle<0,\\
0&\mbox{ if }&\langle u,v\rangle>0,
\end{array}\right.
$$
it follows that
\begin{equation}
\label{Iqf-Fqe-Xfxu-rhou}
\int_{\sn} X_{K_{f(x)}}(x,u)^{q-1}\,du=2n\widetilde{V}_{q-1}(K_{f(x)}).
\end{equation}
Combining \eqref{Iqf-Fqe-with-Xfx} and \eqref{Iqf-Fqe-Xfxu-rhou} completes the proof of Theorem~\ref{mass0}.
\end{proof}

\begin{proposition}
\label{first-moment-finite}
Let $q>0$. The measure $\Fqs(f,\cdot)$ and the first moment of $\Fqe(f,\cdot)$ are finite; that is,
\begin{equation}
\label{first-moment-finite-eq}
\int_{\rn}|x|d\Fqe(f,x)+\Fqs(f,\sn)<\infty.
\end{equation}
\end{proposition}

\begin{proof} Let $M=\max f$ and $K_s=\{f\geq s\}$ for $s\in(0,M]$.
As $|o|=0$ and $|\nabla\varphi(x)|=0$ if $x\in{\rm int}\{f=M\}$,
we deduce  from \eqref{xi-integral-Fe-levels} and \eqref{zeta-integral-Fqs-sphere} that
$$
\int_{\rn}|x|d\Fqe(f,x)+\Fqs(f,\sn)=\frac{2q}{\omega_n}\int_0^M \int_{\partial K_s}\widetilde{V}_{q-1}(K_s,x)\,dx\,ds.
$$
Here for any $K_s$, there exists an $x_s\in K_s$ such that $r(K_s)B^n\subset K_s-x_s$, and hence $h_{K_s-x_s}(u)\geq r(K_s)$ for any $u\in S^{n-1}$. It follows from \eqref{Lemma4.8} that if $s\in(0,M)$, then
$$
\int_{\partial K_s}\widetilde{V}_{q-1}(K_s,x)\,dx\,ds\leq \frac{(n+q-1)\omega_n}{2q}\cdot \frac{I_q(K_s)}{r(K_s)},
$$
and hence
\begin{equation}
\label{first-moment-finite-common-bound}
\int_{\rn}|x|d\Fqe(f,x)+\Fqs(f,\sn)\leq (n+q-1)\int_0^M \frac{I_q(K_s)}{r(K_s)}\,ds.
\end{equation}
Now, let $q'=\min\{q,1\}\in(0,1]$ as in Claim~\ref{log-concave-levelsets-estimates}, and let $\gamma>0$ be the constant of Claim~\ref{log-concave-levelsets-estimates} and $c_{n,q}$ be the cosnstant of Theorem~\ref{thin-body-estimate0}. We set $D_0=D(K_{M/2})$. We deduce from Theorem~\ref{thin-body-estimate0}, and then from Claim~\ref{log-concave-levelsets-estimates} that
\begin{equation}
\label{first-moment-finite-slarge}
\int_{M/2}^M \frac{I_q(K_s)}{r(K_s)}\,ds\leq c_{n,q} D_0^{n+q-1-q'}\int_{M/2}^M r(K_s)^{q'-1}\,ds\leq \gamma c_{n,q} D_0^{n+q-1-q'}\int_{M/2}^M (M-s)^{q'-1}\,ds<\infty.
\end{equation}
On the other hand, if $s\leq M/2$, then $r(K_s)\geq r(K_{M/2})$, thus Claim~\ref{Iqf-basiscs} yields
\begin{equation}
\label{first-moment-finite-ssmall}
\int_0^{M/2} \frac{I_q(K_s)}{r(K_s)}\,ds\leq \frac{1}{r(K_{M/2})}\int_0^{M/2} I_q(K_s)\,ds<\infty.
\end{equation}
In turn, combining \eqref{first-moment-finite-common-bound}, \eqref{first-moment-finite-slarge} and \eqref{first-moment-finite-ssmall} yields Proposition~\ref{first-moment-finite}.
\end{proof}

We note that the functional chord measure extends Rotem's functional surface area measure (cf. \cite{Rotem2020,Rotem2022,RotemFalah}) that is the special case $q=1$ of Definitions~\ref{def-fqe-intro} and \ref{def-fqs-intro}.

\begin{lemma}\label{Rotem-recovery}
If $q=1$, %and $f=e^{-\varphi}\in\LC(\rn)$ such that $0<\int_{\R^n}<\infty$,
then for any Borel sets $\B\subset\rn$ and $\eta\subset\sn$, we have
\begin{align}\label{F1e-Rotem}
    \mathcal F_1^e(f,\B)=&\int_{\{x:\nabla\varphi(x)\in \B\}}f(x)\,dx,\\
\label{F1s-Rotem}
    \mathcal F_1^s(f,\eta)=&
    \int_{\nu_f^{-1}(\eta)}f(x)\,d\tH^{n-1}(x).
\end{align}
\end{lemma}
\begin{proof}
On the top plateau $K_M$, the convex function $\varphi$ attains its minimum,
and so $\nabla\varphi(x)=o$ for a.e. $x\in K_M$. We deduce from Definition~\ref{def-fqe-intro} (cf. \eqref{xi-integral-Fe-Rn}), $I_1(K_M)=V(K_M)$ (cf. \eqref{IqK-q1-qn+1}) and $\frac{2}{\omega_n}\widetilde V_0(K,z)=1$ (cf. \eqref{Vtilde0-one})
\begin{equation*}
\begin{aligned}
\mathcal F_1^e(f,\B)=&M\,V(K_M)\chi_{\B}(o)+\int_{\{x: 0<f(x)<M,\ \nabla\varphi(x)\in \B\}}f(x)\,dx=\int_{\{x:\nabla\varphi(x)\in \B\}}f(x)\, dx.
\end{aligned}
\end{equation*}
This proves \eqref{F1e-Rotem}, while formula
\eqref{F1s-Rotem} follows from Definition~\ref{def-fqs-intro} (cf.  \eqref{zeta-integral-Fqs-sphere}) and
\eqref{Vtilde0-one}.
\end{proof}

Similarly, if $q=n+1$, %and $f=e^{-\varphi}\in\LC(\rn)$ with $0<\int_{\R^n}<\infty$,
then we deduce from  Definition~\ref{def-fqe-intro} (cf. \eqref{xi-integral-Fe-Rn}), Definition~\ref{def-fqs-intro} (cf.  \eqref{zeta-integral-Fqs-sphere}), \eqref{IqK-q1-qn+1} and \eqref{Vtilde0-n}
that for any Borel sets $B\subset\rn$ and $\eta\subset\sn$, we have
\begin{align*}
    \mathcal{F}_{n+1}^e(f,B)=&\frac{M(n+1)}{\omega_n}\,V(K_M)^2\delta_o(B)+\frac{2(n+1)}{\omega_n}\int_{\{x: 0<f(x)<M,\nabla \varphi(x)\in B\}}f(x)V(K_{f(x)})\,dx,\\
 \mathcal{F}_{n+1}^s(f,\eta)=&\frac{2(n+1)}{\omega_n}\int_{\nu_f^{-1}(\eta)}\int_0^{f(x)}V(K_s)\,ds\,d\tH^{n-1}(x).
\end{align*}

We conclude this section by showing that the functional chord measure is centered.

\begin{theorem}\label{centered-o-fcnal chord measure}
    Let $q>0$. The functional chord measure is centered in the sense that
    \begin{equation*}
        \int_{\rn}\langle x,v\rangle d\Fqe(f,x)+\int_{\sn}\langle x,v\rangle d\Fqs(f,x)=0
    \end{equation*}
holds for any $v\in \rn$.
\end{theorem}

\begin{proof}

Applying Claim~\ref{exterior-normal}, \eqref{xi-integral-Fe-levels} and \eqref{zeta-integral-Fqs-sphere}, we have
$$
\int_{\rn}\langle x,v\rangle\,d\Fqe(f,x)+\int_{\sn}\langle x,v\rangle\,\Fqs(f,x)=\frac{2q}{\omega_n}\int_0^M \int_{\partial K_s}\langle \nu_{K_s}(x),v\rangle\widetilde{V}_{q-1}(K_s,x)\,dx\,ds.
$$
By \eqref{centroid-chord-measure-K}, the centroid of the geometric chord measure is $o$, and hence applying  \eqref{centroid-chord-measure-K} to each $K_s$ for $s\in(0,M)$ yields Theorem~\ref{centered-o-fcnal chord measure}.
\end{proof}

\section{The differentials for graph functions}\label{differential of b}

This section will be divided into two subsections. The first section focuses on the geometric case, which is mainly used to derive the spherical measure $\Fqs$. In the second section, we focus on the functional case.

\begin{comment}
    {\color{red}
Fixing a $u\in \sn$, for a  convex set $K\subset\R^n$ with ${\rm int}\,K\neq\emptyset$ and $K\neq\R^n$, we define
$$
a_{K,u}(z)=\inf\{t\in\tr: z+tu\in K\}\mbox{ \ and \ }b_{K,u}(z)=\sup\{t\in\tr: z+tu\in K\}
$$
for $z\in ({\rm int}\,K)| u^\bot$ where either $a_{K,u}(z)>\infty$ for all for $z\in ({\rm int}\,K)| u^\bot$, or $a_{K,u}(z)=-\infty$ for all for $z\in ({\rm int}\,K)| u^\bot$, and either $b_{K,u}(z)<\infty$ for all for $z\in ({\rm int}\,K)| u^\bot$, or $b_{K,u}(z)=\infty$ for all for $z\in ({\rm int}\,K)| u^\bot$. In addition, $a_{K,u}$ is convex and $b_{K,u}$ is concave on $K|u^\bot$ if finite. We observe that
\begin{equation}
\label{aKu-bK-u}
a_{K,u}(z)=-b_{K,-u}(z).
\end{equation}
    We note that if $z\in({\rm int}\,K)|u^\bot$ with $a_{K,u}(z)>\infty$ ($b_{K,u}(z)<\infty$), and $x=z+a_{K,u}(z)u\in\partial K$ ($x=z+b_{K,u}(z)u\in\partial K$), then $x$ is a regular boundary if and only if $a_{K,u}$ ($b_{K,u}$) is differentiable at $z$. In particular, if both $a_{K,u}$ and $b_{K,u}$ are finite, then both are differentiable at $\tH^{n-1}$ a.e. $z\in({\rm int}\,K)|u^\bot$. If $u\in\sn$ is fixed, and it doesn't cause confusion, then we simply write $a_K$ instead of $a_{K,u}$, and $b_K$ instead of $b_{K,u}$.}
\end{comment}

{\color{black}\begin{lemma}\label{graph-K-variation}
Let $u\in \sn$. Let $K\subset\rn$ be a closed convex set with non-empty interior and let $L\subset\rn$ be a convex compact set. For $z_0\in ({\rm int}K)|{u^{\perp}}$, let $x^+$ and $x^-$ denote the upper and lower boundary point in $K\cap (z_0+\tr u)$ respectively, if they exist.

If $b_K(z_0)=b_{K,u}(z_0)$ is finite and $x^+\in\partial^{\prime} K$, then
\begin{equation}
\label{graph-K-variationb-eq}
\lim_{t\rightarrow 0}\frac{b_{K\oplus t  L}(z_0)-b_K(z_0)}{t}=\frac{h_L(\nu_K(x^+))}{\langle u, \nu_K(x^+)\rangle}.
\end{equation}

\vskip2pt
If $a_K(z_0)=a_{K,u}(z_0)$ is finite and $x^-\in\partial^\prime K$, then
\begin{equation}
\label{graph-K-variationa-eq}
\lim_{t\rightarrow 0}\frac{a_{K\oplus t  L}(z_0)-a_K(z_0)}{t}=\frac{h_L(\nu_K(x^-))}{\langle u, \nu_K(x^-)\rangle}.
\end{equation}
\end{lemma}

\begin{proof}
    It is sufficient to prove \eqref{graph-K-variationb-eq}, because it yields \eqref{graph-K-variationa-eq} by exchanging $u$ with $-u$. If $K=\rn$, there is nothing to prove and hence we assume $K\subsetneq\rn$.

    We assume that $L\subset RB^n$ and $x^+=o$, which indicates $z_0=o$ and $b_K(o)=0$. We also use $\nu$ to denote $\nu_K(o)$ and we have $h_L(\nu)=0$. It suffices to prove the following claim.

    %Moreover,
    %\begin{equation}
%\label{graph-K-variation-ynux+-assumption0}
%\mbox{$\langle y, \nu_K(o)\rangle\leq 0=\langle o, \nu_K(o)\rangle$ holds for all $y\in K$.}
%\end{equation}
\vskip 2pt

\noindent{\it Claim:} For any $\varepsilon\in(0,R/2)$, there exists $\delta>0$ such that
\begin{equation}
\label{graph-K-variation-eps}
 \frac{t h_L(\nu)-|t|\varepsilon}{\langle u, \nu\rangle}\leq b_{K\oplus t\cdot  L}(o)\leq  \frac{t h_L(\nu)}{\langle u, \nu\rangle},\qquad\forall t\in(-\delta,\delta).
\end{equation}

We first show the right inequality in \eqref{graph-K-variation-eps}. Since $h_K(\nu)=0$, for all $x\in K\oplus t\cdot L$, we have
\begin{align}\label{upper}
    \langle x, \nu\rangle&\leq h_{K\oplus t\cdot L}(\nu)\leq h_K(\nu)+th_L(\nu)=t h_L(\nu).
    %\\
    %&\leq \langle o,\nu_K(o)\rangle+t\,\langle p,\nu_K(o)\rangle=t h_L(\nu_K(o)).
\end{align}
Recall that $\langle u,\nu\rangle >0$. Choosing $x=b_{K\oplus t\cdot L}(o)u$ derives the upper bound in \eqref{graph-K-variation-eps}.

 Next, we show the lower bound in \eqref{graph-K-variation-eps}. Since $o\in\partial^\prime K$ and $\langle u,\nu\rangle>0$, the graph function $b_K$ is differentiable at $o$, that is
 \begin{equation*}
     \langle z+b_K(z)u,\nu\rangle=o(|z|).
 \end{equation*}
 Then for $\varepsilon>0$, there exists $\delta>0$ such that
\begin{equation*}
    \langle z+b_K(z)u,\nu\rangle \ge -\frac{\varepsilon}{R}|z|,\qquad\text{for}~~z\in u^{\perp}\cap \delta RB^n.
\end{equation*}
Consequently, for $|t|< \delta$ and $z\in u^{\perp}\cap |t|RB^n$, we obtain
\begin{equation}\label{graph-K-variation-ynux+-eps}
    \langle z+b_K(z)u,\nu\rangle\ge -|t|\varepsilon.
\end{equation}

For $t\in (0,\delta)$, we choose $p\in L$ with $\langle p,\nu\rangle=h_L(\nu)$. Let
\begin{equation*}
    z=-tp|_{u^{\perp}}\in |t|RB^n,\qquad x=z+b_K(z)u+tp\in K\oplus t\cdot L.
\end{equation*}
Note that $x|_{u^{\perp}}=o$ and hence $x=\langle x,u\rangle u$ with $\langle x,u\rangle\leq b_{K\oplus t\cdot L}(o)$. Then
\begin{equation}\label{positive t}
    \langle b_{K\oplus t\cdot  L}(o)u,\nu\rangle \ge \langle x,\nu\rangle=\langle z+b_K(z)u,\nu\rangle+th_L(\nu)\ge th_L(\nu)-t\varepsilon,
\end{equation}
where the last inequality follows from \eqref{graph-K-variation-ynux+-eps}.

Now suppose $t\in(-\delta,0)$. For arbitrary $q\in L$, we set
\begin{equation}\label{tech-x}
    x^\prime=-\frac{|t|(h_L(\nu)+\varepsilon)}{\langle u,\nu\rangle}u,\qquad y=x^{\prime}+|t|q.
\end{equation}

It remains to prove $y\in K$, as will be shown in the following Claim 2. In fact, $y\in K$ implies $x^\prime+|t|L\subset K$ and thus $x^\prime \in K\oplus t\cdot L$. Since $x^\prime|_{u^{\perp}}=o$, we have
\begin{equation*}
    -\frac{|t|(h_L(v)+\varepsilon)}{\langle u,\nu\rangle}\leq b_{K\oplus t\cdot L}(o).
\end{equation*}
Combining this inequality with \eqref{positive t} and \eqref{upper}, we obtain \eqref{graph-K-variation-eps}.

\vskip 5pt
\noindent{\it Claim 2}: $y\in K$.

\noindent{\it Proof of Claim 2:}
By \eqref{tech-x} and $y=x^\prime+|t|q$ with $q\in L$, we have
\begin{equation}\label{xnu}
    \langle y,\nu\rangle=\langle x^\prime,\nu\rangle+|t|\langle q,\nu\rangle=-|t|(h_L(\nu)+\varepsilon)+|t|\langle q,\nu\rangle\leq -|t|\varepsilon.
\end{equation}
Since $x^\prime$ is parallel to $u$, we have $z=y|_{u^{\perp}}=|t|q|_{u^{\perp}}$ satisfying $|z|\leq |t|R$. Combining \eqref{xnu} with \eqref{graph-K-variation-ynux+-eps}, we obtain
\begin{equation*}
    \langle z+b_K(z)u,\nu\rangle \ge -|t|\varepsilon\ge \langle y,\nu\rangle.
\end{equation*}
As $y$ and $z+b_K(z)u$ have the same projection onto $u^{\perp}$ and $\langle u,\nu\rangle>0$, we may write $y=z+(b_K(z)-s^\prime)u$ for some $s^\prime\ge 0$. Then $K\subset\{x:\langle x,\nu\rangle\leq 0\}$ implies
\begin{equation*}
\begin{aligned}
    s^\prime\langle u,\nu\rangle&=\langle z+b_K(z)u,\nu\rangle-\langle y,\nu\rangle\leq -\langle y,\nu\rangle.
\end{aligned}
\end{equation*}

Since $y=x^\prime+|t|q$ with $q\in L\subset RB^n$, by \eqref{tech-x}, we obtain
\begin{equation}\label{s'-setp}
    s^\prime\langle u,\nu\rangle\leq |t|(h_L(\nu)+\varepsilon)+|t|R\leq |t|(2R+\varepsilon).
\end{equation}

Since $o\in ({\rm int}K)|u^{\perp}$ and $b_K(o)=0$, then $b_K$ is finite in a neighbourhood of $o$. Recall that $b_K$ is concave and hence continuous. Then there exists $r,l>0$ such that
\begin{equation}
\label{graph-K-variation-colar}
z+(b_K(z)-s)u\in K,\qquad \text{for}~z\in u^{\perp}\cap rB^n,~\text{and}~s\in [0,l].
\end{equation}
By choosing a smaller $\delta$, we may assume that
\begin{equation}\label{tech-delta}
    \frac{(2R+\varepsilon)\delta}{\langle u,\nu\rangle}<\min\{l,r\}.
\end{equation}%%maybe write it as a seperate simple results

Combining \eqref{s'-setp} with $|t|<\delta$, \eqref{tech-delta} indicates that $s^\prime<l$ and
\begin{equation*}
    |z|\leq |t|R\leq\frac{(2R+\varepsilon)\delta}{\langle u,\nu\rangle}<r.
\end{equation*}
Therefore $y=z+(b_K(z)-s^\prime)u\in K$, following from \eqref{graph-K-variation-colar}.
\end{proof}
}

\subsection{Functional cases}\hfill
\vskip 5pt

In order to prove Theorem~\ref{variation}, we consider the following classes of convex functions:
\begin{align}
\nonumber
\mathcal{C}_0=&\{\xi:\rn\to\R\mbox{ convex}: \exists A>0\mbox{ such that }|\xi(x)|\leq A|x|, \forall x\in\rn\}.
%\label{C0*-def}
% \mbox{where if }&0\leq \xi(x)\leq A|x|, \mbox{ then dom}\,\xi^*\subset AB^n.
\end{align}
For the whole section, we fix an $f=e^{-\varphi}\in\LC(\rn)$ with finite, nonzero $L^1$ norm and a $\xi\in \mathcal{C}_0$.

We consider  $f_t=e^{-\varphi_t}$ for $\varphi_t=(\varphi^*+t\xi)^*$. We use the notation $C_\tau=\{\varphi\leq \tau \}$ and
\begin{equation}\label{Crt}
C_{\tau,t}=\{\varphi_t\leq \tau\}=\bigcap_{y\in\rn}\{x\in\rn: \langle x, y\rangle\leq \tau+\varphi^*(y)+t\xi(y)\},
\end{equation}
which indicates that $C_{\tau,t}$ is non-empty for sufficiently small $|t|$.
%for $t\in\R$ with $|t|$ small.

For fixed $u\in\sn$ and any $y\in\rn$ with $(y+\tr u)\cap C_{\tau,t}\neq \emptyset$, we denote the upper and lower graph functions of $C_{\tau,t}$ by
\begin{equation}\label{graph fcns}
b_{\tau,t}(y)=\sup\{s\in\tr:y+su\in C_{\tau,t}\},\qquad a_{\tau,t}(y)=\inf\{s\in\tr: y+su\in C_{\tau,t}\}.
\end{equation}
For $t=0$, in the case $C_{\tau,t}=C_\tau$, we denote by $b_\tau(y)$ and $a_\tau(y)$ for brevity. We set
$$
M:=\max f\mbox{ \ and \ }
m:=\min\varphi=\log M.
$$

First, we consider the case $x\in{\rm int}K_f\cap \partial C_\tau$ for $\tau>m$ up to Theorem~\ref{diff bt}.  %We note that up to Theorem~\ref{diff bt}, the only property of $\xi$ we use is that $\xi:\rn\to\R$ is continuous such that there exists $A>0$ with the property  that $|\xi(x)|\leq A|x|$ for $x\in\rn$.
The following lemma ensures that, after small perturbation, the line will intersect with $C_\tau$ and $C_{\tau,t}$ together.

\begin{lemma}\label{intersection-t}
    If $x\in {\rm int} K_f$, then $\lim_{t\rightarrow 0}\varphi_t(x)=\varphi(x)$.
\end{lemma}

\begin{proof}
    We choose $\rho>0$ such that $x+2\rho B^n\subset {\rm int (dom}\varphi)$. Since a convex function is continuous in the interior of its domain, we denote by $C=\sup_{x+\rho B^n}\varphi$.

    By the definition of the Legendre transform,
    \begin{equation*}
        \varphi^*(p)\ge \langle p, y\rangle-\varphi(y),~~\text{for all}~~y\in\rn.
    \end{equation*}
    Letting $y=x+\rho\frac{p}{|p|}\in x+\rho B^n$, together with the definition of $C$, we obtain
    \begin{equation}\label{phi}
        \varphi^*(p)\ge \langle p, x\rangle+\rho|p|-C.
    \end{equation}
    Recall that $|\xi(x)|\leq A|x|$ for all $x\in\rn$, we obtain that
    \begin{equation}\label{phit}
        \langle p, x\rangle-\varphi^*(p)-t\xi(p)\leq C-(\rho-A|t|)|p|.
    \end{equation}

    We choose $p^{\prime}\in\rn$ such that $\langle x, p^{\prime}\rangle-\varphi^*(p^{\prime})>\varphi(x)-1$. Then
    \begin{equation*}
        \varphi_t(x)\ge \langle x, p^{\prime}\rangle-\varphi^*(p^{\prime})-t\xi(p^{\prime})\ge \varphi(x)-1-t\xi(p^{\prime})\ge \varphi(x)-1-A|p^{\prime}||t|.
    \end{equation*}
    Let $|t|$ be sufficiently small such that $\varphi_t(x)>C^{\prime}$ for some constant $C^{\prime}$.

    By \eqref{phit}, we can choose $R_1>0$ such that, for $|z|>R_1$,
    \begin{equation*}
        \langle p^{\prime}, x\rangle-\varphi^*(p^{\prime})-t\xi(p^{\prime})\leq \frac{C^{\prime}}{2}.
    \end{equation*}
    This implies that
    \begin{equation*}
        \varphi_t(x)=\sup_{|y|\leq R_1}\big\{\langle y, x\rangle-\varphi^*(y)-t\xi(y)\big\}.
    \end{equation*}
    Similarly, by \eqref{phi}, we can choose $R_2>0$ such that
    \begin{equation*}
        \varphi(x)=\varphi^{**}(x)=\sup_{|y|\leq R_2}\big \{\langle x, y\rangle-\varphi^*(y)\big\}.
    \end{equation*}

    Let $R=\max\{R_1, R_2\}$. Since $\xi$ is continuous, we obtain
    \begin{equation*}
        |\varphi_t(x)-\varphi(x)|\leq |t|\max_{|y|\leq R}|\xi(y)|,
    \end{equation*}
    which concludes the proof.
\end{proof}

\begin{lemma}
    Let $x\in {\rm int} \,K_f$ with $\varphi=\tau$ and $u\in\sn$ such that
 $\varphi$ is differentiable at $x$ and $\langle u, \nabla\varphi(x)\rangle >0$, and let $y=x+su$ for $s\in\R$. Then $b_{\tau,t}(y)$ is well-defined for sufficiently small $|t|$ and
 \begin{equation}
     \label{equi-brt-limit}
\lim_{t\to 0} \big(b_{\tau,t}(y)-b_\tau(y)\big)=0.
 \end{equation}
\end{lemma}

\begin{proof}
    As $\langle u, \nabla\varphi(x)\rangle >0$, Claim~\ref{ConvexFunctionsBasic} yields that there exist $b_1>b_0$ such that $y+b_0u\in {\rm int}\,C_\tau$ and $y+b_1u\in K_f\backslash C_\tau$, and hence $\varphi(y+b_0u)<\tau<\varphi(y+b_1u)$. We deduce from Lemma~\ref{graph-K-variation} that
there exists $t_0>0$ such that if $|t|<t_0$, then $\varphi_t(y+b_0u)<\tau<\varphi_t(y+b_1u)$, thus $y+b_0u\in C_{\tau,t}$,
$b_{\tau,t}(y)$ is well-defined and
$b_{\tau,t}(y)\in[b_0,b_1]$. Similar argument only replacing $b_0$ by $b_\tau(y)-\varepsilon$ and $b_1$ by $b_\tau(y)+\varepsilon$ for arbitrary small $\varepsilon>0$ implies \eqref{equi-brt-limit}.
\end{proof}

The next result gives an equivalent form of the graph function $b_{r,t}$.

\begin{lemma}\label{equi-brt}
For $x\in {\rm int}K_f$ and $u\in\sn$, let $y=P_{u^{\perp}}x$. Suppose $|t|$ is sufficiently small such that $y+\tr u\cap C_{\tau,t}\neq \emptyset$. Then
\begin{align}
\label{equi-form-brt}
b_{\tau,t}(y)=&\inf_{\langle p, u\rangle>0}\Big\{\frac{\tau+\varphi^*(p)+t\xi(p)-\langle p,y\rangle}{\langle p, u\rangle}\Big\}.
\end{align}
\end{lemma}

\begin{proof}
Let the right-hand side of \eqref{equi-form-brt} be $\beta_t$. Since $y+b_{\tau,t}(y)u\in C_{\tau,t}$, \eqref{Crt} yields that for any $p\in\rn$ with $\langle p, u\rangle>0$, we have
    \begin{equation}\label{brtbeta}
        b_{\tau,t}(y)\leq \frac{\tau+\varphi^*(p)+t\xi(p)-\langle p,y\rangle}{\langle p, u\rangle},
    \end{equation}
    proving that $b_{\tau,t}(y)\leq \beta_t$.

    On the other hand, we show $y+\beta_t u\in C_{\tau,t}$ using \eqref{Crt} and $y+b_{\tau,t}u\in C_{\tau,t}$.
    \begin{enumerate}
        \item If $\langle p, u\rangle>0$, then the definition of $\beta_t$ implies that $\langle y, p\rangle+\beta_t \langle u, p\rangle\leq \tau+\varphi^*(p)+t\xi(p)$.
        \vskip 2pt
        \item If $\langle p, u\rangle=0$, then $\langle y+\beta_t u, p\rangle=\langle z+b_{\tau,t} u, p\rangle \leq \tau+\varphi^*(p)+t\xi(p)$ by \eqref{Crt}.
        \vskip2pt
        \item If $\langle p, u\rangle<0$, then we use that $b_{r,t}(z)\leq \beta_t$ (cf. \eqref{brtbeta}), and hence $\langle p, u\rangle<0$ yields
        \begin{equation*}
            \langle z+\beta_t u, p\rangle \leq \ \tau+\varphi^*(p)+t\xi(p).
        \end{equation*}
    \end{enumerate}
    Combining these three cases, we obtain that $z+\beta_t u\in C_{\tau,t}$ by \eqref{Crt}, which in turn implies that $\beta_t\leq b_{\tau,t}(z)$.
\end{proof}

Before presenting the first main result of this section, we still need two technical results, which will be used in the proof of the differential of $b_{\tau,t}$. The first statement is a direct consequence of Claim~\ref{ConvexFunctionsBasic} and the equality case of Fenchel inequality \eqref{Fenchel-inequality}.

\begin{lemma}\label{xbdCr}
Let
$x\in {\rm int} \,K_f$ with $\varphi=\tau$ and $u\in\sn$. If $\varphi$ is differentiable at $x$ and $\langle u, \nabla\varphi(x)\rangle>0$, then $x=z+b_\tau(z)u$ for $z=x|u^{\perp}$, and
\begin{equation}\label{Fen-r}
\tau+\varphi^*(\nabla\varphi(x))=\langle x, \nabla\varphi(x)\rangle.
\end{equation}
\end{lemma}

\begin{lemma}\label{tech-step3}
Let $x\in {\rm int} \,K_f$ with $\varphi=\tau$ and $u\in\sn$ such that
 $\varphi$ is differentiable at $x$ and $\langle u, \nabla\varphi(x)\rangle >0$. Set $G(p)=\tau+\varphi^*(p)-\langle x, p\rangle$ for $p\in\rn$.  There exists $t_0>0$ such that if $|t|<t_0$ and $z=x|u^\bot$, then
\begin{equation}\label{deltab}
b_{\tau,t}(z)-b_\tau(z)=\inf_{\langle p, u\rangle>0}\Big\{\frac{G(p)+t\xi(p)}{\langle p, u\rangle}\Big\};
\end{equation}
in addition, if $U$ is an open neighborhood of $\nabla\varphi(x)$, then there exist a constant $c>0$ such that if $p\notin U$ with $\langle p, u\rangle>0$, then
\begin{equation}\label{posbd}
\frac{G(p) +t\xi(p)}{\langle p, u\rangle}\ge c.
\end{equation}
\end{lemma}

\begin{proof}
As $b_\tau(x)=0$, we have $b_{\tau,t}(z)-b_\tau(z)=b_{\tau,t}(x)$, and in turn
we deduce \eqref{deltab} from Lemma~\ref{equi-brt}, Lemma~\ref{xbdCr} and  $\varphi(x)=\tau$.

For \eqref{posbd}, we choose $r>0$ such that $x+r B^n\subset {\rm int(dom}\varphi)$ and denote $M_x=\sup_{x+r B^n}\varphi$. Applying the Fenchel inequality \eqref{Fenchel-inequality} to arbitrary $p\in\rn\backslash\{o\}$ and to $x+r\,\frac{p}{|p|}$, we deduce that
$$
\varphi^*(p)\ge  \Big\langle x+r\,\frac{p}{|p|},p \Big\rangle-\varphi\Big(x+r\,\frac{p}{|p|}\Big)\geq \langle x,p\rangle +r |p|-M_x.
$$
It follows from the definition of $G$ and $|\xi(x)|\leq A|x|$ that
\begin{align*}
G(p)+t\xi(p)=&\tau+\varphi^*(p)-\langle x, p\rangle+t\xi(p)\\
\ge& \tau+r |p|-M_x+t\xi(p)\ge \tau-M_x+(r-A|t|)|p|.
\end{align*}
First, we consider the case $|p|\ge R$ for a fixed $R>0$ with
$$
\tau-M_x\ge -\frac{rR}{4}.
$$
Let $t_1>0$ be sufficiently small such that $At_1\leq r/4$, and hence if  $t\in (-t_1,t_1)$ and $|p|\geq R$, then $0<\langle p, u\rangle\leq |p|$ and the previous two estimates yield
 \begin{equation*}
\frac{G(p)+t\xi(p)}{\langle p, u\rangle}\ge \frac{r}{2}.
\end{equation*}

Next, we consider the case when $p\in K=(RB^n)\backslash U$ where is $K$ is a compact set. We may assume that $K\neq\emptyset$. As $p\neq \nabla \varphi(x)$ for $p\in K$, we deduce by the Fenchel inequality \eqref{Fenchel-inequality} and its equality case that $G(p)>0$ for $p\in K$. Since $K$ is compact and $G$ is lower semicontinuous, there exists a $c_0>0$ such that $G(p)\ge c_0$ for all $p\in K$. As $\xi$ is bounded on $RB^n$, there exists $t_2>0$ such that
\begin{equation*}
G(p)+t\xi(p)\ge \frac{c_0}{2}~~\text{for all}~~p\in K~~\text{and}~~|t|\leq t_2.
\end{equation*}
If $p\in K$,  then readily $0<p\cdot u\leq R$, and hence $|t|\leq t_2$ implies
\begin{equation*}
\frac{G(p)+t\xi(p)}{\langle p, u\rangle}\ge \frac{c_0}{2R}.
\end{equation*}
Therefore, Lemma~\ref{tech-step3} follows by letting $t_0=\min\{t_1,t_2\}$ and $c=\min\{\frac{r}{2}, \frac{c_0}{2R}\}$.
\end{proof}

\begin{theorem}\label{diff bt}
Let $u\in\sn$ and $x\in {\rm int} \,K_f$ with $\varphi(x)=\tau$. If
 $\varphi$ is differentiable at $x$ and $\langle u, \nabla\varphi(x)\rangle >0$, then for $z=x|u^\perp$, we have
\begin{equation}
\label{diff bt-eq}
\lim_{t\rightarrow 0}\frac{b_{\tau,t}(z)-b_\tau(z)}{t}=\frac{\xi(\nabla\varphi(x))}{\langle \nabla\varphi(x),u\rangle}=\frac{\xi(\nabla\varphi(x))}{|\nabla\varphi(x)|\langle \nu_{C_\tau}(x),u\rangle}.
\end{equation}
\end{theorem}

\begin{proof}
We use the notation set up in Lemma \ref{tech-step3}.
According to Lemma~\ref{equi-brt}, there exist $t_0>0$ such that if $|t|<t_0$, then $b_{\tau,t}(z)$ is well-defined and
\begin{equation}
\label{diff bt-btaut-limit}
\lim_{t\to 0} \big(b_{\tau,t}(z)-b_\tau(z)\big)=0.
\end{equation}
 For an open bounded neighborhood $U$ of $\nabla\varphi(x)$ such that
\begin{equation}
\label{diff bt-clU}
{\rm cl}\,U\subset \{p\in\rn:\langle p,u\rangle >0\},
\end{equation}
\eqref{posbd} in Lemma \ref{tech-step3} and \eqref{diff bt-btaut-limit} imply that there exists $t_1>0$ such that if $|t|<t_1$, then
\begin{equation}\label{xx}
b_{\tau,t}(z)-b_\tau(z)=\min_{p\in {\rm cl}U}\Big\{\frac{G(p)}{\langle p, u\rangle}+t\frac{\xi(p)}{\langle p, u\rangle}\Big\}.
\end{equation}
Let $p_t\in {\rm cl}\,U$ be any minimizer of \eqref{xx} for $t\in(-t_1,t_1)$. Looking at \eqref{xx}, we set $\widetilde{G}(p)=G(p)/\langle p, u\rangle$ and $B(p)=\xi(p)/\langle p, u\rangle$ for $p\in {\rm cl}\,U$. Recall that $\widetilde{G}$ is lower semi-continuous and $B$ is continuous on ${\rm cl}\,U$, and hence \eqref{diff bt-clU}, the Fenchel inequality \eqref{Fenchel-inequality} and its equality case yield
\begin{align}
\label{diff bt-tildeGpos}
\widetilde{G}(p)\ge& 0 &&\mbox{for }{\rm cl}\,U,\\
\label{diff bt-tildeG0}
\widetilde{G}(p)=&0&&\mbox{if and only if }p=\nabla\varphi(x).
\end{align}
The rest of the proof is divided into two steps. \\

\noindent{\it Step 1:} $\lim_{t\to 0}p_t= \nabla\varphi(x)$.

Since $p_t$ is the minimizer, we have (cf. \eqref{diff bt-tildeG0})
\begin{equation*}
\widetilde{G}(p_t)+tB(p_t)\leq \widetilde{G}(\nabla\varphi(x)) +tB(\nabla\varphi(x))=tB(\nabla\varphi(x)),
\end{equation*}
which in turn yields that
\begin{equation}\label{ubd-Gpt}
0\leq \widetilde{G}(p_t)\leq |t|\big(|B(p_t)|+|B(\nabla\varphi(x))|\big).
\end{equation}
Since $B$ is bounded on the compact set ${\rm cl}\,U$, we obtain $\lim_{t\to 0}G(p_t)= 0$.

Let $\{p_{t_j}\}$ be an arbitrary sequence such that $\lim_{j\to \infty}t_j=0$. Since ${\rm cl}\,U$ is compact, after taking subsequences, we may assume $\lim_{j\to \infty}p_{t_j}= p_*\in \bar{U}$. By the lower semi-continuity of $\widetilde{G}$, we deduce that
\begin{equation*}
0\leq \widetilde{G}(p_*)\leq \liminf_{j\rightarrow\infty}\widetilde{G}(p_{t_j})=0.
\end{equation*}
Therefore $\widetilde{G}(p_*)=0$, that is, $p_*=\nabla\varphi(x)$ by \eqref{diff bt-tildeG0}. It follows from the arbitrariness of $\{p_{t_j}\}$ that $\lim_{t\to 0}p_t= \nabla\varphi(x)$.\\

\noindent{\it Step 2:} The variation formula \eqref{diff bt-eq} for $b_{\tau,t}(z)$ holds.

Let $t\in(-t_0,t_0)$. Since $\widetilde{G}\ge 0$ on ${\rm cl}\,U$ (cf. \eqref{diff bt-tildeGpos}) and $b_{\tau,t}(z)-b_\tau(z)=\widetilde{G}(p_t)+t B(p_t)$ (cf. \eqref{xx}), we have
\begin{equation*}
b_{\tau,t}(z)-b_\tau(z)\ge tB(p_t).
\end{equation*}
On the other hand, $\widetilde{G}(\nabla\varphi(x))=0$ (cf. \eqref{diff bt-tildeG0}) and the minimality property of $p_t$ imply
\begin{equation*}
b_{\tau,t}(z)-b_\tau(z)=\widetilde{G}(p_t)+tB(p_t)\leq tB\big(\nabla\varphi(x)\big).
\end{equation*}
These lower and upper bounds for $b_{\tau,t}(z)-b_\tau(z)$ yield
\begin{align*}
B(p_t)\leq \frac{b_{\tau,t}(z)-b_\tau(z)}{t}\leq & B\big(\nabla\varphi(x)\big) &&\mbox{if \ }0<t<t_0,\\
B\big(\nabla\varphi(x)\big)\leq \frac{b_{\tau,t}(z)-b_\tau(z)}{t}\leq & B(p_t) &&\mbox{if \ }-t_0<t<0.
\end{align*}
 Letting $t$ tend to zero concludes the proof of Theorem~\ref{diff bt} as $\lim_{t\to 0}p_t= \nabla\varphi(x)$ by Step~1.
\end{proof}

Exchanging $u$ to $-u$ in Theorem~\ref{diff bt} yields the following corollary.

\begin{corollary}\label{diff at}
Let $u\in\sn$ and $x\in {\rm int} \,K_f$ with $\varphi(x)=\tau>m$. If
 $\varphi$ is differentiable at $x$ and $\langle u, \nabla\varphi(x)\rangle <0$, then for $z=x|u^\perp$, we have
\begin{equation}
\label{diff at-eq}
\lim_{t\rightarrow 0}\frac{a_{\tau,t}(z)-a_\tau(z)}{t}=\frac{\xi(\nabla\varphi(x))}{\langle \nabla\varphi(x),u\rangle}=\frac{\xi(\nabla\varphi(x))}{|\nabla\varphi(x)|\langle \nu_{C_\tau}(x),u\rangle}.
\end{equation}
\end{corollary}

Next, we deal with the case $x\in \partial K_f\cap \partial C_\tau$. In this case, we additionally assume that
$$L:=\dom \xi^*$$
is convex and compact. According to Lemma~\ref{Len*-hL} applied to $\psi=\xi^*$, if $y\in\rn$, then
\begin{equation*}
\bar\xi(y)=\lim_{\lambda\rightarrow +\infty}\frac{\xi(\lambda y)}{\lambda}=h_L(y).
\end{equation*}
Since $\xi(o)=0$ and $\xi(\lambda y)$ is a convex function of $\lambda\geq 0$ for any fixed $y\neq o$, we deduce that
\begin{equation}
\label{xiy-atmost-hLy}
\xi(y)\leq h_L(y) \mbox{ \ for }y\in\rn.
\end{equation}

   When $x\in \partial K_f$, we first prove the following basic result.

\begin{lemma}\label{bdpts}
Let $x\in \partial K_f$ be a regular boundary point and $\varphi(x)<\tau$. Then $x$ is also a regular boundary point of $C_\tau$.
\end{lemma}

\begin{proof}
Since $C_\tau\subset K_f$, we have $x\in \partial C_\tau$ and the unit outer normal $\nu:=\nu_{f}(x)$ is also an outer normal of $C_\tau$ at $x$. Then we have
        \begin{equation}\label{bd Cr}
            \langle \nu, z-x\rangle\leq 0,~~\forall z\in C_\tau.
        \end{equation}

        Next, we prove the uniqueness of $\nu$. Suppose $v\in\sn$ is also a unit outer normal of $C_\tau$ at $x$. Let $w\in \dom\varphi$. Since $\varphi(x)<\tau$ and $\varphi(w)<\infty$, we choose sufficiently small $\lambda\in (0,1)$ such that $(1-\lambda)\varphi(x)+\lambda \varphi(w)<\tau$. Then the convexity of $\varphi$ gives
        \begin{equation*}
            \varphi((1-\lambda)x+\lambda w)\leq (1-\lambda)\varphi(x)+\lambda \varphi(w)<\tau,
        \end{equation*}
        which implies $x_{\lambda}=(1-\lambda)x+\lambda w\in C_\tau$. Letting $z=x_\lambda$ in \eqref{bd Cr}, we have
        \begin{equation*}
            0\ge \langle v, x_{\lambda}-x\rangle=\lambda \langle v, w-x\rangle.
        \end{equation*}
        Therefore, $\langle v, w\rangle\leq \langle v, x\rangle$. Note that $w\in \dom\varphi$ is arbitrary and $K_f={\rm cl}(\dom\varphi)$. Hence $v$ is also a unit outer normal of $K_f$ at $x$. The regularity of $x$ implies $v=\nu_{K_f}$.
    \end{proof}

    We first consider the right derivative of $b_{\tau,t}$.

\begin{lemma}\label{diff bt-bd}
Let $\tau>m$ and let $x\in \partial K_f$ such that $\varphi(x)<\tau$ and $x\in \partial' C_\tau$, and hence $x\in \partial' K_f$ and $\nu_{K_f}(x)=\nu_{C_\tau}(x)$. If $u\in\sn$ with $\langle \nu_{K_f}(x), u\rangle>0$ and $y\in x|u^{\perp}$, then
\begin{equation*}
\lim_{t\rightarrow 0^+}\frac{b_{\tau,t}(y)-b_\tau(y)}{t}=\frac{h_{L}(\nu_{K_f}(x))}{\langle u,\nu_{K_f}(x)\rangle}.
\end{equation*}
\end{lemma}

\begin{proof} It follows from  $\langle \nu_{C_\tau}(x), u\rangle>0$ that $y+b_\tau(y) u=x$. Let $\nu:=\nu_{K_f}=\nu_{C_\tau}(x)$.

Let $t>0$. For $z\in {\rm int}\,C_{\tau,t}$, we have $\varphi_t(z)<\tau$, and in turn $\varphi=\varphi^{**}$ and $\xi=\xi^{**}$ and \eqref{infimal} yield the existence of $p_t\in L$ such that
\begin{equation*}
\varphi_t(z)\leq \varphi(z-tp_t)+t\xi^*(p_t)< \tau.
\end{equation*}
Note that $0=\xi(o)=\xi^{**}(o)=-\inf_{y\in L} \xi^*(y)$, which indicates that $\xi^*\ge 0$. Since $t>0$, we have $\varphi(z-tp_t)\leq \tau$, that is, $z-tp_t\in C_\tau$. It follows that $z\in C_\tau+tL$, and hence $C_{\tau,t}\subset C_\tau+tL$. We deduce that  $b_{\tau,t}\leq b_{C_\tau+tL}$, and in turn Lemma~\ref{graph-K-variation} implies
\begin{equation}\label{limsup brt}
\limsup_{t\rightarrow 0^+}\frac{b_{\tau,t}(y)-b_\tau(y)}{t}\leq \lim_{t\rightarrow 0^+}\frac{{b}_{C_\tau+tL}(y)-b_\tau(y)}{t}=\frac{h_{L}(\nu)}{\langle u, \nu\rangle}.
\end{equation}

On the other hand, let $\tilde{\tau}\in(\varphi(x),\tau)$,
and hence $x\in \partial' C_{\tilde{\tau}}$ by Lemma~\ref{bdpts}. For $p\in \dom\, \xi^*$,  we choose $t_p>0$ such that $t_p\xi^*(p)<\tau-\tilde{\tau}$. If $t\in(0,t_p)$, then for $z\in C_{\tilde{\tau}}$, \eqref{infimal} implies that
\begin{equation*}
\varphi_t(z+tp)\leq \varphi(z)+t\xi^*(p)\leq \tilde{\tau}+t\xi^*(p)\leq \tau,
\end{equation*}
which in turn  yields $C_{\tilde{\tau}}+tp\subset C_{\tau,t}$ for $t\in(0,t_p)$. Then
$b_{C_{\tilde{\tau}}+t_p}\leq b_{\tau,t}$ for $t\in(0,t_p)$,
and hence Lemma~\ref{graph-K-variation} implies that
\begin{equation*}
    \frac{\langle p, \nu\rangle}{\langle u, \nu\rangle}=\lim_{t\rightarrow 0^+}\frac{{b}_{C_{\tilde{\tau}}+tp}(y)-b_{\tau}(y)}{t}\leq \liminf_{t\rightarrow 0^+}\frac{b_{\tau,t}(y)-b_\tau(y)}{t}.
\end{equation*}
By the arbitrariness of $p\in\dom\, \xi^*$ and $L={\rm cl}(\dom\, \xi^*)$, we take supremum as $p\in \dom\, \xi^*$ and obtain that
\begin{equation}\label{liminf brt}
\frac{h_{L}(\nu)}{\langle u, \nu\rangle}\leq \liminf_{t\rightarrow 0^+}\frac{b_{\tau,t}(y)-b_{\tau}(y)}{t}.
\end{equation}
Combining \eqref{liminf brt} with \eqref{limsup brt}, we conclude the proof of Lemma~\ref{diff bt-bd}.
\end{proof}

For the left derivative, we establish the following lemma for level sets.

\begin{lemma}\label{sw-support}
If $C_\tau\oplus (-t)L$ is non-empty for $t>0$, then
\begin{equation*}
C_\tau\oplus (-t)L\subset C_{\tau,-t}\subset {\rm cl}(K_f\oplus (-t)L).
\end{equation*}
\end{lemma}

\begin{proof}
Let $x\in C_\tau\oplus (-t)L$, and hence for all $y\in\rn$, we have
\begin{equation*}
\langle x,y\rangle+t h_{L}(y)\leq h_{C_\tau}(y).
\end{equation*}
Fenchel's inequality \eqref{Fenchel-inequality} also implies that, for all $z\in C_\tau$, we have
        \begin{equation*}
            \langle z,y\rangle\leq \varphi(z)+\varphi^*(y)\leq \tau+\varphi^*(y),
        \end{equation*}
which indicates that $h_{C_\tau}(y)\leq \tau+\varphi^*(y)$. Since  $\xi(y)\leq h_L(y)$ (cf. \eqref{xiy-atmost-hLy}), we have
\begin{equation*}
\langle x,y\rangle\leq \tau+\varphi^*(y)-th_{L}(y)\leq \tau+\varphi^*(y)-t\xi(y).
\end{equation*}
We deduce $x\in C_{\tau,-t}$ by the arbitrariness of $y$ and \eqref{Crt}, and hence $C_\tau\oplus (-t)L\subset C_{\tau,-t}$.

To prove $C_{\tau,-t}\subset {\rm cl}(K_f\oplus (-t)L)$, we may assume that $K_f\neq\rn$, and let $x\in C_{\tau,-t}$. We choose some $v\in\sn$ such that $h_{K_f}(v)$ is finite. Now, \eqref{Crt} yields for $\lambda>0$ and $y\in \dom \varphi^*$ that
\begin{equation*}
\langle x, y+\lambda v\rangle\leq \tau+\varphi^*(y+\lambda v)-t\xi(y+\lambda v),
\end{equation*}
which can be written in the form
\begin{equation*}
\langle x,v\rangle\leq\frac{\tau+\varphi^*(y)+\xi(y)-\langle x,y\rangle}{\lambda}+\frac{\varphi^*(y+\lambda v)-\varphi^*(y)}{\lambda}-t\frac{\xi(y+\lambda v)-\xi(y)}{\lambda}.
\end{equation*}
Letting $\lambda\rightarrow+\infty$ and using Lemma~\ref{Len*-hL}, we obtain
\begin{equation*}
\langle x,v\rangle\leq h_{K_f}(v)-th_L(v),
\end{equation*}
which gives $x\in {\rm cl}(K_f\oplus (-t)L)$ by \eqref{KoplustL-h}, and proves Lemma~\ref{sw-support}.
\end{proof}

Now, we determine the left derivative of $b_{r,t}$.

\begin{lemma}\label{diff-bt-bd2}
Let $\tau>m$ and let $x\in \partial K_f$ such that $\varphi(x)<\tau$ and $x\in \partial' C_\tau$. If $u\in\sn$ with $\langle \nu_{K_f}(x), u\rangle>0$ and $y\in x|u^{\perp}$, then
\begin{equation*}
\lim_{t\rightarrow 0^+}\frac{b_{\tau,-t}(y)-b_\tau(y)}{-t}=\frac{h_L(\nu_f(x))}{\langle u,\nu_f(x)\rangle}.
\end{equation*}
\end{lemma}

\begin{proof}
Let $\nu:=\nu_{K_f}(x)=\nu_{C_\tau}(x)$.
According to  Lemma~\ref{graph-K-variation}, we have
\begin{align}\label{right}
\lim_{t\rightarrow 0^+}\frac{b_{K_f\oplus (-t)L}(y)-b_\tau(y)}{-t}=&\frac{h_L(\nu)}{\langle u,\nu\rangle},\\
\label{left}
\lim_{t\rightarrow 0^+}\frac{b_{C_\tau\oplus (-t)L}(y)-b_\tau(y)}{-t}=&\frac{h_L(\nu)}{\langle u,\nu\rangle}.
\end{align}

Moreover, by Lemma \ref{sw-support}, we have
\begin{equation*}
\begin{aligned}
\lim_{t\rightarrow 0^+}\frac{b_{K_f\oplus(-t)L}(y)-b_\tau(y)}{-t}&\leq \liminf_{t\rightarrow 0^+}\frac{b_{\tau,-t}(y)-b_\tau(y)}{-t}\\&\leq \limsup_{t\rightarrow 0^+}\frac{b_{\tau,-t}(y)-b_\tau(t)}{-t}\leq \lim_{t\rightarrow 0^+}\frac{b_{C_\tau\oplus (-t)L}(y)-b_\tau(y)}{-t}.
\end{aligned}
\end{equation*}
Combining this with \eqref{right} and \eqref{left}, we conclude Lemma~\ref{diff-bt-bd2}.
\end{proof}

We deduce Corollary~\ref{diff at-bd} %from \eqref{aKu-bK-u} and
from applying Lemma~\ref{diff-bt-bd2} with $-u$ instead of $u$.

\begin{corollary}\label{diff at-bd}
Let $\tau>m$ and let $x\in \partial K_f$ such that $\varphi(x)<\tau$ and $x\in \partial' C_\tau$. If $u\in\sn$ with $\langle \nu_{K_f}(x), u\rangle<0$ and $y\in x|u^{\perp}$, then
\begin{equation}
\lim_{t\rightarrow 0}\frac{a_{\tau,t}(y)-a_\tau(y)}{t}=\frac{h_{L}(\nu_{f}(x))}{\langle u,\nu_{f}(x)\rangle}.
\end{equation}
\end{corollary}

We recall that for $t\in\R$ with $|t|$ small and for $s>0$,  we have the level sets
\begin{equation}\label{Kst}
    K_s=\{f\geq s\}=C_\tau \mbox{ \ and \ } K_{s,t}=\{f\geq s\}=C_{\tau,t}
\mbox{ \ where }\tau=-\log s.
\end{equation}
We observe that if $u\in\sn$, both $K_s$ and $K_{s,t}$ are convex bodies, and $y\in (K_s|u^\bot)\cap(K_{s,t}|u^\bot)$, then for $\tau=-\log s$, we have
\begin{equation}
\label{XKsKst-b-a}
\begin{array}{rcl}
X_{K_s}(y,u)&=&b_\tau(y)-a_\tau(y),\\
X_{K_{s,t}}(y,u)&=&b_{\tau,t}(y)-a_{\tau,t}(y).
\end{array}
\end{equation}
For $s\in(0,M)$ where $M=\max f$,
 we say that $x\in \partial' K_s$ is a nice point, if either $x\in{\rm int}\,K_f$ and $\nabla\varphi(x)$ exists, or $x\in \partial K_f$ and $f(x)>s$. According to
Claim~\ref{exterior-normal}, for $\tH^1$ a.e. levels $s\in(0,M)$, we have that for all $u\in\sn$ and for $\tH^{n-1}$ a.e. $y\in({\rm int}\,K_s)|u^\bot$,
\begin{equation}
 \label{nice-points}
 \mbox{both $x^+=y+b_{K_s,u}(y)u$ \ and \ $x^-=y+a_{K_s,u}(y)u$ are nice points}
 \end{equation}
 where naturally $b_{K_s,u}(y)=b_\tau(y)$ and $a_{K_s,u}(y)=a_\tau(y)$ for $\tau=-\log s$; moreover, $\langle\nu_{K_s}(x^+),u\rangle>0$ and $\langle\nu_{K_s}(x^-),u\rangle<0$.
Combining Theorem \ref{diff bt}, Corollary \ref{diff at}, Lemma \ref{diff bt-bd}, Lemma \ref{diff-bt-bd2} and Corollary \ref{diff at-bd} with \eqref{XKsKst-b-a} and \eqref{nice-points}, we have the following variational formula for X-ray functions.

We retain the notation of \eqref{Kst} for the level sets $K_s$
and $K_{s,t}$. Recall that the endpoints of the chord
$K_s\cap(y+\R u)$ are denoted by $x^+=y+b_{K_s,u}(y)u$ and
$x^-=y+a_{K_s,u}(y)u$.

\begin{theorem}\label{oneside diff Xrt}
Let $f=e^{-\varphi}\in\LC(\rn)$ have finite, nonzero $L^1$ norm,
and let $\xi\in\mathcal C_0$. Set $M=\max f$ and $L=\dom\xi^*$.
For $t$ sufficiently close to $0$, let $f_t=e^{-\varphi_t}$,
where $\varphi_t=(\varphi^*+t\xi)^*$.

Then for $\tH^1$-a.e. $s\in(0,M)$, for all $u\in\sn$ and
$\tH^{n-1}$-a.e. $y\in K_s|u^\perp$, we have
$x^\pm_{y,u}\in\partial^\prime K_s$ and
\begin{equation*}
\lim_{t\rightarrow 0}\frac{X_{K_{s,t}}(y,u)-X_{K_s}(y,u)}{t}=\frac{\mathcal V_s(x^+)}{\langle u, \nu_{K_s}(x_{y,u}^+)\rangle}-\frac{\mathcal V_s(x_{y,u}^-)}{\langle u, \nu_{K_s}(x_{y,u}^-)\rangle}
\end{equation*}
Here $\mathcal V_s$ is defined for $\tH^{n-1}$-a.e. $x\in\partial^\prime K_s$ by
\begin{equation*}
\mathcal V_s(x)=
\begin{cases}
\dfrac{\xi(\nabla\varphi(x))}{|\nabla\varphi(x)|},
& \mbox{if }x\in  \operatorname{int} K_f\cap \partial^\prime K_s, \\[12pt]
h_{L}\bigl(\nu_{K_f}(x)\bigr),
& \mbox{if }x\in \partial K_f\cap \partial^\prime K_s.
\end{cases}
\end{equation*}

%For a $\xi\in \mathcal{C}_0$ and a $f=e^{-\varphi}\in\LC(\rn)$ with $0<\int_{\rn}f<\infty$  and $M=\max f$, let us consider  $f_t=e^{-\varphi_t}$ for $\varphi_t=(\varphi^*+t\xi)^*$. Then  $\tH^1$-a.e. levels $s\in(0,M)$ satisfies that for all $u\in\sn$ and for $\tH^{n-1}$ a.e. $y\in({\rm int}\,K_s)|u^\bot$, we have  $x^+=y+b_{K_s,u}(y)u\in \partial'K_s$  and  $x^-=y+a_{K_s,u}(y)u\in \partial'K_s$, and
%\begin{equation*}
%\lim_{t\rightarrow 0}\frac{X_{K_{s,t}}(y,u)-X_{K_s}(y,u)}{t}=\frac{\mathcal V_s(x^+)}{\langle u, \nu_{K_s}(x^+)\rangle}-\frac{\mathcal V_s(x^-)}{\langle u, \nu_{K_s}(x^-)\rangle}
%\end{equation*}
%for all $u\in\sn$ and $\tH^{n-1}$-a.e. $y\in K_s|u^\perp$. Here
%where if $x\in \partial' K_s$ and $L=\dom\,\xi^*$, then
\end{theorem}

\section{The first variation of \texorpdfstring{$I_q(f)$}{} and the proof of Theorem~\ref{variation}}

In this section, we always let $f=e^{-\varphi}\in \LC(\rn)$ with finite, nonzero $L^1$ norm, and let $g=e^{-\psi}\in \LC(\rn)$ have compact support. Moreover, let $f_t=e^{-\varphi_t}$ with $\varphi_t=(\varphi^*+t\psi^*)^*$ for $t>-t_0$ where the constant $t_0>0$ is given by Lemma~\ref{supcon-tneg}.

Recall that $K_f={\rm cl}\{f>0\}$ and $K_g={\rm cl}\{g>0\}$. We denote by $\nu_f:=\nu_{K_f}$ and
\begin{equation}\label{uniform assp}
    C_\tau=\{x:\varphi(x)\leq \tau\},~~C_{\tau,t}=\{x:\varphi_t(x)\leq \tau\}.
\end{equation}
Moreover, we let $M:=\max f$ and $m=-\log M=\min \varphi$.

The main aim of this section is to prove the following two-sided first variation
\begin{equation}\label{first var-section}
    \frac{d}{dt}\Big|_{t=0}I_q(f_t)=\int_{\rn}\psi^*(x)d\Fqe(f,x)+\int_{\partial K_f}h_{K_g}(v)d\Fqs(f,v).
\end{equation}
The following lemma shows that it suffices to consider $g=e^{-\psi}$ with $\inf \psi=0$. This will also be the assumption used throughout this section.

\begin{lemma}\label{wlog-0}
    With $f=e^{-\varphi}$ and $g=e^{-\psi}$,  let $\tilde{\psi}=\psi-c$ with $c=\inf\psi$. If \eqref{first var-section} holds for $\tilde{g}=e^{-\tilde\psi}$, then \eqref{first var-section} also holds for $g$.
\end{lemma}

\begin{proof}
By the definition of the Legendre transform, we have $\tilde{\psi}^*=\psi^*+c$ and hence
\begin{equation*}
    \tilde{f}_t:=e^{-(\varphi^*+t\tilde{\psi}^*)^*}=e^{-(\varphi^*+t\psi^*+ct)^*}=e^{-(\varphi^*+t\psi^*)^*+ct}=e^{ct}f_t.
\end{equation*}
Since $I_q(e^{ct}f)=e^{ct}I_q(f)$, we obtain

%We have $\tilde{\psi}(x)=\psi(x+w)-\log c$, and hence $\tilde{\psi}^*(x)=\psi^*(x)-\langle x,w\rangle+\log c$ (cf. \eqref{Legendre-shift-byw} and \eqref{Legendre-shift}), which in turn yields that $\tilde{f}_t(x)=e^{tc}f(x+tw)$; therefore,
% $I_q(\tilde{f}_t)=e^{ct}I_q(f)$ by Claim~\ref{Iqf-basiscs}. We obtain
\begin{equation*}
\frac{d}{dt}\Big|_{t=0}I_q(\tilde{f}_t)=\lim_{t\rightarrow 0}\frac{I_q(e^{ct} f_t)-I_q(f)}{t}=cI_q(f)+\frac{d}{dt}\Big|_{t=0}I_q(f_t).
\end{equation*}
Therefore, if \eqref{first var-section} holds for $\tilde{f}_t$, together with Theorem \ref{mass-Fe0}, we have
\begin{equation*}
\begin{aligned}
\frac{d}{dt}\Big|_{t=0}I_q(f_t)&=-cI_q(f)+\int_{\rn}\tilde\psi^*(x)d\Fqe(f,x)+\int_{\sn}h_{K_g}(v)d\Fqs(f,v)\\
&=\int_{\rn}(\tilde\psi^*(x)-c)d\Fqe(f,x)+\int_{\sn}h_{K_g}(v)d\Fqs(f,v)\\
&=\int_{\rn}\psi^*(x)d\Fqe(f,x)+\int_{\sn}h_{K_g}(v)d\Fqs(f,v),
\end{aligned}
\end{equation*}
concluding the proof of Lemma~\ref{wlog-0}.
\end{proof}

It follows from Lemma~\ref{wlog-0} and Lemma~\ref{Len-Lip}, that we have  $g=e^{-\psi}$ with $\psi^*\in\mathcal{C}_0$ ; or in other words, there is a constant $A>0$ such that
\begin{equation}
\label{psi*-in-C0*}
|\psi^*(x)|\leq A|x|,~~\text{for all}~~x\in\rn.
\end{equation}
Therefore, in the rest of the section, we assume that the $g=e^{-\psi}\in \LC(\rn)$ with compact support also satisfies \eqref{psi*-in-C0*}. It follows from \eqref{psi*-in-C0*} (cf. \eqref{psi*o-sup-psi}) that
\begin{equation}
\label{psi*-in-C0*-infpsi-0}
\inf\psi=- \psi^*(o)=0.
\end{equation}
In turn, $\inf\psi=0$ yields that $\inf \varphi_t\geq \inf\varphi=m$ (cf. \eqref{uniform assp}) according to the following lemma.

\begin{lemma}
\label{mt-atmost-m}
Let $f$ and $g$ be as assumed. Then $m_t:=\inf \varphi_t\ge m$ for any $t>-t_0$.
\end{lemma}

\begin{proof}
Recall that $\varphi_t=(\varphi^*+t\psi^*)^*$. Since $\psi^*(o)=0$ and
\begin{equation*}
    m=\inf \varphi=\varphi^*(o),~~m_t=\inf\varphi_t=\varphi_t^*(o),
\end{equation*}
it follows from \eqref{psi**-sup-linear} that
\begin{equation*}
-m_t=\varphi_t^*(o)=(\varphi^*+t\psi^*)^{**}(o)\leq \varphi^*(o)+t\psi^*(o)=-m.\qedhere
\end{equation*}

%If $t>0$, then it follows from $m=\inf \varphi=-\varphi^*(o)$ and from  \eqref{psi*o-sup-psi}, \eqref{infimal} and \eqref{psi*-in-C0*-infpsi-0} that
%\begin{equation*}
%-m_t=\varphi_t^*(o)=(\varphi^*+t\psi^*)^{**}(o)\leq \varphi^*(o)+t\psi^*(o)=-m.
%\end{equation*}

%If $-t_0<t<0$, then \eqref{Legendre-monotone} and \eqref{psi*-in-C0*} yield $\varphi_t\geq \varphi$, and hence again $m_t\geq m$.
\end{proof}

Now we focus on the first main result in this section. That is, interchange the limit with integrals in the variation
    \begin{equation*}
        \lim_{t\rightarrow 0}\frac{I_q(f_t)-I_q(f)}{t}=\lim_{t\rightarrow 0}\int_m^{\infty}e^{-r}\frac{I_q(C_{\tau,t})-I_q(C_\tau)}{t}d\tau.
    \end{equation*}
To prove this, we need some preliminary results and the estimate proved in Theorem~\ref{thin-body-estimate0}.

\begin{lemma}\label{sandwich}
    Let $C_\tau$ and $C_{\tau,t}$ be as defined in \eqref{uniform assp}. If $C_{\tau,t}$ and $C_\tau$ are non-empty for $t\in\tr$ $\tau\in\tr$, then
    \begin{equation*}
        C_\tau\oplus (-A|t|)B^n\subset C_{\tau,t}\subset C_\tau+A|t|B^n,
    \end{equation*}
\end{lemma}

\begin{proof}
    Since $|\psi^*(x)|\leq A|x|$, we have
    \begin{equation*}
        \varphi^*-A|t||\cdot|\leq \varphi^*+t\psi^*\leq \varphi^*+A|t||\cdot|.
    \end{equation*}
    Taking Legendre transform on each term, we obtain
    \begin{equation}\label{sandwich-phi}
        (\varphi^*+A|t||\cdot|)^*\leq \varphi_t\leq (\varphi^*-A|t||\cdot|)^*.
    \end{equation}

    Recall that Lemma \ref{basic-phi+c||} gives
 \begin{align}
 \label{phi-At-plus}
(\varphi^*+A|t||\cdot|)^*(x)&=\min_{|z|\leq A|t|}\varphi(x-z)\\
\label{phi-At-minus}
(\varphi^*-A|t||\cdot|)^*(x)&=\sup_{|z|\leq A|t|}\varphi(x+z).
\end{align}

    Then, for $x\in C_{\tau,t}$, the first inequality in \eqref{sandwich-phi} indicates that there exists $z$ with $|z|\leq A|t|$ such that $\varphi(x-z)\leq \tau$. That is, $x\in C_\tau+A|t|B^n$. For $x\in C_\tau\oplus (-A|t|) B^n$, then $x+z\in C_\tau$ for all $z\in A|t|B^n$, that is, $\varphi(x+z)\leq \tau$. Then the second inequality in \eqref{sandwich-phi} implies $\varphi_t(x)\leq \tau$, that is, $x\in C_{\tau,t}$.
\end{proof}

\begin{remark}\label{rmk-empty}
    In Lemma~\ref{sandwich}, if $C_{\tau,t}=\emptyset$ and $C_{\tau}\neq \emptyset$ for $t<0$ and $\tau\geq m$, then we have $C_\tau\oplus (At)B^n=\emptyset$. This indicates that the inner radius of $C_\tau$ is smaller than $A|t|$.
\end{remark}

%%%%After confirmation, this comment can be deleted
\begin{comment}
    Next, we study the inner radius for every $C_\tau$. {\color{red} Lemma~\ref{llb of inr} is part of Lemma~\ref{log-concave-levelsets-estimates}}.

\begin{lemma}\label{llb of inr}
    Fix $\tau_0>m$ and let $x_0\in C_m$. Suppose $\rho_0>0$ and $y_0\in\rn$ such that $y_0+\rho_0 B^n\subset C_{\tau_0}$. Then for all $\tau\in (m,\tau_0)$, there is $c_0=\rho_0/(\tau_0-m)$ such that
    \begin{equation*}
        r(C_{\tau})\ge c_0(\tau-m).
    \end{equation*}
\end{lemma}

\begin{proof}
    Let $\lambda=\frac{\tau-m}{\tau_0-m}\in (0,1)$. Since $y_0+\rho_*B^n\subset C_{\tau_0}$, we let $z\in B^n$ and have $y_0+\rho_0z\in C_{\tau_0}$. By the convexity of $\varphi$, we have
    \begin{equation*}
        \varphi((1-\lambda)x_0+\lambda(y_0+\rho_0z))\leq (1-\lambda)\varphi(x_0)+\lambda\varphi(y_0+\rho_0z)\leq (1-\lambda)m+\lambda \tau_0=\tau,
    \end{equation*}
    which implies that $(1-\lambda)x_0+\lambda(y_0+\rho_0z) \in C_\tau$.

    By the arbitrariness of $z$, we have
    \begin{equation*}
        (1-\lambda)x_0+\lambda (y_0+\rho_0 B^n)=((1-\lambda)x_0+\lambda y_0)+\lambda\rho_0B^n\subset C_\tau.
    \end{equation*}
    By the definition of $r(C_\tau)$, we have $r(C_\tau)\ge \lambda \rho_0$ and conclude the proof.
\end{proof}
\end{comment}

We also need the following basic results for convex bodies.

\begin{lemma}
\label{homothetic}
Let $K\subset \rn$ be a convex body. If $x+r B^n\subset K$ and $0\leq \varepsilon<r$, then
\begin{equation}\label{homothetic-left}
    x+\Big(1-\frac{\varepsilon}{r}\Big)(K-x)\subset K\oplus (-\varepsilon)B^n
\end{equation}
and
\begin{equation}\label{homothetic-right}
    K+\varepsilon B^n\subset x+\Big(1+\frac{\varepsilon}{r}\Big)(K-x).
\end{equation}
%\begin{equation*}
%x+\Big(1-\frac{\varepsilon}{\rho}\Big)(K-x)\subset K\oplus (-\varepsilon)\cdot B^n\subset K+\varepsilon B^n\subset x+\Big(1+\frac{\varepsilon}{\rho}\Big)(K-x).
%\end{equation*}
\end{lemma}

\begin{proof}
Since $rB^n\subset K-x$, we have $\varepsilon B^n\subset (\varepsilon/r)(K-x)$. Then  \eqref{homothetic-left} follows from
\begin{equation*}
    (K-x)+\varepsilon B^n\subset \Big(1+\frac{\varepsilon}{r}\Big)(K-x).
\end{equation*}

For \eqref{homothetic-right}, we let $y=x+(1-\frac{\varepsilon}{r})(z-x)$, where $z\in K$. For any $q\in\varepsilon B^n\subset (\varepsilon/r)(K-x)$, there is $p\in K$ such that $q=\frac{\varepsilon}{r}(p-x)$. Then
\begin{equation*}
    y+q=\big(1-\frac{\varepsilon}{r}\big)z+\frac{\varepsilon}{r}p\in K,
\end{equation*}
which implies $y\in K\oplus (-\varepsilon)B^n$ and yields \eqref{homothetic-right}.
%Lemma~\ref{homothetic} follows from the fact that  $\varepsilon B^n\subset (\varepsilon/\rho)(K-x)$.
\end{proof}

Recall that it suffices to consider the case $\min\psi=0$ (cf. Lemma \ref{wlog-0}). We next consider the differential of $I_q(K_{s,t})$.

\begin{lemma}\label{diff level set}
Let $q>0$. Suppose that $g=e^{-\psi}$ is normalized so that $\min\psi=0$.
Then for every $q>0$ and $\tH^1$-a.e. $s\in(0,M)$, we have
%For $q,A>0$, $f=e^{-\varphi}\in \LC(\rn)$ with $0<\int_{\rn} f<\infty$ and $g=e^{-\psi}\in\LC(\rn)$ with $0\leq \psi^*(x)\leq A|x|$ for $x\in\rn$, let $f_t=e^{-\varphi_t}$ where $\varphi_t=(\varphi^*+t\psi^*)^*$ and $|t|$ is small, and let  $K_s=\{f>s\}$ and $K_{s,t}=\{f_t>s\}$ be the corresponding level sets for $s>0$. Then for $\tH^1$ a.e. $s\in(0,M)$ where $M=\max f$, we have
\begin{equation}
\label{diff level set-eq}
\begin{aligned}
\lim_{t\rightarrow 0}\frac{I_q(K_{s,t})-I_q(K_s)}{t}\,ds=&\frac{2q}{\omega_n}\int_{ \partial K_s\cap {\rm int} K_f }\widetilde{V}_{q-1}(K_x,x)\,\frac{\psi^*(\nabla \varphi(x))}{|\nabla\varphi(x)|}\,d\tH^{n-1}(x)+\\&
\frac{2q}{\omega_n}\int_{\partial K_s\cap \partial K_f} \widetilde{V}_{q-1}(K_s,x)\,h_{K_g}(\nu_{f}(x))\,d\tH^{n-1}(x)
\end{aligned}
\end{equation}
\end{lemma}
\begin{proof} We frequently use that $C_\tau=K_s$ for $(s\in0,M)$ and $\tau=-\log s$. By the definition of $I_q(K_s)$ (cf. \eqref{IqK-X-ray-rep}), for any $(s\in0,M)$, we have
\begin{equation}
\label{oneside diff Xrt-limit}
\lim_{t\rightarrow 0}\frac{I_q(K_{s,t})-I_q(K_s)}{t}=\lim_{t\rightarrow 0}\frac{1}{n\omega_n}\int_{\sn}\int_{u^{\perp}} \frac{X_{K_{s,t}}(y,u)^q-X_{K_s}(y,u)^q}{t}d\tH^{n-1}(y)du.
\end{equation}

By \eqref{psi*-in-C0*},  $\psi^*\in\mathcal{C_0}$ which satisfies the assumption in Theorem \ref{oneside diff Xrt}. Then for $\tH^1$-a.e. $s\in(0,M)$,  for all $u\in\sn$ and $\tH^{n-1}$-a.e. $y\in K_s|u^\perp$, we have  $x^+_{y,u}=y+b_{K_s,u}(y)u\in \partial'K_s$  and  $x^-_{y,u}=y+a_{K_s,u}(y)u\in \partial'K_s$, and
\begin{equation}
\label{oneside diff Xrt-eq}
\lim_{t\rightarrow 0}\frac{X_{K_{s,t}}(y,u)-X_{K_s}(y,u)}{t}=\frac{\mathcal V_s(x^+_{y,u})}{\langle u, \nu_{K_s}(x^+_{y,u})\rangle}-\frac{\mathcal V_s(x^-_{y,u})}{\langle u, \nu_{K_s}(x^-_{y,u})\rangle},
\end{equation}
where %if $x\in \partial' K_s$ and $L=\dom\,\psi$, then
\begin{equation*}
\mathcal V_s(x)=
\begin{cases}
\dfrac{\psi^*(\nabla\varphi(x))}{|\nabla\varphi(x)|},
& \mbox{if }x\in  \operatorname{int} K_f\cap \partial^\prime K_S, \\[12pt]
h_{K_g}\bigl(\nu_{K_f}(x)\bigr),
& \mbox{if }x\in \partial K_f\cap \partial ^\prime K_s.
\end{cases}
\end{equation*}
We fix such an $s\in(0,M)$ for Lemma~\ref{diff level set},
and assume that $|t|>0$ is small enough such that
\begin{equation}
\label{rho-qAt-condtion}
r:=r(K_s)>A|t|.
\end{equation}
It follows from Lemma~\ref{sandwich} and Lemma~\ref{homothetic} that there exists $y_s\in {\rm int}\,K_s$ such that
\begin{equation*}
\Big(1-\frac{A|t|}{r}\Big)(K_s-y_s)\subset K_{s,t}-y_s\subset \Big(1+\frac{A|t|}{r}\Big)(K_s-y_s).
\end{equation*}
For $y'_s=y_s|u^\bot$ and $c=A/\rho$,  we obtain by translation invariance of the $X$-ray function that
\begin{align*}
\Big|\frac{X_{K_{s,t}}(y,u)^q-X_{K_s}(y,u)^q}{t}\Big|=& \Big|\frac{X_{K_{s,t}-y_s}(y-y'_s,u)^q-X_{K_s-y_s}(y-y'_s,u)^q}{t}\Big|\\
\leq &\frac{1}{|t|}\Big(X_{(1+c|t|)(K_s-y_s)}(y-y'_s,u)^q-X_{(1-c|t|)(K_s-y_s)}(y-y'_s,u)^q\Big).
\end{align*}
We denote the right-hand side by $\tilde{\theta}_t(y,u)$, and hence applying Lemma \ref{Xi-LYZ5.4} to
$\theta_t(z,u)=\tilde{\theta}_t(z+y_s,u)$, $z\in u^\bot$ and $K=K_s-y_s$
yields that
\begin{equation*}
\lim_{t\rightarrow 0}\int_{\sn}\int_{u^{\perp}} \tilde{\theta}_t(y,u)d\tH^{n-1}(y)du=\int_{\sn}\int_{u^{\perp}}\lim_{t\rightarrow 0}\tilde{\theta}_t(y,u)d\tH^{n-1}(y)du<\infty.
\end{equation*}
Therefore, we deduce first applying the General Lebesgue Dominated Convergence theorem, \eqref{oneside diff Xrt-limit} and \eqref{oneside diff Xrt-eq}, and then \eqref{surface-integral-projection} that
\begin{align*}
%\label{oneside diff Xrt-Iq-diffKs-limit}
\lim_{t\rightarrow 0}\frac{I_q(K_{s,t})-I_q(K_s)}{t}=\frac{q}{n\omega_n}\int_{\sn}\int_{u^{\perp}}& X_{K_s}(y,u)^{q-1} \\
&\Big(\frac{\mathcal V_s(x^+_{y,u})}{\langle u, \nu_{K_s}(x^+_{y,u})\rangle}-\frac{\mathcal V_s(x^-_{y,u})}{\langle u, \nu_{K_s}(x^-_{y,u})\rangle}\Big)\,dydu\\
=\frac{q}{n\omega_n}\int_{\sn}\int_{\partial K_s} &X_{K_s}(x,u)^{q-1} \mathcal V_s(x)\,dxdu.
\end{align*}
Now, it follows from Lemma~\ref{Lemma5.3} and the definition of $\mathcal V_s(x)$ that
\begin{align*}
%\label{oneside diff Xrt-Iq-diffKs-limit}
\lim_{t\rightarrow 0}\frac{I_q(K_{s,t})-I_q(K_s)}{t}=&
\frac{q}{n\omega_n}\int_{\partial K_s\cap ({\rm int}\,K_f)} \widetilde{V}_{q-1}(K_s,x) \,\dfrac{\psi^*(\nabla\varphi(x))}{|\nabla\varphi(x)|}\,dx+\\
&\frac{q}{n\omega_n}\int_{\partial K_s\cap \partial K_f} \widetilde{V}_{q-1}(K_s,x) \,h_{L}\bigl(\nu_{K_f}(x)\bigr)\,dx. \qedhere
\end{align*}
%proving Lemma~\ref{diff level set}.
\end{proof}

Now, we are able to prove that limit and integration can be exchanged when calculating $\frac{d}{dt}\big|_{t=0}I_q(f_t)$.
We use that if $\alpha>1$ and $|p|\leq \frac1{\alpha}$, then
\begin{equation}
\label{1+p-alpha}
1-\alpha |p|\leq (1+p)^\alpha\leq 1+2\alpha|p|.
\end{equation}

\begin{theorem}\label{change lim int}
Let $q>0$ and let $f=e^{-\varphi},\,g=e^{-\psi}\in\LC(\rn)$.
Suppose that $f$ has finite, nonzero $L^1$ norm and that $g$
is compactly supported and normalized so that $\min\psi=0$.
For $|t|$ sufficiently small, set $f_t=e^{-\varphi_t}$, where
$\varphi_t=(\varphi^*+t\psi^*)^*$.
%For $q,A>0$, $f=e^{-\varphi}\in \LC(\rn)$ with $0<\int_{\rn} f<\infty$ and $g=e^{-\psi}\in\LC(\rn)$ with $0\leq \psi^*(x)\leq A|x|$ for $x\in\rn$, if $M=\max f$, $f_t=e^{-\varphi_t}$ where $\varphi_t=(\varphi^*+t\psi^*)^*$ and $|t|$ is small, and  $K_s=\{f>s\}$ and $K_{s,t}=\{f_t>s\}$ are the corresponding level sets for $s>0$, then
\begin{equation}
\label{change lim int-eq}
\lim_{t\rightarrow 0}\frac{I_q(f_t)-I_q(f)}{t}=\int_0^{M}\lim_{t\rightarrow 0}\frac{I_q(K_{s,t})-I_q(K_s)}{t}\,ds.
\end{equation}
    %{\cb (or maybe we write
    %\begin{equation*}
    %    \lim_{t\rightarrow 0}\Big|\frac{I_q(f_t)-I_q(f)}{t}-\int_{m_t}^{\infty}e^{-r}\lim_{t\rightarrow 0}\frac{I_q(C_{\tau,t})-I_q(C_\tau)}{t}dr\Big|=0?
    %\end{equation*}
    %)}
\end{theorem}

\begin{proof}
We let $M_t=\max f_t$ and $m_t=\min \varphi_t$.
%Assuming that $|t|>0$ is small, let $M=\max f=e^{-m}$ and $M_t=\max f_t=e^{-m_t}$ where  $m=\min\varphi$ and $m_t=\min\varphi_t$, and hence $M\geq M_t$ by Lemma~\ref{mt-atmost-m}.
To verify \eqref{change lim int-eq} via Lebesgue's Dominated Convergence theorem, we claim that
 there exists $\gamma_0>0$ depending on $f$, $q$, $n$ and $A$ such that for $q'=\min\{q,1\}$, if $s\in(0,M)$ and $|t|>0$ is small, then
\begin{equation}
\label{IqKs-diff-upper-bound}
\left|\frac{I_q(K_{s,t})-I_q(K_s)}{t}\right|\leq\left\{
\begin{array}{lcl}
\gamma_0(M-s)^{q'-1}&\mbox{ if }&s\in[M/2,M]\\[1ex]
\gamma_0 I_q(K_s)&\mbox{ if }&s\in(0,M/2].
\end{array}
\right.
\end{equation}

To prove \eqref{IqKs-diff-upper-bound}, we observe that $K_s=C_\tau$ for $\tau=-\log s$ and $s\in(0,M]$, and Lemma~\ref{log-concave-levelsets-estimates} yields the existence of $\gamma>0$ depending on $f$ such that if $s\in (0,M)$, then
\begin{equation}
\label{rKs-lower-bound-M-s}
r(K_s)\geq \gamma(M-s).
\end{equation}
We deduce first from Lemma~\ref{mt-atmost-m}, then from Lemma~\ref{sandwich} and Lemma~\ref{homothetic}, and finally from  \eqref{rKs-lower-bound-M-s} that if $|t|>0$ is small enough, then
\begin{equation}
\label{widetildeMt-def-estimate}
M\geq M_t\geq \widetilde{M}_t:=\max \{s\in(0,M]: r(K_s)\geq 2(n+q)A|t|\}\geq M-\frac{2(n+q)A}{\gamma}\,|t|>\frac{M}2.
\end{equation}
We note that $D(K_s)\leq D(K_{M/2})$  and $D(K_{s,t})\leq D(K_{M/2})+2A:=D_0$ if $s\in[M/2,M]$ and $0<|t|<1$ by \eqref{sandwich}. Thus, $n+q-1-q'>0$, $q'>0$ and Theorem~\ref{thin-body-estimate0} yield the existence of $\gamma_1>0$ depending on $f$, $q$, $n$ and $A$ such that
if $s\in[M/2,M]$ and $|t|>0$ is small, then
\begin{equation}
\label{thin-body-estimate-00}
\begin{aligned}
I_q(K_s)\leq &
c_{n,q}D_0^{n+q-1-q'}r(K_s)^{q'}=
\gamma_1r(K_s)^{q'}\\
I_q(K_{s,t})\leq &
c_{n,q}D_0^{n+q-1-q'}(r(K_s)+A|t|)^{q'}=
\gamma_1(r(K_s)+A|t|)^{q'}.
\end{aligned}
\end{equation}
Now, we divide the proof of \eqref{IqKs-diff-upper-bound} into three cases according to the value of $s$. \\

\noindent{\bf Case 1.} $\widetilde{M}_t< s<M$

In this case, we have $r(K_s)< 2(n+q)A|t|$ and $M-s<\frac{2(n+q)A}{\gamma}\,|t|$ (cf. \eqref{widetildeMt-def-estimate}), and hence \eqref{thin-body-estimate-00} and $q'\in(0,1]$ imply
$$
\left|\frac{I_q(K_{s,t})-I_q(K_s)}{t}\right|\leq
\frac{I_q(K_{s,t})+I_q(K_s)}{|t|}\leq \frac{2\gamma_1(r(K_s)+A|t|)^{q'}}{|t|}\leq \gamma_2|t|^{q'-1}\leq
\gamma_3(M-s)^{q'-1}
$$
where $\gamma_2,\gamma_3>0$ depends on $f$, $q$, $n$ and $A$. \\

\noindent{\bf Case 2.} $\frac{M}2\leq s\leq \widetilde{M}_t$

In this case, we have $r(K_s)\geq  2(n+q)A|t|$. Since
there exists $y_s\in K_s$ such that $y_s+r(K_s)B^n\subset K_s$,
Lemma~\ref{sandwich} and Lemma~\ref{homothetic} yield that
$$
y_s+\left(1-\frac{A|t|}{r(K_s)}\right)(K_s-y_s)\subset K_{s,t}\subset y_s+\left(1+\frac{A|t|}{r(K_s)}\right)(K_s-y_s),
$$
and hence applying first \eqref{IqK-homogeneous}, then
\eqref{1+p-alpha}, after that \eqref{thin-body-estimate-00}, and finally \eqref{rKs-lower-bound-M-s} and $q'\in(0,1]$, we deduce that
\begin{align}
\label{Cases-2-and-3-estimate}
\left|\frac{I_q(K_{s,t})-I_q(K_s)}{t}\right|\leq &\frac1{|t|}\left[\left(1+\frac{A|t|}{r(K_s)}\right)^{q+n-1}-\left(1-\frac{A|t|}{r(K_s)}\right)^{q+n-1}\right]I_q(K_s)\\
\nonumber
\leq&
\frac{3(q+n-1)AI_q(K_s)}{r(K_s)}\leq \gamma_4 r(K_s)^{q'-1}\leq
\gamma_5(M-s)^{q'-1}
\end{align}
where $\gamma_4,\gamma_5>0$ depends on $f$, $q$, $n$ and $A$. \\

\noindent{\bf Case 3.} $\frac{M}2\leq s\leq \widetilde{M}_t$

In this case, \eqref{Cases-2-and-3-estimate} still holds. Since $r(K_s)\geq \gamma(M/2)$ by \eqref{rKs-lower-bound-M-s}, it follows from \eqref{1+p-alpha} that
$$
\left|\frac{I_q(K_{s,t})-I_q(K_s)}{t}\right|\leq
\frac{3(q+n-1)A}{\gamma(M/2)}\,I_q(K_s),
$$
completing the proof of \eqref{IqKs-diff-upper-bound}.\\

In turn, we deduce from \eqref{IqKs-diff-upper-bound}, $q'>0$, $M\geq M_t$ and Claim~\ref{Iqf-basiscs} that
$$
\int_0^\infty\left|\frac{I_q(K_{s,t})-I_q(K_s)}{t}\right|\leq
\gamma_0\int_{M/2}^M(M-s)^{q'-1}\,ds +\gamma_0\int_0^{M/2}I_q(K_s)<\infty,
$$
proving Theorem~\ref{change lim int} by the Lebesgue's Dominated Convergence theorem.
\end{proof}

Finally, we are ready to prove Theorem~\ref{variation},  which we recall as follows.

\begin{theorem}\label{first variation}
Let $q>0$ and let $f=e^{-\varphi},\,g=e^{-\psi}\in\LC(\rn)$.
Suppose that $f$ has finite, nonzero $L^1$ norm and that $g$
is nontrivial and compactly supported. Set
$f_t=f\oplus t\cdot g=e^{-(\varphi^*+t\psi^*)^*}$. Then
%For $q>0$, $f=e^{-\varphi}\in \LC(\rn)$ with $0<\int_{\rn} f<\infty$ and non-trivial $g=e^{-\psi}\in\LC(\rn)$ with compact support, if $f_t=f\oplus t\cdot g=e^{-(\varphi^*+t\psi^*)^*}$, then
\begin{equation}\label{first var-thm}
\frac{d}{dt}\Big|_{t=0}I_q(f_t)=\int_{\rn} \psi^*(x)d\Fqe(f,x)+\int_{\sn}h_{K_g}(v)d\Fqs(f,v).
\end{equation}
\end{theorem}

\begin{proof}
According to Lemma~\ref{wlog-0}, we only need to prove \eqref{first var-thm} when $\min \psi=0$.
%there exists $A>0$ such that
%\begin{equation}
%\label{Finalproof-psi*-A}
%0\leq \psi^*(x)\leq A|x|\mbox{ \ \ \ for  }x\in\rn.
%\end{equation}
Let $K_s=\{f\geq s\}$ be the corresponding level set for $s\in(0,M)$.
By Lemma~\ref{diff level set} and Theorem~\ref{change lim int}, we have
\begin{equation*}
\begin{aligned}
\frac{d}{dt}\Big|_{t=0}I_q(f_t)=&\frac{2q}{\omega_n}\int_0^{M}\int_{\partial K_s\cap {\rm int} K_f }\widetilde{V}_{q-1}(K_s,x)\,\frac{\psi^*(\nabla\varphi(x))}{|\nabla\varphi(x)|}\,d\tH^{n-1}(x)ds\\
&+\frac{2q}{\omega_n}\int_0^{M} \int_{\partial K_s\cap \partial K_f}\widetilde{V}_{q-1}(K_s,x)\,h_{K_g}(\nu_{K_f}(x))\,d\tH^{n-1}(x)ds.
\end{aligned}
\end{equation*}

We deduce from the definition of $\Fqe(f,\cdot)$ (cf. \eqref{xi-integral-Fe-levels}) using the coarea formula \eqref{coarea-eq} and the fact that $\psi^*(\nabla\varphi(x))=\psi^*(o)=0$ for $x\in{\rm int}\,K_M$ that
\begin{equation*}
\frac{2q}{\omega_n}\int_0^{M}\int_{\partial K_s\cap {\rm int} K_f }\widetilde{V}_{q-1}(K_s,x)\,\frac{\psi^*(\nabla\varphi(x))}{|\nabla\varphi(x)|}\,dxds=\int_{\rn} \psi^*(x)\,d\Fqe(f,x).
\end{equation*}

For the other term, the definition of $\Fqs(f,\cdot)$ (cf. \eqref{zeta-integral-Fqs-sphere}) yields
\begin{equation*}\label{spherical}
\frac{2q}{\omega_n}\int_0^{M} \int_{\partial K_s\cap \partial K_f}\widetilde{V}_{q-1}(K_s,x)\,h_{K_g}(\nu_{K_f}(x))\,dxds=
\int_{\sn}h_{K_g}(v)\,d\Fqs(f,v),
\end{equation*}
completing the proof of Theorem~\ref{first variation}.
\end{proof}

\section{The functional chord Minkowski problem}
\label{secMinkowski}

The mail goal of this section is to consider the related Minkowski-type problem, and to prove Theorem~\ref{Iq-Minkowski-pair-measures}. Let $\mu$ and $\nu$ be finite Borel measures on $\rn$ and $\sn$ respectively.
\begin{comment}
    Following Falah, Rotem \cite{RotemFalah}, for Borel measures $\mu$ on $\R^n$ and $\nu$ on $S^{n-1}$, we recall that $\mu+\nu$ is centered if $\mu$ has finite first moment, $\nu$ is finite, and
\begin{equation}
\label{mu-nu-linear-lower-bound-cond}
\int_{\R^n}x\,d\mu(x)+\int_{S^{n-1}}x\,d\nu(x)=o.
\end{equation}
In addition, we recall (cf. \eqref{horizon-function})
that if $\psi$ is a proper convex function on $\R^n$ and $p\in{\rm dom}\,\psi$, then  its recession function $\bar{\psi}$ (or horizon function) at an $x\in\R^n$ is
$$
\bar{\psi}(x)=\lim_{r\to \infty}\frac{\psi(p+rx)}r.
$$
\end{comment}
We define the functional $G:{\rm Conv}_c^n(\rn)\rightarrow \tr$ by
\begin{equation}
    \label{mu-nu-Iq-optimization-Gdef}
G(\varphi):= \int_{\R^n}\varphi^*\,d\mu+\int_{S^{n-1}}\overline{\varphi^*}\,d\nu,
\end{equation}
where $\overline{\varphi^*}$ is the recession function of $\varphi^*$ (cf. \eqref{horizon-function}).
Let $q>0$ and
\begin{equation}
    \label{mu-nu-Iq-optimization-Phidef}
\Phi_q:=\left\{\varphi\in {\rm Conv}_c^n(\rn):I_{q}(e^{-\varphi})\geq 1\right\}.
\end{equation}
We first reduce the functional chord Minkowski problem to the following optimization problem.

\vskip 5pt

\noindent{\bf The optimization problem.} Given finite Borel measures $\mu$ and $\nu$, on $\rn$ and $\sn$ respectively. Does there exists a  $\varphi_0\in {\rm Conv}_c^n(\rn)$ such that
\begin{equation}\label{mu-nu-Psimq-optimization-existence}
    G(\varphi_0)=\inf\{G(\varphi): \varphi\in \Phi_q\}.
\end{equation}

To show that any minimizer yields a solution to the functional chord Minkowski problem, we need the following technical lemma.

\begin{lemma}\label{Cc^infty-difference}
For arbitrary $\eta\in C_c^{\infty}(\rn)$, there exist $r>0$ and two finite, Lipschitz continuous convex functions $q_1$ and $q_2$ on $\rn$ such that $\eta=q_2-q_1$ and
    \begin{equation*}
        {\rm dom}~q_1^*={\rm dom}~q_2^*=rB^n.
    \end{equation*}
\end{lemma}

\begin{proof}
    Suppose ${\rm supp}~\eta\subset {\rm int}(RB^n)$ for some $R>0$. We define the function $q$ as
    \begin{equation*}
        q(x)=
\begin{cases}
    \dfrac{|x|^2}{2}, & |x|\le R, \\[4pt]
    R|x|-\dfrac{R^2}{2}, & |x|>R.
\end{cases}
    \end{equation*}
Let $q_1=Aq$ and $q_2=q_1+\eta$, where $A>0$ is to be chosen. It is clear that $q_1$ is Lipschitz continuous. Since $\eta\in C_c^{\infty}(\rn)$, the function $q_2$ is also Lipschitz continuous.

On ${\rm int}(RB^n)$ we have $q(x)=|x|^2/2$, so the Hessian of $q_2$ is given by
\[
D^2q_2=AI+D^2\eta.
\]
As $\eta\in C_c^\infty(\rn)$, we may choose $A$ large enough that $D^2q_2$ is positive definite on ${\rm int}(RB^n)$. Thus $q_2$ is convex there. Since $q_2=q_1$ outside ${\rm supp}\,\eta$ and $q_1$ is convex, it follows that $q_2$ is convex on $\rn$.

It remains to show that $q_1^*$ and $q_2^*$ have the same effective domain. Note that
\begin{equation*}
    A\big(R|x|-\frac{R^2}{2}\big)\leq q_1(x)\leq AR|x|,~~\text{for all}~~x\in\rn,
\end{equation*}
and the Legendre transform of $|\cdot|$ is the indicator function $\chi_{B^n}^{\infty}$. Thus we have
\begin{equation*}
    \chi_{ARB^n}^{\infty}\leq q_1^*\leq \chi_{ARB^n}^{\infty}+\frac{AR^2}{2},
\end{equation*}
which implies ${\rm dom}~q_1^*=ARB^n$.

For $q_2$, since $\eta\in C_c^{\infty}(\rn)$ and $q_2=q_1+\eta$, there exists some $M>0$ such that
\begin{equation*}
    |q_2(x)-q_1(x)|\leq M
\end{equation*}
for all $x\in\rn$. Hence, we have
\begin{equation*}
    q_1^*-M\leq q_2^*\leq q_1^*+M,
\end{equation*}
which indicates that ${\rm dom}~q_1^*={\rm dom}~q_2^*=ARB^n$. We conclude the proof by letting $r=AR$.
\end{proof}

We are now ready to show that any optimizer of \eqref{mu-nu-Psimq-optimization-existence} yields a solution to the functional chord Minkowski problem.

\begin{lemma}\label{equi-Mink-Optimization}
    Let $\mu$ and $\nu$ be finite Borel measures on $\rn$ and $\sn$, respectively, such that $\mu$ has finite first moment. If there exists a $\varphi_0\in \Phi_q$ that is a minimizer of problem \eqref{mu-nu-Psimq-optimization-existence}, in the sense that $I_q(e^{-\varphi_0})=1$ and
    \[G(\varphi_0)=\inf\{G(\varphi): \varphi\in \Phi_q\},\]
    then there is a log-concave function $f=\lambda e^{-\varphi_0}$ with $\lambda=\mu(\rn)$ such that
    \begin{equation*}
        \mu=\Fqe(f,\cdot),\quad \nu=\Fqs(f,\cdot).
    \end{equation*}
\end{lemma}

\begin{proof}
    Suppose $\varphi_0$ is the minimizer of \eqref{mu-nu-Psimq-optimization-existence} and $f_0=e^{-\varphi_0}$. Let $\psi$ be a convex and lower semicontinuous function on $\rn$ with bounded domain. For sufficiently small $\delta>0$ and $t\in(-\delta,\delta)$, we choose
    \begin{equation*}
        \varphi_t=(\varphi_0^*+t\psi^*)^*+\log I_q(e^{-(\varphi_0^*+t\psi^*)^*}),
    \end{equation*}
    which ensures that $I_q(e^{-\varphi_t})=1$ and hence $\varphi_t\in \Phi_q$. Moreover, \eqref{Legendre-monotone} and  \eqref{psi**-sup-linear} imply
    \begin{equation}\label{mu-nu-Psimq-optimization-phit-eta}
        \begin{aligned}
            \varphi_t^*&\leq \varphi_0^*+t\psi^*-\log I_q(e^{-(\varphi_0^*+t\psi^*)^*}),\\
            \overline{\varphi_t^*}&\leq \overline{\varphi_0^*}+t\overline{\psi^*}.
        \end{aligned}
    \end{equation}

    We define the function $\zeta_q:(-\delta,\delta)\rightarrow \tr$ by
    \begin{equation*}
        \zeta_q(t)=\int_{\rn}(\varphi_0^*+t\psi^*)d\mu+\int_{\sn}(\overline{\varphi_o^*}+t\overline{\psi^*})d\nu-\log I_q(e^{-(\varphi^*+t\psi^*)^*}).
    \end{equation*}
    Since $\varphi_t\in \Phi_q$ and $\varphi_0$ is the minimizer of \eqref{mu-nu-Psimq-optimization-existence}, together with \eqref{mu-nu-Psimq-optimization-phit-eta}, we have
    \begin{equation*}
        \zeta_q(0)=G(\varphi_0)\leq G(\varphi_t)\leq \zeta_q(t).
    \end{equation*}
    By Theorem 1, we obtain $\lambda=\mu(\rn)$ and $f=\lambda f_0$ such that
    \begin{equation}\label{mu-nu-Psimq-optimization-aleph-der}
        0=\zeta_q^{\prime}(0)=\int_{\rn} \psi^*d\mu+\int_{\sn}\overline{\psi^*}d\nu-\int_{\rn}\psi^*d\Fqe(f,\cdot)-\int_{\sn}\overline{\psi^*}d\Fqs(f,\cdot).
    \end{equation}

    Let $\eta\in C_c^{\infty}(\rn)$ be arbitrary. By Lemma \ref{Cc^infty-difference}, there exist $r>0$ and finite convex functions $q_1$ and $q_2$ on $\R^n$ such that $\eta=q_2-q_1$ and ${\rm dom}~q_1^*={\rm dom}~q_2^*=rB^n$. We choose $\psi_i=q_i^*$ for $i=1,2$. By Lemma \ref{Len*-hL}, we have
    \begin{equation*}
        \overline{\psi_1^*}=\overline{\psi_2^*}=h_{rB^n}.
    \end{equation*}
    Since $q_i$ is continuous, \eqref{psi**-sup-linear} gives that $\psi_i^*=q_i^{**}=q_i$. Applying \eqref{mu-nu-Psimq-optimization-aleph-der} to $\psi_1$ and $\psi_2$ and subtracting the first identity from the second, we obtain
    \begin{equation*}
        \int_{\rn}\eta~d\mu=\int_{\rn}\eta~d\Fqe(f,\cdot).
    \end{equation*}
    By the Riesz representation theorem, this yields $\mu=\Fqe(f,\cdot)$.

    Next, we choose $\psi={\bf 1}_L^{\infty}$ where $L\subset\rn$ is an arbitrary convex body. Then we have
    \begin{equation*}
        \psi^*=\overline{\psi^*}=h_L.
    \end{equation*}
    Then we deduce from \eqref{mu-nu-Psimq-optimization-aleph-der} and $\mu=\Fqe(f,\cdot)$ that
    \begin{equation*}
        \int_{\sn}h_Ld\nu=\int_{\sn}h_Ld\Fqs(f,\cdot).
    \end{equation*}
Since differences of support functions are dense in $C(\sn)$, we have $\nu=\Fqs(f,\cdot)$.
\end{proof}

We are now in the position to solve the optimization problem \eqref{mu-nu-Psimq-optimization-existence}. An important tool is the following lemma by Falah and Rotem \cite{RotemFalah}. We first recall the hypotheses on $\mu$ and $\nu$ in Theorem~\ref{Iq-Minkowski-pair-measures}.
\vskip 5pt

\noindent{\bf Assumptions in Theorem \ref{Iq-Minkowski-pair-measures}:}
\begin{enumerate}
\addtolength{\itemsep}{3pt}
    \item $\mu$ is not identically $0$.
    \item $\mu$ has finite first moment, and the measure $\mu+\nu$ is centered in the sense that for every $v\in\sn$, we have
    \begin{equation}\label{mu-nu-linear-lower-bound-cond}
        \int_{\rn}\langle x,v\rangle d\mu(x)+\int_{\sn}\langle x,v\rangle d\nu(x)=0.
    \end{equation}
    \item $\mu$ and $\nu$ are not supported on a common hyperplane $H\subset \rn$.
\end{enumerate}

\begin{lemma}\cite[Lemma 3.4]{RotemFalah}
\label{mu-nu-linear-lower-bound}
Assume that $\mu$ and $\nu$ satisfy the assumptions of Theorem \ref{Iq-Minkowski-pair-measures}.
%Let $\mu$ and $\nu$ be finite Borel measures on $\R^n$ and on $S^{n-1}$,  respectively, such that $\mu$ is non-trivial and has finite first moment, no linear hyperplane contains the support of both $\mu$ and $\nu$, and $\mu+\nu$ is centered (cf. \eqref{mu-nu-linear-lower-bound-cond}). Then there exists $\alpha>0$ depending on $\mu$ and $\nu$ satisfying that for any $\varphi\in {\rm Conv}_c^n$ with $\min\varphi=\varphi(o)$, and for any $x\in\R^n$, we have
Then there exists a constant $\alpha>0$, depending only on $\mu$ and $\nu$, such that every $\varphi\in{\rm Conv}_c^n(\rn)$ with $\varphi(o)=\min\varphi$ satisfies
\begin{equation*}
\label{mu-nu-linear-lower-bound-eq}
\varphi(x)\geq \alpha |x|-\frac1{\mu(\R^n)}\Big(\int_{\R^n}\varphi^*\,d\mu(x)+\int_{S^{n-1}}\overline{\varphi^*}\,d\nu(u)\Big)
\end{equation*}
for all $x\in\R^n$.
 \end{lemma}

The following proposition shows the existence of the minimizer $\varphi_0$.

\begin{proposition}
\label{mu-nu-Iq-optimization}
Assume that $\mu$ and $\nu$ satisfy the assumptions of Theorem \ref{Iq-Minkowski-pair-measures}.
%Let $q>0$,  and let $\mu$ and $\nu$ be finite Borel measures on $\R^n$ and on $S^{n-1}$,  respectively, such that $\mu+\nu$ is centered (cf. \eqref{mu-nu-linear-lower-bound-cond}), $\mu(\R^n)>0$, $\mu$ has finite first moment, and no linear hyperplane contains the support of both $\mu$ and $\nu$.
For
%\begin{equation*}
%    \Phi_q=\left\{\varphi\in {\rm Conv}_c^n:I_{q}(e^{-\varphi})\geq 1\right\}
%\end{equation*}
%and
\begin{equation*}
    G(\varphi)= \int_{\R^n}\varphi^*\,d\mu+\int_{S^{n-1}}\overline{\varphi^*}\,d\nu
\end{equation*}
there exists a  $\varphi_0\in \Phi_q$ (cf. \eqref{mu-nu-Iq-optimization-Phidef}) such that $I_q(e^{-\varphi_0})=1$ and
\begin{equation}
G(\varphi_0)=\min_{\varphi\in \Phi_q} G(\varphi).
\end{equation}
 \end{proposition}

\begin{proof}
    We choose a sequence $(\varphi_k)$ in $\Phi_q$ such that
\begin{equation}
\label{gphik-tends-to-inf}
\inf_{\varphi\in \Phi_q}G(\varphi)=\lim_{k\rightarrow \infty} G(\varphi_k).
\end{equation}

    \noindent{\bf Step 1:} A subsequence $(\varphi_{k'})$ is epi-convergent to some $\varphi_0\in {\rm Conv}_c(\rn)$.

    Note that the functional $G$ is translation invariant int the sense that
    \begin{equation}\label{mu-nu-Iq-optimization-G-translation-inv}
        G(\varphi_w)=G(\varphi),
    \end{equation}
    where $w\in\rn$ and $\varphi_w(x)=\varphi(x+w)$. Recall that $\varphi_w^*(x)=\varphi^*(x)-\langle x,w\rangle$ (cf. \eqref{Legendre-shift-byw}) and hence $\overline{\varphi_w^*}(x)=\overline{\varphi^*}(x)-\langle x,w\rangle$. Combining this with \eqref{mu-nu-linear-lower-bound-cond} implies \eqref{mu-nu-Iq-optimization-G-translation-inv}.

    By \eqref{mu-nu-Iq-optimization-G-translation-inv}, without loss of generality, we can assume
    \begin{equation}\label{mu-nu-Iq-optimization-Psimqfk1}
        \min\varphi_k=\varphi_k(o).
    \end{equation}
    We note that for each $q>0$, there exist some $r_q>0$ such that ${\bf 1}_{r_qB^n}^{\infty}\in \Phi_q$. Then for sufficiently large $k$, we have $G(\varphi_k)\leq G({\bf 1}_{r_qB^n}^{\infty})+1$, that is
    \begin{equation}\label{phik<q}
\int_{\rn}\varphi_k^*d\mu+\int_{\sn}\overline{\varphi_k^*}d\nu\leq G({\bf 1}_{r_qB^n}^{\infty})+1.
    \end{equation}
    Therefore, we deduce from Lemma \ref{mu-nu-linear-lower-bound} and \eqref{phik<q} that there exist $\alpha>0$ depending on $\mu$ and $\nu$, and $\beta=-(G({\bf 1}_{r_qB^n}^{\infty})+1)/\mu(\rn)$ such that
    \begin{equation}
\label{mu-nu-Psimq-optimization-phik-linear-lower}
\varphi_{k}(x)\geq \alpha |x|+\beta
\end{equation}
for all $x\in\rn$.

Then $N_k:=\min\varphi_k\ge \beta$. We claim that $\sup_k N_k<+\infty$. Otherwise, by extracting a subsequence, we may assume that $N_k\to+\infty$. Recall that
\begin{equation*}
    \begin{aligned}
        I_q(e^{-\varphi_k})=\int_0^\infty I_q(\{e^{-\varphi_k}\ge s\})ds.
    \end{aligned}
\end{equation*}
For each fixed $s>0$, we have $e^{\varphi_k(x)}\leq e^{-N_k}<s$ for all $x\in\rn$, when $k$ is sufficiently large. Therefore,
\begin{equation}\label{Iqk-pointwise}
    \lim_{k\to\infty}I_q(\{e^{-\varphi_k}\ge s\})=0.
\end{equation}

By \eqref{mu-nu-Psimq-optimization-phik-linear-lower}, we obtain
\begin{equation*}
    \{e^{-\varphi_k}\ge s\}\subset\frac{-\beta-\log s}{\alpha}B^n,
\end{equation*}
which implies
\begin{equation*}
    I_q(\{e^{-\varphi_k}\ge s\})\leq \Big(\frac{-\beta-\log s}{\alpha}\Big)^{n+q-1}I_q(B^n),
\end{equation*}
Since the right hand side is integrable over $(0,\infty)$, together with \eqref{Iqk-pointwise}, we apply the dominated convergence theorem and obtain
\begin{equation*}
    \lim_{k\rightarrow \infty} I_q(e^{-\varphi_k})=0,
\end{equation*}
which contradicts to $\varphi_k\in \Phi_q$.

Therefore, we have $\min\varphi_k\leq M$ for some $M\in\tr$. Combining this with \eqref{mu-nu-Psimq-optimization-phik-linear-lower}, we deduce from Lemma \ref{epiconvergence-selection} that  $\varphi_{k'}\xrightarrow{\rm epi} \varphi_0$ for some subsequence $(\varphi_{k'})$ and $\varphi_0\in {\rm Conv}_c(\rn)$.
\vskip 5pt

\noindent{\bf Step 2:} $\varphi_0\in{\rm Conv}_c^n(\rn)$ and $I_q(e^{-\varphi_0})=1$, and hence $\varphi_0\in \Phi_q$.

By Claim \ref{Iqf-basiscs} and $\varphi_{k'}\in\Phi_q$, we have
\begin{equation*}
    I_q(e^{-\varphi_0})=\lim_{k'\rightarrow \infty} I_q(e^{-\varphi_{k'}})\ge 1,
\end{equation*}
and even $I_q(e^{-\varphi_0})=1$ by the extremality of $G(\varphi_0)$.

By the definition of $I_q(e^{-\varphi_0})$, there exists $s_0>0$ such that
$I_q(\{e^{-\varphi_0}\ge s\})>0$ for every $s\in(0,s_0]$. Since $I_q(K)>0$ if and only if $K$ has non-empty interior, it follows that
\begin{equation*}
    \emptyset\neq {\rm int}\{e^{-\varphi_0}\ge s_0\}
    \subset {\rm int}({\rm dom}\,\varphi_0),
\end{equation*}
and hence $\varphi_0\in{\rm Conv}_c^n(\rn)$.
\vskip 5pt

\noindent{\bf Step 3:}  $G(\varphi_0)=\min_{\varphi\in \Phi_q} G(\varphi)$.

Let $x\in\rn$. We observe that for any $y\in{\rm dom}\,\varphi_0$ and $s>\varphi_0(y)$, epiconvergence of $(\varphi_{k'})$ (cf. Definition~\ref{epiconvergence-def}
) yields the existence of $y_{k'}\in{\rm dom}\,\varphi_{k'}$ such that $\lim_{k'\to\infty}y_{k'}=y$ and
$\varphi_{k'}(y)\leq s$, and hence
$$
\liminf_{k'\to\infty}\varphi_{k'}^*(x)\geq \liminf_{k'\to\infty}(\langle x,y_{k'}\rangle -\varphi_{k'}(y_{k'}))\geq \langle x,y\rangle -s.
$$
As $s>\varphi_0(y)$ is arbitrary, we deduce that $\liminf_{k'\to\infty}\varphi_{k'}^*(x)\geq \langle x,y\rangle -\varphi_{0}(y)$ holds for any  $y\in {\rm dom}\,\varphi_0$, and hence for any $x\in\rn$, we have
$$
\liminf_{k'\to\infty}\varphi_{k'}^*(x)\geq \varphi_{0}^*(x).
$$
Therefore, we conclude from Fatou's lemma that
\begin{equation}
\label{gphik-tends-to-inf-lim-phik*}
\liminf_{k'\to\infty}\int_{\R^n}\varphi_{k'}^*\,d\mu\geq \int_{\R^n}\varphi_{0}^*\,d\mu.
\end{equation}

On the other hand, let $v\in S^{n-1}$. For any $t<\overline{\varphi_0^*}(v)=h_{{\rm dom}\,\varphi_0}(v)$ (cf. Lemma~\ref{Len*-hL}), there exists $z\in {\rm int}\,{\rm dom}\,\varphi_0$ such that $\langle v,z\rangle>t$. As $z\in {\rm dom}\,\varphi_{k'}$ for large $k'$ by epiconvergence, we deduce that
$$
\liminf_{k'\to\infty}\overline{\varphi_{k'}^*}(v)=\liminf_{k'\to\infty}h_{{\rm dom}\,\varphi_{k'}}(v)\geq t.
$$
As $t<\overline{\varphi_0^*}(v)$ is arbitrary, we conclude that
$$
\liminf_{k'\to\infty}\overline{\varphi_{k'}^*}(v)\geq \overline{\varphi_{0}^*}(v)
$$
holds for any $v\in S^{n-1}$; therefore, Fatou's lemma implies
\begin{equation}
\label{gphik-tends-to-inf-lim-barphik*}
\liminf_{k'\to\infty}\int_{S^{n-1}}\overline{\varphi_{k'}^*}\,d\nu\geq \int_{S^{n-1}}\overline{\varphi_{0}^*}\,d\nu.
\end{equation}
It follows from \eqref{gphik-tends-to-inf-lim-phik*} and \eqref{gphik-tends-to-inf-lim-barphik*} that
\begin{equation}
\label{gphik-tends-to-inf-phi0}
\liminf_{k'\rightarrow \infty} G(\varphi_{k'})\geq G(\varphi_0),
\end{equation}
and hence $G(\varphi_0)=\min_{\varphi\in \Phi_q} G(\varphi)$ follows from \eqref{gphik-tends-to-inf}.

Finally, combining the statements of Step 2 and Step 3 yields Proposition~\ref{mu-nu-Iq-optimization}.
\end{proof}

\begin{proof}[Proof of Theorem~\ref{Iq-Minkowski-pair-measures}]

The sufficient part is given by Lemma \ref{equi-Mink-Optimization} and Proposition \ref{mu-nu-Iq-optimization}.

Turning to the necessity of the conditions in Theorem~\ref{Iq-Minkowski-pair-measures}, Theorem~\ref{mass0} says that $\Fqe(f,\R^n)=I_q(f)<\infty$, and Proposition~\ref{first-moment-finite} proves that the measure $\Fqs(f,\cdot)$ and the first moment of $\Fqe(f,\cdot)$ are finite. Theorem \ref{centered-o-fcnal chord measure} shows that $\Fqe(f,\cdot)+\Fqs(f,\cdot)$ is centered.

%To show that $\Fqe(f,\cdot)+\Fqs(f,\cdot)$ is centered, we note that it makes sense as the measure $\Fqs(f,\cdot)$ and the first moment of $\Fqe(f,\cdot)$ are finite. Let $M=\max f$ and $K_s=\{f\geq s\}$ for $s\in(0,M]$.
%We deduce first from applying Claim~\ref{exterior-normal}, \eqref{xi-integral-Fe-levels} and \eqref{zeta-integral-Fqs-sphere} coordinatewise, and then from \eqref{centroid-chord-measure-K} that
%$$\int_{\rn}x\,d\Fqe(f,x)+\int_{\sn}x\,\Fqs(f,x)=\frac{2q}{\omega_n}\int_0^M \int_{\partial K_s}\nu_{K_s}(x)\widetilde{V}_{q-1}(K_s,x)\,dx\,ds=o.$$

Finally, we prove that there is no linear hyperplane that contains the supports of both $\Fqe(f,\cdot)$ and $\Fqs(f,\cdot)$. We suppose that the statement does not hold, and hence there exists a $v\in \sn$ such that
\begin{equation}
\label{Fe-Fqs-supp-in-vbot}
{\rm supp}\,\Fqe(f,\cdot),\,{\rm supp}\,\Fqs(f,\cdot)\subset v^\bot,
\end{equation}
and seek a contradiction.
Let $L={\rm conv}\{v,-v\}$ be segment, and hence $h_L(u)=0$ for $u\in v^\bot$. For $f_t=f\oplus t\cdot 1_L$, we note that $M=\max f_t$ for $t\neq 0$, and let $K_{t,s}=\{f_t\geq s\}$ for $s\in(0,M]$. On the one hand,
it follows from
Theorem~\ref{variation} and \eqref{Fe-Fqs-supp-in-vbot} that
\begin{equation}
\label{Fe-Fqs-supp-IqL-limit}
\lim_{t\to 0^+}\frac{I_q(f_t)-I_q(f)}t=
\int_{\rn}h_L\,d\Fqe(f,x)+\int_{\sn}h_L\,\Fqs(f,x)=0.
\end{equation}
On the other hand, we deduce from \eqref{Iqf-def}, Fatou's lemma and \eqref{IqK-variation-eq} that
\begin{align*}
%\label{Fe-Fqs-supp-Fatou}
\lim_{t\to 0^+}\frac{I_q(f_t)-I_q(f)}t=&\lim_{t\to 0^+}\int_0^M\frac{I_q(K_{t,s})-I_q(K_s)}t\,ds
\geq
\int_0^M\liminf_{t\to 0^+}\frac{I_q(K_{t,s})-I_q(K_s)}t\,ds\\
=& \frac{2q}{\omega_n}\int_0^M\int_{\partial K_s}h_L(\nu_{K_s}(x))\widetilde{V}_{q-1}(K_s,x)\,dx\,ds.
\end{align*}
Here for any $s\in (0,M)$, $X_s=\big(({\rm int}\,K_s)+\R v\big)\cap\partial' K_s$ satisfies that $\tH^{n-1}(X_s)>0$ and $h_L(\nu_{K_s}(x))\widetilde{V}_{q-1}(K_s,x)>0$ for any $x\in X_s$, and hence
$\lim_{t\to 0^+}\frac{I_q(f_t)-I_q(f)}t>0$. This contradicts \eqref{Fe-Fqs-supp-IqL-limit}, and in turn \eqref{Fe-Fqs-supp-in-vbot}; therefore, there exists no linear hyperplane containing the supports of both $\Fqe(f,\cdot)$ and $\Fqs(f,\cdot)$, completing the proof of Theorem~\ref{Iq-Minkowski-pair-measures}.
\end{proof}

\noindent{\bf Acknowledgements.} K\'aroly J. B\"or\"oczky   is supported by the NKKP Advanced grant 150613. Part of the research was performed at a workshop at the Erd\H{o}s Center. This research was partly funded by the Austrian Science Fund (FWF) [10.55776/P37030], and the authors have applied a CC BY license to any accepted manuscript arising from this submission.

\end{document}